\documentclass[leqno]{article}
\usepackage[utf8]{inputenc}
\usepackage{amssymb,amstext,amsmath,amscd,amsthm,amsfonts,enumerate,latexsym}
\usepackage{mathtools}
\usepackage{color}
\usepackage{stmaryrd}
\usepackage{enumitem}

\usepackage{relsize}
\usepackage[bbgreekl]{mathbbol}
\usepackage{amsfonts}
\DeclareSymbolFontAlphabet{\mathbb}{AMSb} 
\DeclareSymbolFontAlphabet{\mathbbl}{bbold}
\newcommand{\Prism}{{\mathlarger{\mathbbl{\Delta}}}}
\newcommand\myeq{\mathrel{\stackrel{\makebox[0pt]{\mbox{\normalfont\tiny def}}}{=}}}

\usepackage{titlesec}
\titleformat{\section}{\centering\large\sc}{\thesection.}{0.7em}{}
\usepackage{etoolbox}
\patchcmd{\abstract}
  {\bfseries\abstractname}
  {\scshape\abstractname}
  {}{}

\usepackage{hyperref}
\hypersetup{
    colorlinks=true,
    linkcolor=blue,
    citecolor=blue,
    filecolor=blue,      
    urlcolor=blue,
} 
\usepackage{bookmark}
\usepackage[backend=biber,style=alphabetic,sorting=nyt,maxbibnames=99,maxalphanames=99]{biblatex}

\usepackage{footnotehyper}
\newcommand{\sortas}[1]{}
    \usepackage{afterpage}
\usepackage[all]{xy}
\usepackage{tikz-cd}

\begin{document}
\theoremstyle{plain}
\newtheorem{thm}{Theorem}[section]
\newtheorem{theorem}[thm]{Theorem}

\numberwithin{equation}{thm}
\newtheorem*{thm*}{Theorem}
\newtheorem*{cor*}{Corollary}
\newtheorem*{thma}{Theorem A}
\newtheorem*{thmb}{Theorem B}
\newtheorem*{mthm}{Main Theorem}
\newtheorem*{mcor}{Theorem \ref{maincor}}
\newtheorem{thms}[thm]{Theorems}
\newtheorem{prop}[thm]{Proposition}
\newtheorem{proposition}[thm]{Proposition}
\newtheorem{prodef}[thm]{Proposition and Definition}
\newtheorem{lemma}[thm]{Lemma}
\newtheorem{lem}[thm]{Lemma}
\newtheorem{cor}[thm]{Corollary}

\newtheorem{corollary}[thm]{Corollary}
\newtheorem{claim}[thm]{Claim}
\newtheorem*{claim*}{Claim}

\theoremstyle{definition}
\newtheorem{defn}[thm]{Definition}
\newtheorem{defnProp}[thm]{Definition and Proposition}
\newtheorem{prob}[thm]{Problem}
\newtheorem{question}[thm]{Question}
\newtheorem{definition}[thm]{Definition}
\newtheorem{construction}[thm]{Construction}
\newtheorem{ex}[thm]{Example}
\newtheorem{exercise}[thm]{Exercise}
\newtheorem{Example}[thm]{Example}
\newtheorem*{notation}{Notation}
\newtheorem*{acknowledgements}{Acknowledgements}
\newtheorem{example}[thm]{Example}
\newtheorem{fact}[thm]{Fact}
\newtheorem*{Fact*}{Fact}
\newtheorem{ques}[thm]{Question}
\newtheorem{case}{Case}
\newtheorem{setting}[thm]{Setting}
\newtheorem{rem}[thm]{Remark}
\newtheorem{note}[thm]{Note}
\newtheorem{remark}[thm]{Remark}

\theoremstyle{remark}
\newtheorem*{lemm}{Lemma}
\newtheorem*{tpf}{{\sl Proof of Theorem 1.1}}
\newtheorem*{cpf1}{{\sl Proof of Claim 1}}
\newtheorem*{cpf2}{{\sl Proof of Claim 2}}

\newcommand{\dcom}[1]{\textcolor{red}{#1}}
\newcommand{\scom}[1]{\textcolor{cyan}{#1}}
\def\L{\mathrm{U}}
\def\Z{\mathcal{Z}}
\def\D{\mathcal{D}}
\def\Min{\operatorname{Min}}
\def\X{\mathcal{X}}
\def\S{\mathcal{S}}
\def\XX{\mathbb{X}}
\def\Im{\operatorname{Im}}
\def\s{\operatorname{s}}
\def\Ker{\operatorname{Ker}}
\def\KK{\mathbb{K}}
\def\bbZ{\mathbb{Z}}
\def\LL{\mathbb{U}}
\def\E{\operatorname{E}}
\def\H{\operatorname{H}}

\def\Hom{\operatorname{Hom}}
\def\Max{\operatorname{Max}}
\def\End{\mathrm{End}}
\def\mod{\mathrm{mod}}
\def\G{{\sf G}}
\def\T{{\sf T}}

\def\a{\mathfrak a}
\def\b{\mathfrak b}
\def\e{\mathrm{e}}
\def\f{\mathfrak{f}}
\def\m{\mathfrak m}
\def\n{\mathfrak n}
\def\p{\mathfrak p}
\def\q{\mathfrak q}
\def\P{\mathfrak P}
\def\Q{\mathfrak Q}
\def\N{\Bbb N}
\def\C{\mathcal{C}}
\def\K{\mathrm{K}}
\def\H{\mathrm{H}}
\def\J{\mathrm{J}}
\def\FC{\mathrm F}
\def\Var{\mathrm V}
\def\V{\mathrm V}
\def\r{\mathrm{r}}

\newcommand{\Aut}{\mathrm{Aut}}

\newcommand{\rma}{\mathrm{a}}
\newcommand{\rmb}{\mathrm{b}}
\newcommand{\rmc}{\mathrm{c}}
\newcommand{\rmd}{\mathrm{d}}
\newcommand{\rme}{\mathrm{e}}
\newcommand{\rmf}{\mathrm{f}}
\newcommand{\rmg}{\mathrm{g}}
\newcommand{\rmh}{\mathrm{h}}
\newcommand{\rmi}{\mathrm{i}}
\newcommand{\rmj}{\mathrm{j}}
\newcommand{\rmk}{\mathrm{k}}
\newcommand{\rml}{\mathrm{l}}
\newcommand{\rmm}{\mathrm{m}}
\newcommand{\rmn}{\mathrm{n}}
\newcommand{\rmo}{\mathrm{o}}
\newcommand{\rmp}{\mathrm{p}}
\newcommand{\rmq}{\mathrm{q}}
\newcommand{\rmr}{\mathrm{r}}
\newcommand{\rms}{\mathrm{s}}
\newcommand{\rmt}{\mathrm{t}}
\newcommand{\rmu}{\mathrm{u}}
\newcommand{\rmv}{\mathrm{v}}
\newcommand{\rmw}{\mathrm{w}}
\newcommand{\rmx}{\mathrm{x}}
\newcommand{\rmy}{\mathrm{y}}
\newcommand{\rmz}{\mathrm{z}}

\newcommand{\rmA}{\mathrm{A}}
\newcommand{\rmB}{\mathrm{B}}
\newcommand{\rmC}{\mathrm{C}}
\newcommand{\rmD}{\mathrm{D}}
\newcommand{\rmE}{\mathrm{E}}
\newcommand{\rmF}{\mathrm{F}}
\newcommand{\rmG}{\mathrm{G}}
\newcommand{\rmH}{\mathrm{H}}
\newcommand{\rmI}{\mathrm{I}}
\newcommand{\rmJ}{\mathrm{J}}
\newcommand{\rmK}{\mathrm{K}}
\newcommand{\rmL}{\mathrm{L}}
\newcommand{\rmM}{\mathrm{M}}
\newcommand{\rmN}{\mathrm{N}}
\newcommand{\rmO}{\mathrm{O}}
\newcommand{\rmP}{\mathrm{P}}
\newcommand{\rmQ}{\mathrm{Q}}
\newcommand{\rmR}{\mathrm{R}}
\newcommand{\rmS}{\mathrm{S}}
\newcommand{\rmT}{\mathrm{T}}
\newcommand{\rmU}{\mathrm{U}}
\newcommand{\rmV}{\mathrm{V}}
\newcommand{\rmW}{\mathrm{W}}
\newcommand{\rmX}{\mathrm{X}}
\newcommand{\rmY}{\mathrm{Y}}
\newcommand{\rmZ}{\mathrm{Z}}

\newcommand{\cala}{\mathcal{a}}
\newcommand{\calb}{\mathcal{b}}
\newcommand{\calc}{\mathcal{c}}
\newcommand{\cald}{\mathcal{d}}
\newcommand{\cale}{\mathcal{e}}
\newcommand{\calf}{\mathcal{f}}
\newcommand{\calg}{\mathcal{g}}
\newcommand{\calh}{\mathcal{h}}
\newcommand{\cali}{\mathcal{i}}
\newcommand{\calj}{\mathcal{j}}
\newcommand{\calk}{\mathcal{k}}
\newcommand{\call}{\mathcal{l}}
\newcommand{\calm}{\mathcal{m}}
\newcommand{\caln}{\mathcal{n}}
\newcommand{\calo}{\mathcal{o}}
\newcommand{\calp}{\mathcal{p}}
\newcommand{\calq}{\mathcal{q}}
\newcommand{\calr}{\mathcal{r}}
\newcommand{\cals}{\mathcal{s}}
\newcommand{\calt}{\mathcal{t}}
\newcommand{\calu}{\mathcal{u}}
\newcommand{\calv}{\mathcal{v}}
\newcommand{\calw}{\mathcal{w}}
\newcommand{\calx}{\mathcal{x}}
\newcommand{\caly}{\mathcal{y}}
\newcommand{\calz}{\mathcal{z}}

\newcommand{\calA}{\mathcal{A}}
\newcommand{\calB}{\mathcal{B}}
\newcommand{\calC}{\mathcal{C}}
\newcommand{\calD}{\mathcal{D}}
\newcommand{\calE}{\mathcal{E}}
\newcommand{\calF}{\mathcal{F}}
\newcommand{\calG}{\mathcal{G}}
\newcommand{\calH}{\mathcal{H}}
\newcommand{\calI}{\mathcal{I}}
\newcommand{\calJ}{\mathcal{J}}
\newcommand{\calK}{\mathcal{K}}
\newcommand{\calL}{\mathcal{L}}
\newcommand{\calM}{\mathcal{M}}
\newcommand{\calN}{\mathcal{N}}
\newcommand{\calO}{\mathcal{O}}
\newcommand{\calP}{\mathcal{P}}
\newcommand{\calQ}{\mathcal{Q}}
\newcommand{\calR}{\mathcal{R}}
\newcommand{\calS}{\mathcal{S}}
\newcommand{\calT}{\mathcal{T}}
\newcommand{\calU}{\mathcal{U}}
\newcommand{\calV}{\mathcal{V}}
\newcommand{\calW}{\mathcal{W}}
\newcommand{\calX}{\mathcal{X}}
\newcommand{\calY}{\mathcal{Y}}
\newcommand{\calZ}{\mathcal{Z}}

\newcommand{\fka}{\mathfrak{a}}
\newcommand{\fkb}{\mathfrak{b}}
\newcommand{\fkc}{\mathfrak{c}}
\newcommand{\fkd}{\mathfrak{d}}
\newcommand{\fke}{\mathfrak{e}}
\newcommand{\fkf}{\mathfrak{f}}
\newcommand{\fkg}{\mathfrak{g}}
\newcommand{\fkh}{\mathfrak{h}}
\newcommand{\fki}{\mathfrak{i}}
\newcommand{\fkj}{\mathfrak{j}}
\newcommand{\fkk}{\mathfrak{k}}
\newcommand{\fkl}{\mathfrak{l}}
\newcommand{\fkm}{\mathfrak{m}}
\newcommand{\fkn}{\mathfrak{n}}
\newcommand{\fko}{\mathfrak{o}}
\newcommand{\fkp}{\mathfrak{p}}
\newcommand{\fkq}{\mathfrak{q}}
\newcommand{\fkr}{\mathfrak{r}}
\newcommand{\fks}{\mathfrak{s}}
\newcommand{\fkt}{\mathfrak{t}}
\newcommand{\fku}{\mathfrak{u}}
\newcommand{\fkv}{\mathfrak{v}}
\newcommand{\fkw}{\mathfrak{w}}
\newcommand{\fkx}{\mathfrak{x}}
\newcommand{\fky}{\mathfrak{y}}
\newcommand{\fkz}{\mathfrak{z}}

\newcommand{\fkA}{\mathfrak{A}}
\newcommand{\fkB}{\mathfrak{B}}
\newcommand{\fkC}{\mathfrak{C}}
\newcommand{\fkD}{\mathfrak{D}}
\newcommand{\fkE}{\mathfrak{E}}
\newcommand{\fkF}{\mathfrak{F}}
\newcommand{\fkG}{\mathfrak{G}}
\newcommand{\fkH}{\mathfrak{H}}
\newcommand{\fkI}{\mathfrak{I}}
\newcommand{\fkJ}{\mathfrak{J}}
\newcommand{\fkK}{\mathfrak{K}}
\newcommand{\fkL}{\mathfrak{L}}
\newcommand{\fkM}{\mathfrak{M}}
\newcommand{\fkN}{\mathfrak{N}}
\newcommand{\fkO}{\mathfrak{O}}
\newcommand{\fkP}{\mathfrak{P}}
\newcommand{\fkQ}{\mathfrak{Q}}
\newcommand{\fkR}{\mathfrak{R}}
\newcommand{\fkS}{\mathfrak{S}}
\newcommand{\fkT}{\mathfrak{T}}
\newcommand{\fkU}{\mathfrak{U}}
\newcommand{\fkV}{\mathfrak{V}}
\newcommand{\fkW}{\mathfrak{W}}
\newcommand{\fkX}{\mathfrak{X}}
\newcommand{\fkY}{\mathfrak{Y}}
\newcommand{\fkZ}{\mathfrak{Z}}
\newcommand{\kr}{\mathrm{K}_R}
\newcommand{\mapright}[1]{%
\smash{\mathop{%
\hbox to 1cm{\rightarrowfill}}\limits^{#1}}}

\newcommand{\mapleft}[1]{%
\smash{\mathop{%
\hbox to 1cm{\leftarrowfill}}\limits_{#1}}}

\newcommand{\mapdown}[1]{\Big\downarrow
\llap{$\vcenter{\hbox{$\scriptstyle#1\,$}}$ }}
\renewcommand{\o}[1]{{#1}^{\circ}}

\newcommand{\mapup}[1]{\Big\uparrow
\rlap{$\vcenter{\hbox{$\scriptstyle#1\,$}}$ }}
\def\height{\mathrm{ht}}
\def\Sp{\operatorname{Spec}}
\def\Spf{\operatorname{Spf}}
\def\id{\operatorname{id}}
\def\gr{\mathrm{Gr}}
\def\r{\mathrm{r}}

\def\A{{\mathcal A}}
\def\B{{\mathcal B}}
\def\F{{\mathcal F}}
\def\Y{{\mathcal Y}}
\def\W{{\mathcal W}}
\def\M{{\mathcal M}}
\def\O{{\mathcal O}}
\def\H{{\mathcal H}}
\def\G{{\mathcal G}}
\def\R{{\mathcalR}}
\def\I{{\mathcal I}}
\def\J{{\mathcal J}}
\def\L{{\mathcal L}}
\def\U{{\mathcal U}}
\def\fM{\mathfrak M}
\def\fN{\mathfrak N}
\def\fl{\pi^\flat}
\def\E{{\mathcal E}}
\renewcommand{\R}{\mathcal{R}}

\def\yy{\text{\boldmath $y$}}
\def\rb{\overline{R}}
\def\ol{\overline}
\def\Deg{\mathrm{deg}}

\def\PP{\mathbb{P}}
\def\II{\mathbb{I}}
\def\g{\mathfrak{g}}
\def\h{\mathfrak{h}}
\def\t{\mathfrak{t}}
\newcommand{\w}{\wedge}
\newcommand{\pt}{\partial}
\newcommand{\vin}{\rotatebox[origin=c]{90}{$\in$}}
\newcommand{\ts}{\otimes}
\newcommand{\as}[1]{\operatorname{Ass}_{R} #1}
\newcommand{\mcF}{\mathcal{F}}
\newcommand{\idd}[1]{\mathrm{id}_{R}({#1})}
\newcommand{\wrr}{\widehat{R}}
\newcommand{\mi}[1]{\mu^i(\m,{#1})}
\newcommand{\krr}[1]{\mathrm{K}_{#1}}
\newcommand{\rt}[1]{\mathrm{r}_R({#1})}
\newcommand{\ci}{\mathbb{C}_{i}(R)}
\newcommand{\ccr}[1]{\mathbb{C}_{#1}(R)}
\newcommand{\dg}{\textsuperscript{\textdagger}}
\newcommand{\rr}[2]{\mathrm{r}_{#1}(#2)}
\newcommand{\wm}{\widehat{\m}}
\newcommand{\wE}{\E_{\wrr}(\wrr/\wm)}
\renewcommand{\sp}{\mathrm{Spec}_S(\mathcal{A})}

\newcommand{\hms}[2]{\mathrm{Hom}_S(#1,#2)}
\newcommand{\hyy}[3]{\mathrm{H}_{\underline{#1}}^{#2}(#3)}
\newcommand{\rmod}{R-\mathrm{Mod}}
\newcommand{\tth}{\text{th}}
\newcommand{\norm}[1]{\|#1\|}
\newcommand{\fil}[1]{\mathrm{Fil}^{#1}}
\newcommand{\gl}{\mathrm{GL}}
\newcommand{\cl}{\mathrm{Cl}}
\newcommand{\cls}{\mathrm{cl}}
\newcommand{\ord}{\mathrm{ord}}
\newcommand{\ab}{\mathrm{ab}}
\newcommand{\unr}{\mathrm{unr}}
\newcommand{\gal}{\mathrm{Gal}}
\newcommand{\vol}{\mathrm{vol}}
\newcommand{\reg}{\mathrm{Reg}}
\newcommand{\re}{\mathrm{Re}}
\newcommand{\spm}{\mathrm{Spm}}
\newcommand{\kunr}{K^\mathrm{unr}}
\newcommand{\kt}{K^\mathrm{t}}
\newcommand{\pnm}{\mathbb{P}^n_R\times_R\mathbb{P}^m_R}
\newcommand{\pnmr}{\mathbb{P}_R^{nm+n+m}}
\newcommand{\bk}{\mathrm{Breuil}\textendash\mathrm{Kisin}}
\newcommand{\bkf}{\mathrm{Breuil}\textendash\mathrm{Kisin}\textendash\mathrm{Fargues}}
\renewcommand{\ss}{\mathrm{ss}}
\newcommand{\crys}{\mathrm{crys}}
\newcommand{\Ao}{A^{\circ}}
\newcommand{\Ddr}{D_{\mathrm{dR}}(\fM_{\Ao}^{\inf})}
\newcommand{\und}[1]{\underline{#1}}
\newcommand{\BK}{\mathrm{BK}}

\newcommand{\ak}[1]{\mathbf{A}_{K,#1}}
\newcommand{\lt}{\mathrm{LT}}
\newcommand{\xan}{X^{\mathrm{an}}}
\newcommand{\ur}[1]{\mathrm{ur}_{#1}}
\newcommand{\dlog}{\mathrm{dlog}}
\newcommand{\lie}{\mathrm{Lie}}
\newcommand{\rig}{\mathrm{rig}}
\titleformat{\subsubsection}[runin]  
  {\bfseries}                        
  {\thesubsubsection.}              
  {0.15em}                             
  {}                                

  \newcommand{\mysubsubsection}[1]{%
  \subsubsection{#1\if\relax\detokenize{#1}\relax\else.\fi}%
}

\titleformat{\subsubsection}[runin]
  {\bfseries}
  {\thesubsubsection.}
  {0.15em}
  {}
\title{On some new cases of the Breuil--M\' ezard conjecture for $\check{G}$-crystalline representations}
\author{Dat Pham and Shun Yin}
\date{}
\maketitle
\begin{abstract}
    Let $K/\mathbf{Q}_p$ be a finite extension of ramification degree $e$, and let $G$ be a split connected reductive group over $\O_K$. We establish a local model diagram relating (the special fiber of) spaces of $\check{G}$-valued crystalline representations of weight (roughly) $\leq (p+e-1)/e$ to certain degenerations of products of flag varieties inside an affine Grassmannian. By combining with equivariant localization, we then prove new cases of the Breuil--Mézard conjecture. This improves a recent work of Bartlett \cite{bartlettCompositio}, where the author proved one direction of the conjecture under the bound $\leq p/e$. Along the way, we prove results in $p$-adic Hodge theory, including a new linear-algebraic classification of lattices in $\check{G}$-crystalline Galois representations of weight $\leq p$ (without any restriction on the ramification degree $e$), which may be of independent interest. 
\end{abstract}
\setcounter{tocdepth}{2}
\tableofcontents
\section{Introduction}
\subsection{Main results}
Deformation spaces of local Galois representations with $p$-adic Hodge theoretic conditions play an important role in many advances in the $p$-adic Langlands program. The Breuil--M\' ezard conjecture, proposed in \cite{BM} and refined further in \cite{EGstack}, posits a surprising connection between the geometry of these spaces and the modular representation theory of finite groups of Lie type. In this paper, we prove new cases of the Breuil--M\' ezard conjecture for crystalline Galois representations valued in a split reductive group. We introduce some notation before stating our results. 

Let $K/\mathbf{Q}_p$ be a finite extension. Fix as usual a large finite extension $E$ of $\mathbf{Q}_p$ with ring of
integers $\O$ and residue field $\mathbf{F}$, which will serve as the coefficient rings for our representations. 

Let $G$ be a split reductive group scheme (with connected fibers) over $\O_K$. Choose a split maximal torus $T$ and a Borel $B\supseteq T$. Let $(\check{G},\check{B},\check{T},(x_{\alpha}))$ be the (pinned) Langlands dual group of $G$, viewed as a (split) reductive group over $\mathbf{Z}_p$. We use without further comment the canonical identification $X^*(T)\simeq X_*(\check{T})$ in what follows. We assume that the derived group $G^{\mathrm{der}}$ is simply connected. In particular, $G$ admits a twisting element, i.e., an element $\rho\in X^*(T)$ such that $\langle\rho,\alpha^{\vee}\rangle=1$ for all $\alpha\in \Delta^{\vee}$. Assume also that the root system of $G$ is irreducible. 

Let $\overline{\rho}: G_K\to \check{G}(\mathbf{F})$ be a continuous representation. Let $R^{\square}_{\overline{\rho}}$ be the universal lifting $\O$-algebra of $\overline{\rho}$. For each tuple $\mu=(\mu_{\tau})_{\tau: K\hookrightarrow E}$ of dominant cocharacters in $X_{*}(\check{T})$, there exists a unique $\O$-flat quotient $R_{\overline{\rho}}^{\mathrm{cris},\mu}$ of $R_{\overline{\rho}}^{\square}$ classifying crystalline representations of Hodge type $\mu$. 

For $\mu$ regular, let $W(\mu-\rho)$ be the (dual) Weyl module of highest weight $\mu-\rho$; this is a representation of $G(\O_K)$ on a finite free $\O$-module. Its reduction $\overline{W(\mu-\rho)}\in \mathrm{Rep}_{\mathbf{F}}G(\O_K)$ is in fact a representation of the quotient $G(\O_K)\twoheadrightarrow G(k)$. A Serre weight of $G$ is an isomorphism class of irreducible $\mathbf{F}$-representations of $G(k)$. The set of Serre weights is finite and can be parametrized as $F(\lambda)$ for certain classes of certain tuples $\lambda=(\lambda_{\tau_0})_{\tau_0: k\hookrightarrow\mathbf{F}}$ of dominant characters in $X^*(T)^+$. For each Serre weight $F(\lambda)$, we choose a Hodge type $\tilde{\lambda}$ lifting $\lambda$ and form the space $R_{\overline{\rho}}^{\mathrm{cris},\tilde{\lambda}}\otimes \mathbf{F}$. This does not depend on the choice of $\lambda$ representing the Serre weight $F(\lambda)$.  

\begin{thm}[{Theorem \ref{thm: main thm}}]\label{main thm intro}
Let $\mu=(\mu_{\tau})_{\tau: K\hookrightarrow E}$ be a regular Hodge type such that
\begin{align*}
    \sum_{\tau|_{K_0}=\tau_0}\langle \alpha,\mu_{\tau}\rangle\leq p+e-1
\end{align*}
for all $\tau_0: K_0\hookrightarrow E$ and all roots $\alpha$ of $\check{G}$, and that the inequality is strict for some $\tau_0$. Then
    \begin{align}\label{eqn: intro cycle equality BM}
[{R}_{\overline{\rho}}^{\mathrm{cris},\mu}\otimes\mathbf{F}]=\sum_{\lambda}m_{\lambda}[{R}_{\overline{\rho}}^{\mathrm{cris},\widetilde{\lambda}}\otimes\mathbf{F}]
    \end{align}
    as cycles in $\Sp(R_{\overline{\rho}}^{\square}\otimes\mathbf{F})$. Here $m_{\lambda}\in \mathbf{Z}_{\geq 0}$ is the multiplicity of the Serre weight $F(\lambda)$ in $\overline{W(\mu-\rho)}$.
\end{thm}
\begin{remark}
Theorem \ref{main thm intro} extends a recent work of Bartlett \cite{bartlettCompositio}, where the author proves the $\leq$ direction of the cycle identity \eqref{eqn: intro cycle equality BM} under the bound $\leq p$ in place of $\leq p+e-1$. We note that the bound $p+e-1$ is optimal with our method. To go beyond this, the local models (see below) for the relevant spaces of crystalline representations will necessarily be more complicated.
\end{remark}
We now explain the proof of Theorem \ref{main thm intro}. The overall strategy is broadly similar to that of \cite{bartlettCompositio}. Namely, we relate the relevant spaces of crystalline representations to certain algebraic local models inside an affine Grassmannian, and then establish an analogous cycle identity for these models. We begin with the latter. 

\mysubsubsection{Cycle identities in the affine Grassmannian}
To simplify notation, we assume that $K/\mathbf{Q}_p$ is totally ramified. Let $E(u)=(u-\pi_1)\ldots (u-\pi_e)$ be a polynomial with $\pi_k\in \m_{\O}$ pairwise distinct. Let $\mathrm{Gr}_{\check{G}}\to \Sp(\O)$ be the ind-scheme classifying pairs $(\E,\beta)$ of $\check{G}$-torsors over $A[u]^{\wedge}_{E}$ together with a trivialization of $\E[\tfrac{1}{E}]$. The generic fiber $(\mathrm{Gr}_{\check{G}})_{\Sp(E)}$ splits as a product $\mathrm{Gr}_{1}\times \ldots \mathrm{Gr}_{e}$ of the usual affine Grassmannians of $\check{G}_E$ with loop variables $u-\pi_k$. The special fiber $(\mathrm{Gr}_{\check{G}})_{\mathbf{F}}$ however is simply the affine Grassmannian of $\check{G}_{\mathbf{F}}$ with loop variable $u$. 

For each tuple $\mu=(\mu_k)_{1\leq k\leq e}$ of dominant cocharacters, let $M_{\mu}$ be the flat closure of the usual closed immersion $\check{P}_{\mu_1}\backslash\check{G}\times \ldots \times\check{P}_{\mu_e}\backslash\check{G}\hookrightarrow (\mathrm{Gr}_{\check{G}})_E$ in $\mathrm{Gr}_{\check{G}}$. (Here $\check{P}_{\mu_k}$ is the parabolic of $\mu_k$.) When $\mu$ is regular, the special fiber $M_{\mu,\mathbf{F}}$ is equidimensional of dimension $d=e|\Phi^+|$ of $\mathrm{Gr}_{\mathbf{F}}$. In short, one can think of the closed subscheme $M_{\mu,\mathbf{F}}$ as a degeneration of an $e$-fold product of flag varieties.   

\begin{thm}[{cf. \cite[Thm. 1.1]{bartlettCompositio}, Theorem \ref{thm: cycle identity model}}]\label{thm: intro cycle on model}
Assume $\mu=(\mu_k)_{1\leq k\leq e}$ is regular, and
\begin{align*}
    \sum_{1\leq k\leq e}\langle \alpha,\mu_k\rangle\leq p+e-1\quad
\end{align*}
for all roots $\alpha$ of $\check{G}$. Then 
     \begin{align}\label{eqn: intro cycle identity model}
        [M_{(\mu_1,\ldots,\mu_e),\mathbf{F}}]=\sum_{\lambda\in X_*(\check{T})^+}m_{\lambda}[M_{(\lambda+\rho,\rho,\ldots,\rho),\mathbf{F}}]\quad\text{as $e|\Phi^+|$-dimensional cycles in $\mathrm{Gr}_{\check{G},\mathbf{F}}$.}
    \end{align}
Here for each $\lambda$ dominant, $m_{\lambda}\in\mathbf{Z}$ denotes the multiplicity of the (dual) Weyl module $W(\lambda)$ of highest weight $\lambda\in X^*(T)^+\simeq X_{*}(\check{T})^+$ in $W(\mu_1-\rho)\otimes_{k}\ldots \otimes_{k}W(\mu_e-\rho)$ in the Grothendieck group of algebraic representations of $G_k$.
\end{thm}
We now briefly discuss the key differences between our approach to Theorem \ref{thm: intro cycle on model} and that of \cite{bartlettCompositio}. Let $S(\mu)_{\mathbf{F}}$ be the closed Schubert variety associated to $\mu_1+\ldots+\mu_e$. In \cite{bartlettCompositio}, the relevant spaces $M_{\mu,\mathbf{F}}$ are studied by viewing them inside the ambient space $S(\mu)_{\mathbf{F}}^{\nabla_0}:=S(\mu)_{\mathbf{F}}\cap \mathrm{Gr}_{\check{G},\mathbf{F}}^{\nabla_0}$. Here $\nabla_0$ is a certain closed condition of Lie theoretic nature, and can be thought of as an algebraic approximation of Kisin's monodromy condition from $p$-adic Hodge theory. The basic idea, going back to the work \cite{LLHLMmodel}, is that for $\mu$ sufficiently small, the space $S(\mu)^{\nabla_0}$ provides a good topological approximation to the spaces $M_{\mu,\mathbf{F}}$. More precisely, under the given bound on $\mu$, a computation using the Bruhat decomposition on $S(\mu)_{\mathbf{F}}$ shows that $S(\mu)_{\mathbf{F}}^{\nabla_0}$ is also of dimension $e|\Phi^+|$ and its top dimensional irreducible components can be labeled. Moreover, \cite{bartlettCompositio} crucially shows that the cycles $[M_{(\lambda+\rho,\ldots,\rho),\mathbf{F}}]$ on the RHS of \eqref{eqn: intro cycle identity model} are all irreducible. It follows that \eqref{eqn: intro cycle identity model} holds for \textit{some} integers $m'_{\lambda}$. By some further arguments, \cite{bartlettCompositio} then identifies these with the representation-theoretic multiplicities $m_{\lambda}$, finishing the proof. 

Here we will give a more conceptual proof of the cycle identity \eqref{eqn: intro cycle identity model} by using \textit{equivariant localization}. Notably, this does not rely on an analysis of the irreducible components of $S(\mu)_{\mathbf{F}}^{\nabla_0}$, and moreover clarifies the role of the bound on $\mu$ in Theorem \ref{thm: intro cycle on model}. We learned this approach from the work \cite{BaoFeng1} of Feng--Le Hung. To motivate this, recall that the main difficulty in accessing the cycles $[M_{\mu,\mathbf{F}}]$ is that they are obtained by specializing $[M_{\mu,E}]$ from characteristic $0$ to characteristic $p$, and as such are difficult to understand directly. The equivariant localization theorem allows one to compute the equivariant fundamental class $[M_{\mu,E}]_{\check{T}}$ of the $M_{\mu,E}$ in terms of its $\check{T}$-fixed points (for the natural action of $\check{T}$ by right translation), and as the effect of specialization on these
is simpler to describe, this makes it possible to compute the relevant limit cycles $[M_{\mathbf{\mu},\mathbf{F}}]$. It turns out after equivariant localization, the identity \eqref{eqn: intro cycle identity model} amounts precisely to the \textit{Weyl character formula}, applied to the defining equation $[\otimes_{1\leq k\leq e}W(\mu_k-\rho)]=\sum_{\lambda}m_{\lambda}[W(\lambda)]$ of the multiplicities $m_{\lambda}$. More precisely, we obtain an identity 
\begin{align}\label{intro cycle identity eqn sketch}
    [M_{\mu,\mathbf{F}}]_{\check{T}}=\sum_{\lambda}m_{\lambda}[M_{(\lambda+\rho,\rho,\ldots,\rho),\mathbf{F}}]_{\check{T}}\quad \text{in $\mathrm{H}_{*}^{BM,\check{T}}(X)\otimes_{\mathbb{S}}\mathrm{Frac}(\mathbb{S})$}.
\end{align}
Here \begin{itemize}[noitemsep]
    \item $X:=S(\mu)_{\mathbf{F}}^{\nabla_0}$, and $[M_{\mu,\mathbf{F}}]_{\check{T}}\in H_{2d}^{BM,\check{T}}(X)$ is an equivariant lift of the image of the cycle $[M_{\mu,\mathbf{F}}]$ under the cycle class map $Z_d(X)\to H_{2d}^{BM}(X)$ (where $d:=e|\Phi^+|$);
    \item $\mathrm{H}_{*}^{BM,\check{T}}(X)$ is the (geometric) $\check{T}$-equivariant Borel--Moore homology of $X$; this is a natural (graded) module over $\mathbb{S}:=H^*_{\check{T}}(pt)$, the equivariant cohomology ring of a point.
\end{itemize}
We emphasize that at this point, the argument works without any bound on $\mu$. Now the key properties that we will need about the ambient space $X=S(\mu)_{\mathbf{F}}^{\nabla_0}$ to deduce the actual cycle identity \eqref{eqn: intro cycle identity model} (rather than its image \eqref{intro cycle identity eqn sketch} in equivariant homology) are that it is of dimension $d=e|\Phi^+|$ {and} that it is equivariantly formal for the above action of $\check{T}$. Indeed, the latter property ensures that one can drop the localization by $\mathrm{Frac}(\mathbb{S})$ in \eqref{intro cycle identity eqn sketch}, and the former ensures that the cycle class map $Z_d(X)\to H_{2d}^{BM,\check{T}}(X)$ is injective. These properties in turn are implied by our given bound $\mu$: using the stratification by Iwahori orbits in the affine Grassmannian, we show that $X$ admits an affine paving, hence is equivariantly formal of the correct dimension. 

\begin{remark}
Motivated by the comparison with the Breuil--M\' ezard conjecture, we will also show that the bound $p+e-1$ from Theorem \ref{thm: intro cycle on model} is optimal when $\check{G}=\mathrm{GL}_2$. See Remark \ref{rem: optimal bound}. This answers a question from \cite{bartlettCompositio}.
\end{remark}

\mysubsubsection{Local models for spaces of crystalline representations}
After Theorem \ref{thm: intro cycle on model}, to finish the proof of Theorem \ref{main thm intro} it remains to relate the $M_{\mu,\mathbf{F}}$ to an appropriate moduli space $\X^{\mu}$ of crystalline representations of Hodge type $\mu$, to which the crystalline lifting ring $R_{\overline{\rho}}^{\mathrm{cris},\mu}$ is a versal ring at the point given by $\overline{\rho}$. 

The central technique, going back to \cite{KisinModuli}, to study such space $\X^{\mu}$ is to resolve it by a moduli space of Breuil--Kisin modules. The latter are objects of a linear algebraic nature, making the resulting moduli space amenable to group-theoretic methods. Indeed, it is easy to see that for any Hodge type $\mu$, the stack $Y^{\leq\mu}$ of Breuil--Kisin modules of Hodge type at most $\mu$ can be modeled by (the $p$-adic completion of) the mixed characteristic Schubert variety of $\mu$. Unfortunately, not all Breuil--Kisin modules give rise to crystalline representations and one needs to cut down $Y^{\leq\mu}$ further to obtain actual spaces of Galois representations.



In more detail, recall that by the work of Kisin, there is a natural embedding 
\begin{align}\label{eqn: kisin embedding intro}
D: \check{G}\text{-}\mathrm{Rep}_{\mathbf{Z}_p}^{\mathrm{cris}}G_K\hookrightarrow \check{G}\text{-}\mathrm{Vect}^{\varphi}(\fkS)
\end{align}
from the category of crystalline representations $G_K\to \check{G}(\mathbf{Z}_p)$ into the category of Breuil--Kisin modules (for a choice of uniformizer of $K$). 
Moreover, a Breuil--Kisin module $\fM$ belongs to the essential image of the \textit{rational} functor $D[\tfrac{1}{p}]$ if and only if it satisfies a certain monodromy condition $\nabla_{\infty}$. 

The monodromy condition $\nabla_{\infty}$ makes sense more generally for families of Breuil--Kisin modules with coefficients in a flat $p$-adically complete $\O$-algebra, giving rise to a $p$-flat closed substack $Y^{\leq\mu,\nabla_{\infty}}$ of $Y^{\leq\mu}$. Furthermore, in the presence of the $\nabla_{\infty}$-condition, the condition of having Hodge type $\lambda$ cuts out a \textit{closed} substack $Y^{\lambda,\nabla_{\infty}}$ of $Y^{\leq\mu, \nabla_{\infty}}$, for each dominant $\lambda\leq \mu$.



It turns out that, under a suitable bound on $\mu$, the special fiber $(Y^{\mu,\nabla_{\infty}})_{\mathbf{F}}$ is smoothly equivalent to the degeneration $M_{\mu,\mathbf{F}}$. More precisely, we have the following result, which we prove by a rather elaborate induction argument (see Lemma \ref{lem: nabla 0 vs infty}). 
\begin{prop}[{A mod $p$ local model, Theorem \ref{thm: local model}}]\label{prop intro local model}
Let $\mu=(\mu_{\tau})_{\tau: K\hookrightarrow E}$ be a regular Hodge type such that
\begin{align*}
    \sum_{\tau|_{K_0}=\tau_0}\langle \alpha,\mu_{\tau}\rangle\leq p+e-1
\end{align*}
for all $\tau_0: K_0\hookrightarrow E$ and all roots $\alpha$ of $\check{G}$, and that the inequality is strict for some $\tau_0$. Then there is a ``local model'' diagram of algebraic stacks
\begin{displaymath}
    \begin{tikzcd}
         & X \ar[ld,"\pi",swap] \ar[rd,"\psi"] &\\
        M_{\mu,{\mathbf{F}}} & & (Y^{\mu,\nabla_{\infty}})_{\mathbf{F}},
    \end{tikzcd}
\end{displaymath}
where the two morphisms are both torsors for (different actions of) a smooth connected algebraic group over $\mathbf{F}$. 
\end{prop}
We note that from the above perspective, the approach of \cite{bartlettCompositio} is essentially that, up to a local model diagram, $(Y^{\mu,\mathrm{crys}})_{\mathbf{F}}$\footnote{Or rather, a variant of it using a different integral $p$-adic Hodge theory.} can be embedded as a closed substack of $M_{\mu,\mathbf{F}}$. It is precisely this fact (that we ``only" have an embedding instead of an identification) that accounts for the inequality (as opposed to an actual equality) of cycles in the final conclusion of \cite{bartlettCompositio}. 

As alluded to above, the condition $\nabla_{\infty}$ however only captures those Breuil--Kisin modules that give rise to a \textit{rational} crystalline representation. To ensure that $Y^{\mu,\nabla_{\infty}}$ does give a resolution of $\X^{\mu}$, it is important to understand whether any $G_{K_{\infty}}$-stable $\mathbf{Z}_p$-lattice in a $\mathbf{Q}_p$-representation of Hodge type $\mu$ is $G_K$-stable. In this direction, we prove the following optimal result. We refer the reader to the body of the paper for a more precise statement. 

\begin{prop}[Proposition \ref{prop: G infty stable imply G K stable}]\label{prop: stable lattice intro}
Let $\mu=(\mu_{\tau})$ be regular Hodge type. Assume that
\begin{align*}
    \sum_{\tau|_{K_0}=\tau_0}\langle \alpha,\mu_{\tau}\rangle\leq p+e-1
\end{align*}
for all $\tau_0: K_0\hookrightarrow E$ and all roots $\alpha$ of $\check{G}$, and that the inequality is strict for some $\tau_0$. Then any $G_{K_{\infty}}$-stable $\mathbf{Z}_p$-lattice in a crystalline $\mathbf{Q}_p$-representation of Hodge type $\mu$ is in fact $G_K$-stable.
\end{prop}
As an ingredient to the proof of Proposition \ref{prop: stable lattice intro}, we prove the following new linear-algebraic classification of lattices in crystalline Galois representations of Hodge type $\leq p$ (without any restriction on the ramification degree $e$), which may be of independent interest. When $\check{G}=\mathrm{GL}_n$, this can be viewed as an extension of Breuil's classification of such lattices in terms of strongly divisible modules (which ``only'' works for Hodge type $\leq p-2$). 
\begin{prop}[{Theorem \ref{classification lattice}}]\label{prop: intro classification lattice}
    Let $\lambda\in X_*(\check{T})^+$ be a dominant cocharacter such that 
\begin{align*}
    \langle \alpha,\lambda\rangle\leq p
\end{align*}
for all roots $\alpha$. Then the embedding \eqref{eqn: kisin embedding intro} lifts to an equivalence between the category of crystalline representations $G_K\to\check{G}(\mathbf{Z}_p)$ of Hodge type $\lambda$, and the category of Breuil--Kisin modules $\fM$ of Hodge type $\lambda$ equipped with a $\varphi$-equivariant connection $\nabla: \fM\to \fM\otimes_{\fkS}S_{\max}\tfrac{du}{E(u)}$. 
\end{prop}
Here $S_{\max}:=\fkS[\tfrac{E(u)}{p}]^{\wedge}_p$; this can be thought of as an integral version of the ring $\O^{\mathrm{rig}}$ of convergent power series on the open unit disk over $K_0$ that appears in Kisin's work. 

We note that Proposition \ref{prop: intro classification lattice} entails in particular the statement that Kisin's monodromy operator $N_{\nabla}$ over $\O^{\mathrm{rig}}$ associated to a crystalline $\mathbf{Z}_p$-representation in fact extends to $S_{\max}$. This has been proven previously for all $p>2$, but only under an extra condition on the chosen uniformizer $\pi$ when $p=2$ (see \cite{bartlettCompositio}, \cite{GaoLiuSen}). Here we give a more conceptual proof that works uniformly for all $p$ by using Bhatt--Scholze prismatic theory; see Proposition \ref{prop: appendix summarize nabla}.   

With all the ingredients in place, the proof of Theorem \ref{main thm intro} is now straightforward. Namely, by Proposition \ref{prop: stable lattice intro}, there is a resolution $Y^{\mu,\nabla_{\infty}}\to \X^{\mu}$\footnote{The actual argument in the body of the paper is slightly different, but has the same spirit.}. Pulling and pushing the cycle identity in Theorem \ref{thm: intro cycle on model} along the local model diagram in Proposition \ref{prop intro local model} gives an analogous identity for the cycles of the $Y_{\mathbf{F}}^{\mu,\nabla_{\infty}}$. Pushing this along the proper map $Y^{\leq\mu,\nabla_{\infty}}_{\mathbf{F}}\to \X^{\leq\mu}_{\mathbf{F}}$ gives an identity
\begin{align*}
    [\X_{\mathbf{F}}^{\mu}]=\sum_{\lambda}m_{\lambda}[\X_{\mathbf{F}}^{\tilde{\lambda}}].
\end{align*}
Finally, pulling back this along the versal map $\Sp(R^{\mathrm{cris},\mu}_{\overline{\rho}}\otimes \mathbf{F})\to \X^{\mu}_{\mathbf{F}}$ gives the desired cycle identity at the level of crystalline lifting rings as in the statement of Theorem \ref{main thm intro}.
 %

\subsection{Notation}
\mysubsubsection{Rings} Let $K/\mathbf{Q}_p$ be a finite extension with ring of integers $\O_K$ and residue field $k\simeq \mathbf{F}_{p^f}$. Fix a uniformizer $\pi$ of $K$ with Eisenstein polynomial $E(u)$ of degree $e$. Let $E/\mathbf{Q}_p$ be a finite extension with ring of integers $\O$ and residue field $\mathbf{F}$; these will be the coefficient rings for our spaces and representations. We assume that $E$ contains a Galois closure of $K$. 

We fix $\sigma_0: K_0\hookrightarrow E$ so that the set of embeddings $K_0\hookrightarrow E$ (or also $k\hookrightarrow\mathbf{F}$) identifies with $\mathbf{Z}/f\mathbf{Z}$ via $j\mapsto \sigma_j:=\sigma_0\circ\varphi^{-j}$, where $\varphi$ is the $p$-Frobenius on $K_0$. For convenience, for each $j$, we label the $e$ embeddings $K\hookrightarrow E$ extending $\sigma_j$ by $k=1,2\ldots,e$ so that the set of all embeddings $K\hookrightarrow E$ is indexed by $(j,k)$ for $j\in\mathbf{Z}/f\mathbf{Z}$ and $1\leq k\leq e$. Correspondingly, we let $(\pi_{jk})_{1\leq k\leq e}$ be the images of $\pi$ under these embeddings. Thus, $E_j:=\sigma_j(E)=\prod_k (u-\pi_{jk})$ in $\O[u]$. Also, $W(k)\otimes \O\simeq \prod_j \O$ via $a\otimes b\mapsto (\sigma_j(a)b)_j$ as usual, and we let $\pi_k\in W(k)\otimes \O$ be the element corresponding to $(\pi_{jk})_{j}$ so that $E\otimes 1=\prod_k (u-\pi_k)$ in $(W(k)\otimes \O)[u]$. 

For a $\mathbf{Z}_p$-algebra $A$, we sometimes let $\fkS_A:=(W(k)\otimes_{\mathbf{Z}_p}A)[u]^{\wedge}_{E}$. When $A$ is $p$-adically complete, this identifies with the familiar ring $(W(k)\otimes A)[[u]]$ from $p$-adic Hodge theory (see Lemma \ref{lem: A[[u]] A p complete}). 

Fix an algebraic closure $\overline{K}$ of $K$ and write $G_K:=\mathrm{Gal}(\overline{K}/K)$ as usual. Fix a compatible system $\pi^{1/p^{\infty}}$ of $p$-power roots of $\pi$ in $\overline{K}$, and let $G_{K_{\infty}}:=\mathrm{Gal}(\overline{K}/K_{\infty})$ where $K_{\infty}:=K(\pi^{1/p^{\infty}})$. Fix also a compatible system $\epsilon=(\zeta_{p^n})_{n\geq 0}$ of primitive $p$-power roots of unity and write $\mu:=[\epsilon]-1\in A_{\inf}$ as usual.


\mysubsubsection{Reductive groups}
Let $G$ be a split reductive group (with connected fibers) over $\O_K$. For convenience, fix a pair $T\subseteq B$ of a split maximal torus and a Borel in $G$. Let $\Delta\subseteq \Phi^+\subseteq \Phi$ be the set of simple (resp. positive) roots for $(G,B,T)$ (with the usual convention that $\Phi^+$ is the roots appearing in $\mathrm{Lie}(B)$), and similarly $\Delta^{\vee}\subseteq (\Phi^{\vee})^+\subseteq \Phi^{\vee}$ for the coroots. 

We let $\check{G}/\mathbf{Z}_p$ be the pinned Langlands dual group of $G$. Then $\check{G}$ comes with canonical split maximal torus and Borel $\check{T}\subseteq \check{B}$ with a canonical identification $X_*(\check{T})\simeq X^*(T)$. We also identify $\Phi=\Phi^{\vee}_{\check{G}}$ (resp. $\Phi^{\vee}=\Phi_{\check{G}}$) with the set of coroots (resp. roots) of $\check{G}$, etc. 

There is a partial order on $X_*(\check{T})$ where $\mu\leq \lambda$ if $\lambda-\mu\in\sum_{\alpha\in \Phi^+}\mathbf{Z}_{\geq 0}\alpha$. A cocharacter $\mu\in X_*(\check{T})$ is called dominant (resp. regular dominant) if $\langle \alpha,\mu\rangle\geq 0$ (resp. $\langle \alpha,\mu\rangle>0$) for all positive roots $\alpha$ of $\check{G}$. Denote the set of dominant cocharacters by $X_*(\check{T})^+\simeq X^*(T)^+$.

For $\mu\in X_*(\check{T})^+$, let 
\begin{align*}
    h_{\mu}:=\max_{\alpha\in \Phi_{\check{G}}}\langle\alpha,\mu\rangle.
\end{align*}
Clearly $h_{\mu}=\max_{\text{$\alpha$ highest}}\langle\mu,\alpha\rangle$ where $\alpha$ runs over the highest roots of the irreducible root systems appearing in the root system for $\check{G}$. Since such $\alpha$ satisfies $\langle\alpha,\beta^{\vee}\rangle\geq 0$ for any $\beta\in \Phi_{\check{G}}^+$ (as otherwise $\alpha+\beta$ would be a root), it follows that if $\mu\leq \lambda$, then $h_{\mu}\leq h_{\lambda}$.

We assume that the root system of $G$ is irreducible (so that it has a unique highest root). This is simply to ensure that $h_{\mu_1}+h_{\mu_2}+\ldots h_{\mu_e}=h_{\mu_1+\ldots+\mu_e}$ for all dominant cocharacters $\mu_1,\ldots,\mu_e$. This assumption should not be necessary and the results below should hold under a bound on $h_{\mu_1+\ldots+\mu_e}$ (rather than $h_{\mu_1}+\ldots+h_{\mu_e}$) but we have not seriously pursued this. 

We assume that the derived subgroup of $G$ is simply connected. In particular, $G$ admits a twisting element, i.e., an element $\rho\in X^*(T)$ such that $\langle \rho,\alpha^{\vee}\rangle=1$ for all $\alpha\in \Delta_G^{\vee}$. 

Lie algebras of groups will be denoted with the corresponding lower-case fraktur letters (e.g. $\check{\g}$ denotes the Lie algebra of $\check{G}$). For a ring $R$, we often write $\check{\g}(R):=\check{\g}\otimes R$, or equivalently, the Lie algebra of $\check{G}_R$. We will also sometimes consider the Lie algebra of more general group-valued functors such as the loop group $L\check{G}$ in Subsection \ref{section: affine grassmannian} below. For instance, $(\lie L\check{G})(A)\simeq \check{\g}(\fkS_A[\tfrac{1}{E}])$.

For $\lambda_j\in X_*(\check{T})$, we write $\widetilde{\lambda}_j:=(\lambda_j+\rho,\rho,\ldots,\rho)\in X_*(\check{T})^e$. For $\lambda=(\lambda_{\overline{\sigma}})_{\overline{\sigma}: k\hookrightarrow\mathbf{F}}$, we write $\widetilde{\lambda}$ be the tuple in $(X_*(\check{T}))_{\sigma: K\hookrightarrow E}$ whose $j$th component is $\widetilde{\lambda}_j$ (recalling our numbering above of the embeddings $K\hookrightarrow E$).

For a ring $A$, we let $\mathrm{Rep}_{A}\check{G}$ be the category of algebraic representations of $\check{G}$ on finite projective $A$-modules. 
\mysubsubsection{Stacks}
If $\C/\Spf(\mathbf{Z}_p)$ is a functor defined on $p$-nilpotent rings, and $A$ is a $p$-adically complete (but not necessarily $p$-nilpotent) ring, we abusively write $\C(A)$ for $\C(\Spf(A))=\lim_n \C(A/p^n)$ if there is no potential confusion. If $\F$ is a functor on $\O$-algebras, we denote by $\F^{\wedge}_{p}$ the $p$-adic completion of $\F$, i.e. $\F$ but viewed as a functor on $p$-nilpotent $\O$-algebras. 
\subsection{Acknowledgements}
We are grateful to Bao Le Hung for many helpful discussions and suggestions, and for his encouragement to improve the bounds in an earlier version of this paper. We also acknowledge the influence of the papers \cite{bartlettCompositio} and \cite{BaoFeng1} on the present work. D.P. thanks Ariane M\' ezard, Stefano Morra and David Savitt for helpful conversations. We would also like to thank Robin Bartlett for useful comments on an earlier version. This work was started while D.P. was supported by the Simons Collaboration on Perfection in Algebra, Geometry, and Topology. The examples in Remarks \ref{rmk: stable lattice counterexample GLS} (2)(ii) and \ref{rmk: counter example PGL2} were found by AI models. 
\section{Preliminaries}
\subsection{Torsors}
Let $H$ be a flat finite type affine group scheme over $\mathbf{Z}_p$. In what follows, all $H$-torsors are with respect to the {fppf} topology. When $H$ is smooth, any such $H$-torsor is trivial \' etale locally. 

\begin{lem}\label{lem: trivial torsor}
    Let $H$ be a smooth affine group scheme over $\mathbf{Z}_p$ with connected fibers. If $A$ is a complete local Noetherian $\mathbf{Z}_p$-algebra with finite residue field, then any $H$-torsor on $\Sp(A)$ is trivial. 
\end{lem}
On the other hand, we note that unlike the case of $\mathrm{GL}_n$, there may exist non-trivial $H$-torsors on $\Sp(E)$ even for $H$ split connected reductive. 

\subsection{Tannakian formalism}
Let $H$ be a flat finite type affine group scheme over $\mathbf{Z}_p$. Let $\C$ be a $\mathbf{Z}_p$-linear exact $\otimes$-category. By definition, an $H$-object in $\C$ (or also, an object of $\C$ with $H$-structure) is a $\mathbf{Z}_p$-linear exact tensor functor 
\begin{align*}
    \omega: \mathrm{Rep}_{\mathbf{Z}_p}H\to \C.
\end{align*}
If $\C$ is in fact $\O$-linear (resp. $E$-linear), then an $H$-object in $\C$ can be equivalently defined as an $\O$-linear (resp. $E$-linear) exact tensor functor $\mathrm{Rep}_{\O}H$ (resp. $\mathrm{Rep}_E H$) into $\C$. We obtain the groupoid of $H$-objects with morphisms given by isomorphisms of tensor functors. We will often refer to $H$-objects by prepending an $H$ to the name of the category, e.g., $H$-Breuil–Kisin modules. 

 Consider the case where $\C:=\mathrm{Vect}(R)$ is the exact $\otimes$-category of finite projective $R$-modules, for a $\mathbf{Z}_p$-algebra $R$. Then given an $H$-torsor $P$ over $\Sp(R)$, there is associated an exact tensor functor $\omega: \mathrm{Rep}_{\mathbf{Z}_p}H\to \mathrm{Vect}(R)$ given by $W\mapsto \omega(W):=W\times^{H}P$. Conversely, given such a functor $\omega$, $\omega(\O(H))$ is naturally an $R$-algebra whose relative spectrum defines an $H$-torsor over $\Sp(R)$. (Here to make sense of $\omega(\O(H))$, we write $\O(H)$ as a filtered colimit of objects in $\mathrm{Rep}_{\mathbf{Z}_p}H$ and Ind-extend $P$.)

We then have the following fundamental result. 
\begin{theorem}[{cf. \cite[Thm. 4.8]{torsorBroshi}, \cite[Thm. 19.5.1]{Berkeley}}]\label{thm: torsorBroshi}
    The above constructions give mutual inverse equivalences between the categories of exact tensor functors $\mathrm{Rep}_{\mathbf{Z}_p}H\to \mathrm{Vect}(R)$ and the category of $H$-torsors on $\Sp(R)$.
\end{theorem}
\begin{remark}\label{rem: lie algebra via tannaka}
    For any $\mathbf{Z}_p$-algebra $A$, giving an element $X\in (\mathrm{Lie}H)(A)$ is equivalent to giving endomorphisms $X_A\in \mathrm{End}_A(V_A)$ for $V\in \mathrm{Rep}_{\mathbf{Z}_p}H$ that are compatible with exact sequences and tensor products. (The forward direction simply sends $X$ to its image under the map $d\rho: \lie H\to \mathrm{End}(V)$ for each representation $\rho: H\to \mathrm{GL}(V)$.) This follows from the identification $H(A)=\underline{\mathrm{Aut}}^{\otimes}(\omega_{\mathrm{triv}})$ for the fiber functor $\omega_{\mathrm{triv}}: V\mapsto V\otimes_{\mathbf{Z}_p}A$ and the definition $(\mathrm{Lie}H)(A)=\ker(H(A[\epsilon])\to H(A))$. 
    
    Recall also that when $H/\mathbf{Z}_p$ is smooth, $(\mathrm{Lie}H)(A)\simeq \h\otimes A$. 
\end{remark}

Let $A$ be an $E$-algebra and let $\omega: \mathrm{Rep}_EH\to \mathrm{Vect}(A)$ be a fiber functor. Let $H':=\underline{\mathrm{Aut}}^{\otimes}(\omega)$. 

\mysubsubsection{}\label{subsub inner form} If $A\to A'$ is an \' etale cover trivializing the associated $H$-torsor, then there is an isomorphism $H'_{A'}\simeq H_{A'}$, which up to $H(A')$-conjugation is independent of the choice of the trivialization. 
\mysubsubsection{} An $H$-grading on $\omega$ is a factorization of $\omega$ through the (exact $\otimes$-)category of $(\mathbf{Z}$-)graded vector bundles on $\Sp(A)$. Equivalently, this amounts to giving a grading on $\omega(W)$ for each $W\in\mathrm{Rep}_{\mathbf{Z}_p}H$, compatibly with exact sequences and tensor products. This also amounts to the datum of a cocharacter $\lambda: \mathbf{G}_m\to \underline{\mathrm{Aut}}^{\otimes}(\omega)$, by letting $t\in\mathbf{G}_m$ act on $\omega(W)_n$ via multiplication by $t^n$.

\mysubsubsection{}\label{subsub: H filtration} An $H$-filtration on $\omega$ is a factorization of $\omega$ through the category $\mathrm{Fil}_A$ of filtered vector bundles on $\Sp(A)$, i.e., finite projective $A$-modules with an exhaustive and separated\footnote{A filtration $(\mathrm{Fil}^nV)_n$ is exhaustive if $\cup_n \mathrm{Fil}^nV=V$, and separated if $\cap_n \mathrm{Fil}^nV=0$.} (decreasing) filtration by $A$-direct summands. An $H$-grading gives rise to an $H$-filtration by $\mathrm{Fil}^n\omega(W):=\bigoplus_{m\geq n}\omega(W)_{m}$. An $H$-filtration is called split if it arises in this way. By the above discussion, one obtains in this case a cocharacter $\lambda: \mathbf{G}_m\to H'$, which is in fact independent of the choice of the $H$-grading up to $H'(A)$-conjugation. If $H$ is connected reductive, then any $H$-filtration splits by \cite[Prop. 2.2.5 (3)]{RivanoTannaka}. Thus in this case, any $H$-filtration on $\omega$ has a well-defined $H'(A)$-conjugacy class of cocharacters $\mathbf{G}_m\to H'$.

\subsection{Rational \texorpdfstring{$p$}{p}-adic Hodge theory}
Let $H$ be a split connected reductive group over $\mathbf{Z}_p$. Let $B$ be a finite $E$-algebra. By definition, a (continuous) representation $\rho: G_K\to H(B)$ is called crystalline if $\rho(V)$ is crystalline for any algebraic representation $V\in \mathrm{Rep}_EH$. As the property of being crystalline is stable under tensor products, duals and subquotients, it suffices to check this on a single faithful representation $V$. The collection of such $\rho$ is naturally a groupoid by declaring $\mathrm{Hom}(\rho,\rho')$ to be the set of $h\in H(B)$ such that $\rho'=h\rho h^{-1}$. For a finite flat $\O$-algebra $A$, we then say that a representation $\rho: G_K\to H(A)$ is crystalline if $\rho[\tfrac{1}{p}]: G_K\to H(A[\tfrac{1}{p}])$ is crystalline. 

It is clear from the definition that any crystalline representation $\rho: G_K\to H(B)$ gives rise to an $H$-object of $\C$, the category of crystalline representations of $G_K$ on finite projective $B$-modules. More precisely, this assignment identifies the category of such $\rho$ with the subcategory of $H$-objects in $\C$ whose underlying $H$-torsor (via the equivalence in Theorem \ref{thm: torsorBroshi}) is trivial. We will identify $\rho$ with the associated $H$-object and accordingly call them $H$-crystalline representations.  

\begin{defn}
A Hodge type for $H$ is a collection $[\mu_{\tau}]_{\tau}$ of $H(\overline{E})$-conjugacy classes of cocharacters of $H_{\overline{E}}$ indexed by embeddings $\tau: K\hookrightarrow E$.     
\end{defn}
Let $\rho: G_K\to H(B)$ be a crystalline representation. Composing with the usual $D_{\mathrm{dR}}$ functor defines an $H$-filtration $(\omega_{\tau}): \mathrm{Rep}_EH\to\mathrm{Fil}_{K\otimes_{\mathbf{Q}_p}B}\simeq \prod_{\tau: K\hookrightarrow E}\mathrm{Fil}_B$. Abusively denote by $(\omega_{\tau})$ the underlying $H$-torsor and let $H'_{\tau}:=\underline{\mathrm{Aut}}^{\otimes}(\omega_{\tau})$. For each closed point $x$ of $\Sp(B)$, its residue field is a finite extension of $E$, and it follows from \textsection\ref{subsub inner form}, \textsection\ref{subsub: H filtration} that there is associated to $\omega_{\tau}$ a well-defined $H(\overline{E})$-conjugacy class of cocharacters $\mathbf{G}_m\to (H'_{\tau})_{\overline{E}}\simeq H_{\overline{E}}$. 
\begin{defn}
    We say that $\rho$ is of Hodge type $[\mu]$ if for all closed points $x$ of $\Sp(B)$ and all $\tau$ , the above conjugacy class is given by $[\mu_{\tau}]$. 
\end{defn}
Thus if $\Sp(B)$ is connected, i.e., if $B$ is local, then any such $\rho$ has a well-defined Hodge type. We also note that $\rho$ is of Hodge type $\mu$ if and only if $\rho(V)$ is of Hodge type $\chi\circ\mu$ for \emph{all} representations $\chi: H_E\to \mathrm{GL}(V)$.  

For fixed split maximal torus and Borel ${T}\subseteq B$ of $H$, we will often identify $\mu$ with a collection of elements in $X_*(T)^+$ indexed by $\tau: K\hookrightarrow E$. It then makes sense to say $\mu\leq\lambda$ for Hodge types $\mu$ and $\lambda$. 

\section{Affine Grassmannians}\label{section: affine grassmannian}
\subsection{Affine Grassmannians}
Recall that $(\check{G},\check{B},\check{T},\{X_{\alpha}\})$ is the (pinned) Langlands dual group of $G$, viewed as a split reductive group over $\mathbf{Z}_p$. 
\begin{defn}
    We let $\mathrm{Gr}_{\check{G}}$ be the functor taking an $\O$-algebra $A$ to the set of isomorphism classes of pairs $(\E,\beta)$, where
\begin{itemize}
    \item $\E$ is a $\check{G}$-torsor over $\fkS_A:=(W(k)\otimes_{\mathbf{Z}_p}A)[u]^{\wedge}_{E}$, and 
    \item $\beta: \E_0[\tfrac{1}{E}]\simeq \E[\tfrac{1}{E}]$ is a trivialization (where $\E_0$ denotes the trivial $\check{G}$-torsor).
\end{itemize}
This is an fppf sheaf, and is represented by an ind-projective ind-scheme over $\Sp(\O)$ by e.g. \cite[Thm. 4.2.11]{LevinLocalModel}. 

Similarly, for each $j\in\mathbf{Z}/f\mathbf{Z}$, let $\mathrm{Gr}_{\check{G},j}$ be the functor classifying pairs $(\E,\beta)$ where $\E$ is a $\check{G}$-torsor on $A[u]^{\wedge}_{E_j}$ and $\beta$ is a trivialization of $\E[\tfrac{1}{E_j}]$. Over $\mathbf{F}$, each $\gr_{\check{G},j,\mathbf{F}}$ is simply the usual affine Grassmannian for $\check{G}_{\mathbf{F}}$ with loop variable $u$. Also, $\mathrm{Gr}_{\check{G}}\simeq \prod_j\mathrm{Gr}_{\check{G},j}$. For each $1\leq k\leq e$, let $\gr_{\check{G},jk}$ be the affine Grassmannian for $\check{G}_E$ with loop variable $u-\pi_{jk}$.
\end{defn}
Let $L\check{G}$ and $L^+\check{G}$ be the group functors defined by $L\check{G}(A):=\check{G}(\fkS_A[\tfrac{1}{E}])$ and $L^+\check{G}(A):=\check{G}(\fkS_A)$ for $\O$-algebras $A$. Similarly, we define $L\check{G}_j, L^+\check{G}_j$. There is a right action of $L\check{G}$ on $\mathrm{Gr}_{\check{G}}$ by scaling the trivialization $\beta$: $((\E,\beta),g)\mapsto (\E,\beta g)$. The map $L\check{G}\to\gr_{\check{G}}$ taking $g\in L\check{G}$ to the point $(\E_0,\E_0[\tfrac{1}{E}]\xrightarrow{g}\E_0[\tfrac{1}{E}])$ is equivariant for the right actions of $L\check{G}$, and moreover factors through a monomorphism
$L^+\check{G}\backslash L\check{G}\hookrightarrow \mathrm{Gr}_{\check{G}}$. The essential image consists of pairs $(\E,\beta)$ where the $\check{G}$-torsor $\E$ is trivial {fppf} locally on $\Sp(A)$. 
\begin{remark}\label{rmk: torsor not trivial}
Unlike the unramified case where $A[u]^{\wedge}_E$ is a power series ring over $A$, we do not know whether any $\check{G}$-torsor over $A[u]^{\wedge}
_E$ is trivial locally on $\Sp(A)$ in general. Consequently, it is not clear whether $\gr_{\check{G}}$ can be identified with $L^+\check{G}\backslash L\check{G}$. This is nevertheless true if either $A$ is $p$-adically complete (see Lemma \ref{lem: A[[u]] A p complete}) or is an $E$-algebra (see \eqref{eqn: A[[u]] A over E}), and fortunately these will suffice for our arguments. 
\end{remark}
\begin{lem}\label{lem: A[[u]] A p complete}
Let $A$ be a ring and $E$ be a monic polynomial in $A[u]$ with $E\equiv u^e\bmod{p}$ for some $e\geq 1$. If $A$ is $p$-adically complete, then $A[u]^{\wedge}_{E}\simeq A[[u]]$ via the natural map. 
\end{lem}
\begin{proof}
    Since $A$ is $p$-adically complete, $A[[u]]$ is easily seen to be $E$-adically complete, so there is indeed a natural map $A[u]^{\wedge}_{E}\to A[[u]]$. We claim that $A[u]^{\wedge}_{E}$ is $p$-adically complete. We have $A[u]^{\wedge}_{E}=\lim_n A[u]/E^n=R\lim_n A[u]/E^n$ (as the transition maps in the inverse system are all surjective). Since $E$ is monic, each $A[u]/E^n$ is finite free over $A$, hence also $p$-adically complete. In particular the derived limit $A[u]^{\wedge}_{E}$ is derived $p$-complete. Since each $A[u]/E^n$ is $p$-adically separated, so is the limit $\lim_n A[u]/E^n$. Thus $A[u]^{\wedge}_{E}$ is $p$-adically complete by \cite[\href{https://stacks.math.columbia.edu/tag/091T}{Tag 091T}]{stacks-project}, and hence identifies with $A[u]^{\wedge}_{(p,E)}\simeq A[u]^{\wedge}_{(p,u)}\simeq A[[u]]$.  
\end{proof}
\mysubsubsection{} If $A$ is an $E$-algebra, then
\begin{align*}
    A[u]/E_j^n\simeq\prod_{1\leq k\leq e} A[u]/(u-\pi_{jk})^n,
\end{align*}
and taking limit over $n$ yields 
\begin{align}\label{eqn: A[[u]] A over E}
A[u]^{\wedge}_{E_j}\simeq \prod_k A[[u-\pi_{jk}]].
\end{align}
Thus $(\gr_{\check{G},j})_E\simeq \prod_{1\leq k\leq e} \mathrm{Gr}_{\check{G},jk}$.

\subsection{Schubert varieties} Let $\lambda=(\lambda_{jk})_{j,k}$ be a tuple of dominant cocharacters for $\check{G}$. As usual, we have an $E$-point $(u-\pi_{jk})^{\lambda_{jk}}$ of $\gr_{\check{G},jk,E}$ and the open Schubert variety $S^{\circ}(\lambda_{jk})_E$ is by definition its $L^+\check{G}_{jk,E}$-orbit. This is a geometrically connected smooth quasi-projective $E$-scheme. 

We also let $L\check{G}^{\lambda_{jk}}_{E}:=L^+\check{G}_{jk}(u-\pi_{jk})^{\lambda_{jk}}L^+\check{G}_{jk}$ so that $S^{\circ}(\lambda_{jk})_E=L^+\check{G}_{jk}\backslash L\check{G}_E^{\lambda_{jk}}$. Similarly, let $L\check{G}^{\lambda}_E:=\prod_{j,k}L\check{G}^{\lambda_{jk}}_E$. 

\begin{defn}[Mixed characteristic Schubert varieties] For $\lambda_j=(\lambda_{jk})_{k}$ in $(X_*(\check{T})^+)^e$, let $Y_{\leq \lambda_j}$ be the scheme-theoretic image of 
\begin{align*}
    \prod_{1\leq k\leq e} S^{\circ}(\lambda_{jk})_E\hookrightarrow \prod_k \gr_{\check{G},jk,E}\simeq \gr_{\check{G},j,E}\to \gr_{\check{G},j}.
\end{align*}
For $\lambda\in (X_*(\check{T})^+)_{\tau: K\hookrightarrow E}$, let $Y_{\leq\lambda}:=\prod_j Y_{\leq \lambda_j}$ inside $\gr_{\check{G}}=\prod_j \gr_{\check{G},j}$.
\end{defn}
\begin{prop}[{\cite{PappasZhu}, \cite{LevinLocalModel}}]
    If $p\nmid |\pi_1(\check{G}^{\mathrm{der}})|$, then the special fiber $Y_{\leq \lambda_j,\mathbf{F}}$ identifies with the closed Schubert variety $S(\sum_k \lambda_{jk})_{\mathbf{F}}$ inside $\mathrm{Gr}_{\check{G}_{\mathbf{F}}}$.
\end{prop}
\begin{lem}\label{lem: Pappas Zhu weaker}
    We have $S(\sum_k \lambda_{jk})_{\mathbf{F}}=(Y_{\leq\lambda_j,\mathbf{F}})_{\mathrm{red}}$ inside $\mathrm{Gr}_{\check{G}_{\mathbf{F}}}$, where the LHS is the closed Schubert variety for $\sum_k \lambda_{jk}$. 
\end{lem}
\begin{proof}
Since $j$ is fixed, we may assume $f=1$ and omit the subscript $j$. The case $e=1$ is standard. The general case follows from this by using a convolution as follows. Let $\mathrm{Gr}^{\mathrm{conv}}_{\check{G}}$ be the functor whose $A$-points classify $\check{G}$-torsors $\E_1,\E_2$ over $\Sp(A[u])$ together with isomorphisms $\beta_1: \E_0[\tfrac{1}{u-\pi_1}]\simeq \E_1[\tfrac{1}{u-\pi_1}]$ and $\beta_2: \E_1[\tfrac{1}{(u-\pi_2)\ldots (u-\pi_e)}]\simeq \E_2[\tfrac{1}{(u-\pi_2)\ldots (u-\pi_e)}]$. Then $(\E_1,\E_2,\beta_1,\beta_2)\mapsto (\E_2,\beta_2\circ\beta_1)$ induces a morphism $\mathrm{Gr}_{\check{G}}^{\mathrm{conv}}\to \mathrm{Gr}_{\check{G}}$\footnote{Here we use Beauville--Laszlo to view points of $\mathrm{Gr}_{\check{G}}$ as torsors over $\Sp(A[u])$ with a trivialization after inverting $E$.}. 

Since any torsor $\E_1$ over $A[u]$ with $\E_1[\tfrac{1}{u-\pi_1}]$ trivial as above is necessarily (locally) trivial on $\Sp(A)$ by (the proof of) \cite[Thm. 1.7]{KestitusPresheafQuotient}, by trivializing $\E_1$ we see that $\mathrm{Gr}_{\check{G}}^{\mathrm{conv}}$ identifies with $\mathrm{Gr}_{e-1}\times^{L_1^+\check{G}}L_1\check{G}$ where $\mathrm{Gr}_{e-1}$ is defined similarly to $\mathrm{Gr}_{\check{G}}$ but using $(\pi_2,\ldots,\pi_e)$ and $L_1\check{G}_{1}$ is defined using $\pi_1$ (i.e. $L_1\check{G}(A)=\check{G}(A[u][\tfrac{1}{u-\pi_1}])$), etc. Let $Z:=Y_{\leq (\lambda_2,\ldots,\lambda_e)}\times^{L^+_1\check{G}}L\check{G}_1^{\leq \lambda_1}$. This is an $\O$-flat closed subscheme of $\mathrm{Gr}_{\check{G}}^{\mathrm{conv}}$ and there is a proper map $Z\to Y_{\leq (\lambda_1,\ldots,\lambda_e)}$, which becomes an isomorphism after $\otimes_{\O}E$. In particular, $Z_{\mathbf{F}}\to Y_{\leq (\lambda_1,\ldots,\lambda_e),\mathbf{F}}$ is surjective. The lemma now follows by induction on $e$ and the standard fact that the convolution map $L^+\check{G}_{\mathbf{F}}\backslash L^+\check{G}_{\mathbf{F}}^{\leq \lambda_e}\times^{L^+\check{G}_{\mathbf{F}}}\times \ldots \times^{L^+\check{G}_{\mathbf{F}}}L^+\check{G}_{\mathbf{F}}^{\leq \lambda_1}\to \mathrm{Gr}_{\check{G}_{\mathbf{F}}}$ surjects onto $L^+\check{G}_{\mathbf{F}}\backslash L\check{G}_{\mathbf{F}}^{\leq \lambda_1+\ldots +\lambda_e}=S(\lambda_1+\ldots+\lambda_e)_{\mathbf{F}}$. 
\end{proof}
\begin{remark}
 When  $p\nmid |\pi_1(\check{G}^{\mathrm{der}})|$, $Y_{\leq \lambda_j,\mathbf{F}}$ is in fact reduced and so identifies with $S(\sum_k \lambda_{jk})_{\mathbf{F}}$ (see \cite{PappasZhu}, \cite{LevinLocalModel}). For our purposes, it will be sufficient to know the weaker statement above.  
\end{remark} 
We let $L\check{G}^{\leq\lambda}$ be the inverse image of $Y_{\leq\lambda}$ under the natural map $L\check{G}\to \gr_{\check{G}}$. (Thus, this is a functor on all, not necessarily $p$-adically complete, $\O$-algebras.) 

If $\F$ is a functor on $\O$-algebras, then for a $p$-adically complete ring $A$, there is a natural map $\F(A)\to \F^{\wedge}_{p}(\Spf(A))=\lim_n \F(A/p^n)$. In general, this is not an isomorphism. As we now explain, $L\check{G}^{\leq \lambda}$ does have this property (but not $L\check{G}$). 
\begin{lem}\label{lem: Bhatt algebraization}
    For each $p$-adically complete ring $A$, the map $L\check{G}^{\leq\lambda}(A)\to \lim_n L\check{G}^{\leq\lambda}(A/p^n)$ is a bijection. More generally, the same holds for any closed subfunctor of $L\check{G}^{\leq\lambda}$.
\end{lem}
In particular, for a $p$-adically complete ring $A$, it is unambiguous to speak of an $A$-point of $L\check{G}^{\leq\lambda}$: there is no difference between its $\Sp(A)$- and $\Spf(A)$-points. We find it helpful to note this, especially in later discussions with Breuil--Kisin modules. 

\begin{proof}
By Lemma \ref{lem: A[[u]] A p complete}, $(W(k)\otimes A)[u]^{\wedge}_{E}\simeq (W(k)\otimes A)[[u]]$. Injectivity follows from the fact that $(W(k)\otimes A)[[u]][\tfrac{1}{E}]$ is $p$-adically separated. For surjectivity, we need to show that any compatible system in $g_n\in L\check{G}^{\leq\lambda}(A/p^n)$ comes from $L\check{G}^{\leq\lambda}(A)$. By definition, the image of $g_n$ under the natural map $\psi: L\check{G}\to \gr_{\check{G}}$ gives an $A/p^n$-point of $Y_{\leq\lambda}$. Since the latter is a (projective) $\O$-scheme, $Y_{\leq\lambda}(A)=\lim_n Y_{\leq \lambda}(A/p^n)$ (see e.g. \cite{BhattAlgebraization}). Thus, the $\psi(g_n)$ comes from an $A$-point of $Y_{\leq\lambda}\subseteq \gr_{\check{G}}$, say $(\E,\beta)$ where $\E$ is a $\check{G}$-bundle on $(W(k)\otimes A)[u]^{\wedge}_{E}\simeq (W(k)\otimes A)[[u]]$ and $\beta: \E[\tfrac{1}{E}]\simeq \E_0[\tfrac{1}{E}]$ is a trivialization. By construction, there is an isomorphism $\theta_n: \E/p^n\simeq \E_0/p^n$ so that the diagram 
\begin{displaymath}
    \begin{tikzcd}
        (\E/p^n)[\tfrac{1}{E}]\ar[dr,"{\beta/p^n}","\simeq"']\ar[rr,"{{\theta_n}[\tfrac{1}{E}]}","\simeq"'] & & (\E_0/p^n)[\tfrac{1}{E}]\ar[dl,"{g_n}"]\\
        & (\E_0/p^n)[\tfrac{1}{E}]
    \end{tikzcd}
\end{displaymath}
(Here we write $\E/p^n$ for the $\check{G}$-bundle over $(W(k)\otimes A/p^n)[[u]]$ induced by $\E$, etc.) Since the $(g_n)_n$ are compatible, it follows that the $\theta_n[\tfrac{1}{E}]$ (and hence the $\theta_n$, as $A[[u]]\hookrightarrow A[[u]][\tfrac{1}{E}]$) are also compatible, and so lift to a trivialization $\E\simeq \E_0$ over $W(k)\otimes A[[u]]$. Under this identification, the trivialization $\beta$ is then given by an element $g\in L\check{G}(A)$, which lifts each $g_n\in L\check{G}(A/p^n)$. Since $(\E,\beta)\in Y_{\leq \lambda}(A)$, we in fact have $g\in L\check{G}^{\leq \lambda}(A)$.

Now let $\F\hookrightarrow L\check{G}^{\leq\lambda}$ be a closed subfunctor. By the case of $L\check{G}^{\leq\lambda}$, it suffices to show that a point $x: \Sp(A)\to L\check{G}^{\leq\lambda}$ factors through $\F$ if $x|_{\Sp(A/p^n)}$ does for all $n$. This amounts to showing that the closed immersion $\Sp(A)\times_{L\check{G}^{\leq\lambda}}\F\hookrightarrow \Sp(A)$ is an isomorphism. By assumptions, it is an isomorphism mod $p^n$. Thus, if $I$ denotes its ideal sheaf, then $I\subseteq p^nA$ for all $n$, and so $I=0$, as wanted.
\end{proof}
\subsection{Models}
The action of $\check{G}_E$ on $\E_{\lambda_{jk}}=(u-\pi_{jk})^{\lambda_{jk}}$ induces a closed immersion $\check{P}_{\lambda_{jk}}\backslash \check{G}_E\hookrightarrow S^{\circ}(\lambda_{jk})_E$. Here $\check{P}_{\lambda_{jk}}$ is the parabolic subgroup of $\check{G}_E$ generated by $\check{T}_E$ and the root subgroups $U_{\alpha}$ with $\langle \alpha,\lambda_{jk}\rangle\geq 0$. We also sometimes write $\mathrm{Fl}_{\lambda_{jk}}$ or $\mathrm{Fl}_{\lambda_{\tau}}$ for $\check{P}_{\lambda_{jk}}\backslash \check{G}_E$ where $\tau: K\hookrightarrow E$ is the embedding corresponding to $(j,k)$ (``$\mathrm{Fl}$" stands for flag variety).
\begin{defn}
(1) Let $M_{\lambda_j}$ be the scheme-theoretic image of
    \begin{align*}
        \prod_k (\check{P}_{\lambda_{jk}}\backslash \check{G})\hookrightarrow \prod_k \gr_{\check{G},jk,E}\simeq (\gr_{\check{G},j})_E\to \gr_{\check{G},j},
    \end{align*}
    and $M_{\lambda}:=\prod_j M_{\lambda_j}$ inside $\prod_j \gr_{\check{G},j}=\gr_{\check{G}}$. 

(2) Let $L\check{G}^{\lambda,\nabla_{0}}$ be the inverse image of the closed subscheme $M_{\lambda}$ under the map $L\check{G}\to \gr_{\check{G}}$. (The notation $\nabla_0$ will be justified by Lemma \ref{lem: nabla_0 cut flag variety} below.)
\end{defn}
Clearly $M_{\lambda,\mathbf{F}}\hookrightarrow Y_{\leq \lambda,\mathbf{F}}$ is a closed subscheme. By construction $M_{\lambda,\mathbf{F}}$ is a projective $\mathbf{F}$-scheme, which is moreover equidimensional of dimension $\sum_{\tau: K\hookrightarrow E}\dim\mathrm{Fl}_{\lambda_{\tau}}$ by Lemma \ref{lem: generic fiber equidim imply special fiber} below. 
\begin{lem}\label{lem: generic fiber equidim imply special fiber}
    Let $X$ be a finite type, flat $\O$-scheme with special fiber $X_{\mathbf{F}}\ne \emptyset$. If the generic fiber $X_{E}$ is equidimensional, then $X_{\mathbf{F}}$ is also equidimensional of the same dimension.
\end{lem}
\begin{proof}
    Let $d:=\dim X_E\geq 0$. Assuming that $\dim X_{\mathbf{F}}=d$, we will show that $X_{\mathbf{F}}$ is equidimensional. Since this is a finite type scheme over a field, it suffices to show that $\dim_xX_{\mathbf{F}}=d$ for any point $x\in X_{\mathbf{F}}$. Applying upper semi-continuity of fiber dimension \cite[\href{https://stacks.math.columbia.edu/tag/0DRQ}{Tag 0DRQ}]{stacks-project} to the morphism $X\to \Sp(\O)$, there is an open $U$ of $X$ containing $x$ so that $\dim_{x'} X_{f(x')}\leq \dim_{x}X_{f(x)}=\dim_x X_{\mathbf{F}}$ for all $x' \in U$. Since $X$ is $p$-flat, $X_E$ is dense in $X$, so there is some $\eta\in X_E\cap U$. Thus, $d=\dim X_{\mathbf{F}}\geq\dim_x X_{\mathbf{F}}\geq \dim_{\eta}X_E=\dim X_E=d$, by the assumption that $X_E$ is equidimensional.

    Finally, we show that $\dim X_{\mathbf{F}}=\dim X_E$. For (reduced) irreducible components $Z_i$ of $X_E$, the flat closures $\overline{Z}_i$ exhaust the irreducible components of $X$ (as $X$ is flat). Thus, replacing $X$ by $\overline{Z}_i$, we may assume that $X$ is irreducible and then also that $X_{\mathbf{F}}\ne\emptyset$. In this case, the result follows from \cite[Lem. 14.3.10]{EGAIV3}.
\end{proof}
\subsection{\texorpdfstring{The map $\dlog$}{The map dlog}}
We now recall the ``logarithmic derivative'' map $\dlog: L\check{G}\to \lie\;L\check{G}$. This will be used to define a certain algebraic approximation $\nabla_0$ of Kisin's monodromy condition $\nabla_{\infty}$ from $p$-adic Hodge theory.%

In the case $\check{G}=\mathrm{GL}_n$, define $\dlog(C):=\tfrac{dC}{du}C^{-1}$\footnote{\label{dlog different convention}This differs with \cite{bartlettCompositio} (where $\dlog(C)=C^{-1}\tfrac{dC}{du}$) as we consider affine Grassmannians as right cosets.}\footnote{Since $\tfrac{d}{du}(E^n(W(k)\otimes A)[u])\subseteq E^{n-1}(W(k)\otimes A)[u]$, the map $\tfrac{d}{du}$ on $(W(k)\otimes A)[u]$ indeed extends naturally to $\fkS_A=(W(k)\otimes A)[u]^{\wedge}_{E}$, and then to $\fkS_A[\tfrac{1}{E}]$.} for $C\in L\check{G}(A)=\mathrm{GL}_n(\fkS_A[\tfrac{1}{E}])$. As usual, we now use the Tannakian formalism to extend this construction to general $\check{G}$. Namely, for each $\O$-algebra $A$ and each $g\in \check{G}(\fkS_A[\tfrac{1}{E}])$, we define $\dlog(g)\in \check{\g}(\fkS_A[\tfrac{1}{E}])$ to be the element corresponding to the rule taking a representation $(\rho,V)\in \mathrm{Rep}_{\O}\check{G}$ to the element 
\begin{align*}
    \tfrac{d}{du}(\rho(g))\rho(g)^{-1}\in\mathrm{End}(V\otimes_{\O}\fkS_A[\tfrac{1}{E}]). 
\end{align*}
(See Remark \ref{rem: lie algebra via tannaka}.) Similarly, one defines $\dlog$ on $L\check{G}_j$ for each $j\in\mathbf{Z}/f\mathbf{Z}$ so that $\dlog=\prod_j \dlog$ under the identification $L\check{G}=\prod_j L\check{G}_j$.

Note that the above Tannakian definition of $\dlog$ works for any (not necessarily reductive) flat finite type affine group scheme $H$ over $\mathbf{Z}_p$. In particular, we can apply it to the additive group $\mathbf{G}_a$.
\begin{example}\label{ex: dlog for Ga}
    Let $H:=\mathbf{G}_a$. We claim that for $f\in LH(A)=\fkS_A[\tfrac{1}{E}]$, $\dlog(f)=\tfrac{df}{du}.$ It suffices to show that, for each representation $\rho: \mathbf{G}_a\to\mathrm{GL}(V)$ (with $V$ a finite free $\O$-module)
    the square 
    \begin{displaymath}
        \begin{tikzcd}
             \fkS_A[\tfrac{1}{E}]\ar[d,"f\mapsto \tfrac{df}{du}", swap] \ar[r,"\rho"] & \mathrm{GL}(V\otimes_{\O}\fkS_A[\tfrac{1}{E}])\ar[d,"g\mapsto \tfrac{dg}{du}g^{-1}"]\\
\fkS_A[\tfrac{1}{E}] \ar[r,"d\rho"] &\mathrm{End}(V\otimes_{\O}\fkS_A[\tfrac{1}{E}])
        \end{tikzcd}
    \end{displaymath}
    commutes. Indeed the representation $\rho$ is determined by the nilpotent endomorphism $d:=d\rho(1)\in\mathrm{End}_{\O}(V)$\footnote{A given $d$ arises from some $\rho$ if and only if $d^n$ is divisible by $n!$ for all $n$; this is the case if e.g. one works over $E$.}. Namely for an $\O$-algebra $R$ (e.g. $R=\fkS_A[\tfrac{1}{E}]$), $\rho(R)$ sends $f\in \mathbf{G}_a(R)$ to $\exp(f\otimes d)$ in $\mathrm{GL}(V\otimes R)$. The desired commutativity now follows easily by a direct computation.
\end{example}
We will need the following basic properties of the map $\dlog$.
\begin{lem}\label{lem: first properties dlog}
    \emph{(1)} For an $\O$-algebra $A$ and $g,h\in L\check{G}(A)$, we have 
    \begin{align*}
        \dlog(gh)=\dlog(g)+\mathrm{Ad}(g)(\dlog(h))
    \end{align*}
in $(\lie\;L\check{G})(A)$. (Here $\mathrm{Ad}$ denotes the adjoint action.)

    \emph{(2)} $\dlog(L^+\check{G})\subseteq \lie\;L^+\check{G}.$
    
\emph{(3)} For each $j,k$ and $\lambda\in X_*(\check{T})$, we have $\dlog((u-\pi_{jk})^{\lambda})\in (u-\pi_{jk})^{-1}\lie(\check{T})$.
\end{lem}
\begin{proof}
We may reduce to the case $\check{G}=\mathrm{GL}_n$ (Remark \ref{rem: lie algebra via tannaka}), where the results follow by a direct computation. 
\end{proof}
\begin{lem}\label{lem: estimate on dlog leq lambda}
Fix $j$, and let $\lambda_j=(\lambda_{jk})_{1\leq k\leq e}$ be a tuple of dominant cocharacters. Then
    \begin{displaymath}
        \dlog(L\check{G}_j^{\leq \lambda_j}(A))\subseteq \prod_{k}(u-\pi_{jk})^{-\max(1,h_{\lambda_{jk}})}(\lie\;L^+\check{G}_j)(A)\quad\text{in $(\lie \;L\check{G}_j)(A)$}
    \end{displaymath}
if either $A$ is $p$-flat or $p$-adically complete. 
\end{lem}
As in Remark \ref{rmk: torsor not trivial}, we do not know whether the lemma holds for arbitrary $\O$-algebras $A$.
\begin{proof}
As $j$ is fixed, we may assume $f=1$ and omit the subscript $j$ to simplify notation. We first reduce the case $A$ is $p$-adically complete to the case $A$ is $p$-flat. Let $L\check{G}^{\leq\lambda,\nabla}$ be the \textit{closed} subfunctor of $L\check{G}^{\leq \lambda}$ cut out by the inclusion in the lemma. This is indeed closed because $\tfrac{1}{E^h}A[u]^{\wedge}_{E}/A[u]^{\wedge}_{E}\simeq A[u]/E^h$ is a finite free $A$-module. Moreover, $L\check{G}^{\leq\lambda,\nabla}$ is stable under left multiplication by $L^+\check{G}$ by Lemma \ref{lem: first properties dlog} (1), and so descends to a closed subfunctor $L^+\check{G}\backslash L\check{G}^{\leq\lambda,\nabla}\hookrightarrow L^+\check{G}\backslash L\check{G}^{\leq\lambda}$. This last property allows us to work with \textit{finite type} spaces (cf. below).

We want to show that for any map $\Sp(A)\to L\check{G}^{\leq\lambda}$ with $p$-adically complete $A$, the closed immersion $L\check{G}^{\leq\lambda,\nabla}\times_{L\check{G}^{\leq\lambda}}\Sp(A)\hookrightarrow \Sp(A)$ (of schemes) is an isomorphism. It suffices to do this mod $p^n$, i.e., we may assume $A$ lives over $\O/p^n$. In turn, it suffices to show that the closed immersion $(L^+\check{G}\backslash L\check{G}^{\leq\lambda,\nabla})_{\O/p^a}\hookrightarrow (L^+\check{G}\backslash L\check{G}^{\leq \lambda})_{\O/p^a}\xrightarrow{\sim} Y_{\leq\lambda,\O/p^a}$ of finite type $\O/p^a$-schemes is an isomorphism. It suffices to show that they have the same points in any finite Artinian $\O$-algebras. As $Y_{\leq\lambda}$ is $\O$-flat, any such point of it comes from a point in a finite flat $\O$-algebra $A$ (see e.g. Corollary \ref{cor: lifting artinian pts stack}), which in turn comes from $L\check{G}^{\leq\lambda}(A)$ (as any $\check{G}$-torsor over $A[[u]]$ is trivial by Lemma \ref{lem: trivial torsor}). Thus, we have reduced the lemma to the case $A$ is a (finite) flat $\O$-algebra.

Again, we want to show that the closed immersion $L\check{G}^{\leq\lambda,\nabla}\times_{L\check{G}^{\leq\lambda}}\Sp(A)\hookrightarrow \Sp(A)$ is an isomorphism. Since $A$ is $\O$-flat, it suffices to do this after inverting $p$, i.e. that $L\check{G}^{\leq\lambda,\nabla}_E\hookrightarrow L\check{G}^{\leq\lambda}_E$ is an isomorphism. Again, it suffices to show that the closed immersion $(L^+\check{G}\backslash L\check{G}^{\leq\lambda,\nabla})_E\subseteq (L^+\check{G}\backslash L\check{G}^{\leq \lambda})_E\simeq S(\lambda)_E$ is an isomorphism. Since the target is a reduced finite type $E$-scheme, it suffices to check this on $\overline{E}$-valued points. As any $\check{G}$-torsor over $\overline{E}[[u-\pi_k]]$ is trivial, this is equivalent to $L\check{G}^{\leq\lambda,\nabla}(\overline{E})=L\check{G}^{\leq\lambda}(\overline{E})$. We have $L\check{G}^{\leq \lambda}_E=\prod_{1\leq k\leq e}L\check{G}_E^{\leq \lambda_k}$, and by the Bruhat decomposition, $L\check{G}^{\leq \lambda_k}(\overline{E})=\coprod_{\mu\leq\lambda_k}L^+\check{G}_k(\overline{E})(u-\pi_k)^{\mu}L^+\check{G}_k(\overline{E})$. Thus, using Lemma \ref{lem: first properties dlog}, it remains to show that for each $\mu\leq\lambda_k$, $\mathrm{Ad}((u-\pi_k)^{\mu})((\lie\;L^+\check{G}_k)(\overline{E}))\subseteq (u-\pi_k)^{-h_k}(\lie\;L^+\check{G}_k)(\overline{E})$. This follows from the decomposition $(\lie\;L^+\check{G}_k)(\overline{E})=\check{\t}[[u-\pi_k]]\oplus\oplus_{\alpha\in \Phi}\check{\g}_{\alpha}[[u-\pi_k]]$ since $\mathrm{Ad}((u-\pi_k)^{\mu})$ acts trivially on $\check{\t}[[u-\pi_k]]$, and acts by multiplication by $(u-\pi_k)^{\langle\alpha,\mu\rangle}$ on $\check{\g}_{\alpha}[[u-\pi_k]]$.
\end{proof}
The following lemma can be proved in a similar way (i.e. by reducing to checking on $\overline{E}$-points). 
\begin{lem}\label{lem: estimate Ad C leq lambda}
Fix $j$. Let $C\in L\check{G}_j^{\leq\lambda_j}(A)$. Then 
\begin{align*}
    \mathrm{Ad}(C)(\lie L^+\check{G}_j(A))\subseteq \prod_{k}(u-\pi_{jk})^{-h_{\lambda_{jk}}}\lie L^+\check{G}_j(A)
\end{align*}
if $A$ is $p$-flat or $p$-adically complete. 
\end{lem}

\begin{defn}
Let $L\check{G}^{\nabla_0}$ be the subfunctor of $L\check{G}$ consisting of $g\in L\check{G}(A)$ that satisfy the condition  
\begin{equation}
\dlog(g)\in \tfrac{1}{E}\check{g}(\fkS_A)\tag{$\nabla_0$}. 
\end{equation}
Since $\tfrac{\fkS_A[\tfrac{1}{E}]}{\fkS_A}$ is projective over $A$\footnote{Being a filtered colimit of finite free $A$-modules along split injections.}, this is a closed subfunctor. 

Similarly, we define $L\check{G}_j^{\nabla_0}$ (with loop variable $E_j$) and $L\check{G}_{jk}^{\nabla_0}$ (with loop variable $u-\pi_{jk}$ ) so that $L\check{G}^{\nabla_0}=\prod_jL\check{G}_j^{\nabla_0}$ and $L\check{G}_{j,E}^{\nabla_0}=\prod_{1\leq k\leq e}L\check{G}^{\nabla_0}_{jk,E}$.
\end{defn}
One also checks that $L\check{G}^{\nabla_0}$ is stable under left multiplication by $L^+\check{G}$. In particular, if we work over $E$ (where $\mathrm{Gr}_{\check{G},E}\simeq (L^+\check{G}\backslash L\check{G})_E$), this descends to a closed subfunctor $\mathrm{Gr}_{\check{G},E}^{\nabla_0}$ of $\mathrm{Gr}_{\check{G},E}$. Similarly, one has a closed subfunctor $\mathrm{Gr}_{\check{G},\mathbf{F}}^{\nabla_0}$ of $\mathrm{Gr}_{\check{G},\mathbf{F}}$. As in Remark \ref{rmk: torsor not trivial}, we do \textit{not} claim that $L^+\check{G}\backslash L\check{G}^{\nabla_0}$ is a \textit{closed} subspace of $\mathrm{Gr}_{\check{G}}$ over $\O$. 
\begin{lem}\label{lem: model contained in nabla 0}
    For any $\mu=(\mu_{jk})$, we have $M_{\mu,\mathbf{F}}\hookrightarrow (\mathrm{Gr}_{\check{G},\mathbf{F}})^{\nabla_0}$. 
\end{lem}
\begin{proof}
    It suffices to show the inclusion at the level of $A$-points for any finite local Artinian $\O$-algebra $A$. Since $M_{\mu}$ is $\O$-flat, any such point comes from a point $\Sp(\Lambda)\to M_{\mu}\hookrightarrow \mathrm{Gr}_{\check{G}}$ for some finite flat $\O$-algebra $\Lambda$ (see Corollary \ref{cor: lifting artinian pts stack}). Since any $\check{G}$-torsor over $\fkS_{\Lambda}$ is trivial (by Lemma \ref{lem: trivial torsor}), this comes from a point $\Sp(\Lambda)\to L\check{G}$, which factors through the \textit{closed} subfunctor $L\check{G}^{\nabla_0}$. Indeed, this can be checked after $\otimes_{\O}E$, which in turn follows from the definition of $M_{\mu,E}\hookrightarrow \mathrm{Gr}_{\check{G},E}$ and the basic properties of $\dlog$. We are done.
\end{proof}

\begin{lem}\label{lem: nabla_0 cut flag variety}
Let $\lambda_{jk}\in X_*(\check{T})^+$. Then the closed immersion ${\check{P}_{\lambda_{jk}}}\backslash \check{G}_E\hookrightarrow S^{\circ}(\lambda_{jk})_E$ factors through an isomorphism $(\check{P}_{\lambda_{jk}}\backslash \check{G}_E)\simeq S^{\circ}(\lambda_{jk})^{\nabla_0}$, where $S^{\circ}(\lambda)_E^{\nabla_0}:=S^{\circ}(\lambda_{jk})\cap \mathrm{Gr}_{\check{G},jk,E}^{\nabla_0}$. 
\end{lem}
\begin{proof}
To simplify notation, we drop the subscripts $jk$ and $E$ in the proof (in particular, the loop variable is denoted $u-\pi$). We have a standard affine open cover of $S^{\circ}(\lambda)_E$ by the translates 
\begin{align*}
    \{L^{+}\check{G}(u-\pi)^{\lambda}N_{\lambda}w\}_{w\in W}.
\end{align*}
Here ${N}_{\lambda}$ is a unipotent affine subgroup of $L^+\check{G}$ of dimension $\langle \lambda,2\rho\rangle$ with explicit coordinates given as follows. For each root $\alpha$, choose a root homomorphism $x_{\alpha}: \mathbf{G}_a\hookrightarrow \check{G}$ (defined over $\mathbf{Z}_p$). Then ${N}_{\lambda}$ is the image of the map
\begin{align*}
    \prod_{\langle \lambda,\alpha\rangle<0}\mathbf{A}^{\langle - \lambda,\alpha\rangle} \hookrightarrow L^+\check{G},\quad (f_{\alpha})_{\alpha} \mapsto \prod_{\alpha}x_{\alpha}(f_{\alpha}),
\end{align*}
where we view $\mathbf{A}^{\langle -\lambda,\alpha\rangle}$ as parametrizing polynomials $f_{\alpha}$ in $u-\pi$ of degree $\leq \langle -\lambda,\alpha\rangle-1$. (Here as usual the product is taken by fixing any ordering on the roots.) We denote the coefficients of $f_{\alpha}$ by $f_{\alpha,i}$ for $0\leq i\leq \langle -\lambda,\alpha\rangle-1$. 

Note that the above cover is simply the pullback of the standard affine cover on the flag variety (given by $W$-translates of the opposite unipotent radical of $\check{P}_{\lambda}$) under the natural retraction $\pi_{\lambda}: S^{\circ}(\lambda)\to \check{P}_{\lambda}\backslash \check{G}, (u-\pi)^{\lambda}g\mapsto g\pmod{u-\pi}$ of the map $\check{P}_{\lambda}\backslash\check{G}\hookrightarrow S^{\circ}(\lambda)$ above.  

Since this map $\pi_{\lambda}$ precisely extracts the constant coordinates $f_{\alpha,0}$ on $\mathbf{A}^{\langle -\lambda,\alpha\rangle}$, it suffices to show that for each $w\in W$, the subspace of $(u-\pi)^{\lambda}{N}_{\lambda}w$ cut out by the condition $\nabla_0$ is an affine space with coordinates $f_{\alpha,0}$. When $\check{G}=\mathrm{GL}_n$, one can argue entrywise as in \cite[Prop. 3.3.4]{LLHLMmodel}. To give a group-theoretic proof for general $\check{G}$, one has to be slightly careful. Here we follow the presentation in \cite[Prop. 7.1]{bartlettCompositio}.

As recalled in \textit{loc. cit.}, for all $\alpha,\beta\in \Phi$ with $\alpha+\beta\ne 0$, one has 
\begin{align}\label{eqn: bartlett adjoint dGa}
\mathrm{Ad}(x_{\alpha}(A))(dx_{\beta}(B))=dx_{\beta}(B)+\sum_{\substack{i\in\mathbf{Z}_{>0}\\ i\alpha+\beta\in \Phi}}dx_{i\alpha+\beta}(c_iA^iB)
\end{align}
for all $A,B$, for some universal coefficients $c_i\in\mathbf{Z}_p$ (depending only on $\check{G}$). 

Now let $g\in N_{\lambda}(A)$, say $g=\prod_{\langle \alpha,\lambda\rangle<0}x_{\alpha}(f_{\alpha})$. Then the condition $\nabla_0$ on $g$ is $\dlog((u-\pi)^{\lambda}gw)\in\tfrac{1}{u-\pi}\mathrm{Lie}\;L^+\check{G}$, which simplifies to $\mathrm{Ad}((u-\pi)^{\lambda})(\dlog(g))\in\tfrac{1}{u-\pi}\lie\;L^+\check{G}$. 

Note that the index set $\Phi_{\lambda}:=\{\alpha\in \Phi\;|\;\langle \alpha,\lambda\rangle<0\}$ clearly satisfies: $\alpha+\beta\ne 0$ for all $\alpha,\beta\in \Phi_{\lambda}$, and given $\alpha_i\in \Phi_{\lambda}$, the sum $\alpha_1+\ldots+\alpha_r\in \Phi_{\lambda}$ as long as it is a root. Thus, using the identities \eqref{eqn: bartlett adjoint dGa}, Example \ref{ex: dlog for Ga} and Lemma \ref{lem: first properties dlog}, one shows by induction\footnote{\label{footnote dlog expansion}More precisely, the statement is the following. For any subset $\Phi'\subseteq \Phi_{\lambda}$, any $g=\prod_{\alpha\in \Phi'}x_{\alpha}(f_{\alpha})$ has $\dlog(g)$ of the form $\sum_{\alpha\in \Phi'}dx_{\alpha}(\tfrac{df_{\alpha}}{du})+\sum_{\gamma}dx_{\gamma}(C_{\gamma})$, where the index set of the second sum consists of (certain) roots $\gamma$ in $\Phi$ which are $\mathbf{Z}_{>0}$-linear combination of the $\alpha\in \Phi'$ (in particular, $\gamma\in \Phi_{\lambda}$ but possibly not in $\Phi'$), and each $C_{\gamma}$ is a polynomial with $\mathbf{Z}_p$-coefficients in the $f_{\beta},\tfrac{df_{\beta}}{du}$ where $\beta\in \Phi'$ and $\beta>\gamma$. We prove this by induction on the cardinality of $\Phi'$. When $\Phi'=\Phi_{\lambda}$, we get the statement below.} that $\dlog(g)$ is of the form 
\begin{align*}
    \sum_{\langle\lambda,\alpha\rangle<0}dx_{\alpha}(\tfrac{df_{\alpha}}{du}+C_{\alpha}).
\end{align*}
Here each $C_{\alpha}$ is a universal polynomial with $\mathbf{Z}_p$-coefficients in the $f_{\beta},\tfrac{df_{\beta}}{du}$ where $\beta>\alpha$. More precisely, $C_{\alpha}$ depends only on $\check{G}$ and the fixed ordering on the roots above (and not on $g$). In turn, we can also consider each $C_{\alpha}$ as a universal polynomial in the coefficients $f_{\beta,j}$ of the $f_{\beta}, \beta>\alpha$.  

Thus, the condition on $g$ is that $(u-\pi)^{\langle\lambda,\alpha\rangle}(\tfrac{df_{\alpha}}{du}+C_{\alpha})\in\tfrac{1}{u-\pi}\lie\;L^+\check{G}$ for all $\alpha$ with $\langle \lambda,\alpha\rangle<0$. 
Since each $f_{\alpha}=\sum_if_{\alpha,i}(u-\pi)^i$ has degree $\leq -\langle\lambda,\alpha\rangle-1$, the condition for $\alpha$ amounts precisely to an equation expressing the $f_{\alpha,i}$ with $0<i\leq -\langle\lambda,\alpha\rangle-1$ as a universal polynomial in the coefficients $f_{\beta,j}$ of the $f_{\beta}$ for $\beta>\alpha$. (Here we use crucially that $E$ has characteristic $0$.) Thus we see that the condition $\nabla_0$ cuts out an affine space with coordinates in the $f_{\alpha,0}$, as wanted. 
\end{proof}
\section{Integral \texorpdfstring{$p$}{p}-adic Hodge theory}\label{section: p adic Hodge}
The main result of this section is an optimal bound on $\mu$ that ensures that any $G_{\infty}$-stable lattice in a $\check{G}$-crystalline representation of Hodge type $\mu$ (that admits a Breuil--Kisin model) is in fact $G_K$-stable. Under the same bound, we also show that the restriction functor to $G_{K_{\infty}}$ is fully faithful on the subcategory of ``torsion crystalline'' representations of Hodge type $\mu$. See Propositions \ref{prop: G infty stable imply G K stable} and \ref{prop: full faithfulness on torsion} for precise statements. 
\subsection{Kisin's constructions via \texorpdfstring{$S_{\max}$}{Smax}}
It will be convenient to introduce the following general construction. 
\begin{construction}
    Let $A$ be a ring with elements $d,x\in A$ such that: $A$ is $(d,x)$-adically complete, and $(d,x)$ is a regular sequence in $A$. We write $A\langle \tfrac{d}{x}\rangle:=A[\tfrac{d}{x}]^{\wedge}_{x}$, the $x$-adic completion of the $A$-subalgebra $A[\tfrac{d}{x}]$ of $A[\tfrac{1}{x}]$ generated by $\tfrac{d}{x}$. 
\end{construction}
The following properties of this construction will be used repeatedly. Some of them are consequences of others, but we find it useful to spell them out explicitly.  
\begin{lem}\label{lem: properties max construction}
\emph{(1)} The natural maps $A\to A\langle \tfrac{d}{x}\rangle\to A\langle \tfrac{d}{x}\rangle[\tfrac{1}{x}]$ are injective.

\emph{(2)} We have $A\cap d^nA\langle \tfrac{d}{x}\rangle[\tfrac{1}{x}]=d^nA$ and $A\langle \tfrac{d}{x}\rangle\cap d^nA\langle \tfrac{d}{x}\rangle[\tfrac{1}{x}]=(\tfrac{d}{x})^n A\langle \tfrac{d}{x}\rangle$ for all $n\geq 0$.

\emph{(3)} The natural map $A[\tfrac{1}{x}]^{\wedge}_{d}\to A\langle \tfrac{d}{x}\rangle[\tfrac{1}{x}]^{\wedge}_{d}$ is an isomorphism.

\emph{(4)} The ring $A\langle \tfrac{d}{x}\rangle[\tfrac{1}{x}]$ is $d$-torsion free and $d$-adically separated. 
\end{lem}
\begin{proof}
    See \cite[Lem. 4.10]{DatPrismatic}.
\end{proof}
\begin{example}
Let $A$ be a \textit{flat} $p$-adically complete $\mathbf{Z}_p$-algebra. Then clearly $\fkS_A$ is $(p,E)$-adically complete and $(p,E)\subseteq\fkS_A$ is a regular sequence. We can then form $S_{\max,A}:=\fkS_A\langle \tfrac{E}{p}\rangle$. For $A=\mathbf{Z}_p$, we simply write $S_{\max}$ for $S_{\max,A}$. More generally, if $A$ is a finite flat $\mathbf{Z}_p$-algebra, we have $S_{\max,A}=S_{\max}\otimes_{\mathbf{Z}_p}A$.

Another instance of the above construction is the ring $A_{\max}:=A_{\inf}\langle \xi/p\rangle$, where $\xi$ is a generator of the kernel of Fontaine's $\theta$ map (e.g. $\xi=E$, embedded in $A_{\inf}$ via $u\mapsto [\pi^{\flat}]$). The ring $A_{\max}$ was introduced by Colmez and plays an important role in $p$-adic Hodge theory. 
\end{example}


Let $\O^{\mathrm{rig}}\subseteq K_0[[u]]$ be the subring of convergent power series on the open unit disk over $K_0$. Let $\lambda\in \O^{\mathrm{rig}}$ be the series $\prod_{n\geq 0}\varphi^n(E(u)/E(0))$. On $\O^{\mathrm{rig}}$, we have the operator $N_{\mathrm{rig}}:=\lambda u\tfrac{d}{du}$ with $N_{\rig}\varphi=\tfrac{pE}{E(0)}\varphi N_{\rig}$. Similarly, we have the operator $N_{\nabla}:=Eu\tfrac{d}{du}$ on $S_{\max}$ with $N_{\nabla}\varphi=\tfrac{p E}{\varphi(E)}\varphi N_{\nabla}$.
\begin{defn}
A $(\varphi,N_{\nabla})$-module over $S_{\max}[1/p]$ is a finite free\footnote{It is known that $S_{\max}[\tfrac{1}{p}]$ is a PID (see \cite[Page 56, Corollaire]{LazardOrig}), so any (finite) projective module over it is free.} $S_{\max}[\tfrac{1}{p}]$-module $\M$ equipped with an isomorphism $(\varphi^*\M)[\tfrac{1}{E}]{\simeq}\M[\tfrac{1}{E}]$ and an operator $N:\M\to\M$ such that 
\begin{itemize}
    \item $N$ is linear over $N_{\nabla}$ on $S_{\max}[1/p]$, i.e., $N(fm)=N_{\nabla}(f)m+fN(m)$ for $f\in S_{\max}[1/p],m\in \M$;
    \item $N\varphi=\tfrac{pE}{\varphi(E)}\varphi N$ (in $\M[\tfrac{1}{E}]$); 
    \item $N(\M)\subseteq u\M$.
\end{itemize}
We denote by $\mathrm{Vect}^{(\varphi,N_{\nabla})}(S_{\max}[\tfrac{1}{p}])$ the resulting category; this is naturally an exact $\otimes$-category.

Similarly, a $(\varphi,N_{\rig})$-module over $\O^{\rig}$ is a finite free $\O^{\mathrm{rig}}$-module $M$ equipped with an isomorphism $(\varphi^*M)[\tfrac{1}{E}]\simeq M[\tfrac{1}{E}]$ and an operator $N_{\rig}: M\to M$ over $N_{\rig}$ such that $N_{\rig}\varphi=\tfrac{pE}{E(0)}\varphi N_{\rig}$ and $N_{\rig}(M)\subseteq uM$. The resulting category is denoted $\mathrm{Vect}^{(\varphi,N_{\rig})}(\O^{\rig})$ and is again an exact $\otimes$-category. 
\end{defn}

In \cite{KisinFcrys}, Kisin constructed a functor relating the category of crystalline $\mathbf{Q}_p$-representations of $G_K$ and a certain subcategory of $\mathrm{Vect}^{(\varphi,N_{\rig})}(\O^{\rig})$. A key ingredient to the proof of Theorem \ref{classification lattice} is the analogue of this functor with $\O^{\mathrm{rig}}$ replaced by $S_{\max}[\tfrac{1}{p}]$. More precisely, we will show that the natural functor 
\begin{align}\label{diagram: equiv S_max and rig}
    \mathrm{Vect}^{(\varphi,N_{\rig})}(\O^{\mathrm{rig}})\to \mathrm{Vect}^{(\varphi,N_{\nabla})}(S_{\max}[\tfrac{1}{p}])
\end{align}
is an equivalence. Here for $M$ a $(\varphi,N_{\rig})$-module over $\O^{\mathrm{rig}}$, we endow the base change $M\otimes_{\O^{\mathrm{rig}}}S_{\max}[\tfrac{1}{p}]$ with the monodromy $f\otimes m\mapsto \tfrac{E}{\lambda}((\lambda u\tfrac{d}{du}(f)m+f\otimes N_{\mathrm{rig}}(m))$, making it a $(\varphi,N_{\nabla})$-module over $S_{\max}[1/p]$. (This is well-defined because $E/\lambda$ is a unit in $S_{\max}[1/p]$.)

We now discuss the proof of the equivalence \eqref{diagram: equiv S_max and rig} (see Proposition \ref{prop: Kisin's construction}). The reader who is willing to take this for granted should feel free to skip ahead to \textsection \ref{subsection: new classification}. 

By Dwork's trick (recalling that by design $S_{\max}[1/p]$ identifies with the ring of functions on the closed disk $\{|u|\leq|\pi|\}$), it is known that $\varphi$-modules over $\O^{\mathrm{rig}}$ extend uniquely to $S_{\max}[1/p]$ (see e.g. \cite[Lem. 3.2]{DatPrismatic}), i.e. the natural functor 
\begin{align*}
    \mathrm{Vect}^{\varphi}(\O^{\mathrm{rig}})\to \mathrm{Vect}^{\varphi}(S_{\max}[\tfrac{1}{p}])
\end{align*}
is an equivalence. It is presumably possible to show directly that the connection then also extends, giving the equivalence \eqref{diagram: equiv S_max and rig}. However, we find it simpler to adapt Kisin's constructions to the ring $S_{\max}[\tfrac{1}{p}]$. The constructions and arguments below are similar to Kisin's, except that working with $S_{\max}$ allows us to formulate them in a more algebraic way (e.g. we avoid the use of analytic notions such as Fr\' echet spaces). In the discussion below, we also incorporate the presentation of \cite[\textsection 6.2]{prismatic-crystal}, which uses Beauville--Laszlo glueing.
\mysubsubsection{Constructions}\label{subsection kisin construction S max}
Let $\M$ be a $(\varphi,N_{\nabla})$-module over $S_{\max}[1/p]$. Then $D(\M):=\M/u\M$ is naturally a $\varphi$-module over $S_{\max}[1/p]/u\simeq K_0$. By Lemma \ref{lem: section identity mod u} below, there is a unique $\varphi$-equivariant isomorphism $\xi: D\otimes_{K_0}S_{\max}[1/p][\tfrac{1}{E}]\simeq \M[\tfrac{1}{E}]$ lifting the identity modulo $u$. Since $\varphi(E)$ is a unit in $S_{\max}[1/p]$, we have a commutative square
\begin{displaymath}
\begin{tikzcd}
    \varphi^* D\otimes S_{\max}[1/p]\ar[d,hook,"\Phi_{D}",swap]\ar[r,"\varphi^*\xi", "\simeq"'] & \varphi^*\M \ar[d,hook,"\Phi_{\M}"]\\
    D\otimes S_{\max}[\tfrac{1}{E}] \ar[r,"{\xi}"', "\simeq"] & \M[\tfrac{1}{E}],
\end{tikzcd}
\end{displaymath}
and so $\Phi_{\M}$ identifies $\varphi^*\M\otimes\widehat{\fkS}\simeq D\otimes_{K_0}\widehat{\fkS}$ inside $\xi: D\otimes\widehat{\fkS}[\tfrac{1}{E}]\simeq\M\otimes \widehat{\fkS}[\tfrac{1}{E}]$. Here $\widehat{\fkS}:=(\fkS[1/p])^{\wedge}_{E}\simeq (S_{\max}[1/p])^{\wedge}_{E}\simeq K[[E]]$. 

We claim that the above map $\xi$ is $N_{\nabla}$-equivariant for the monodromy $1_D\otimes (E(u)u\tfrac{d}{du})$ on the source. To see this, let $\theta:=N_{\nabla}\circ\xi-\xi\circ N_{\nabla}$. Then $\theta(D)\subseteq u\M[\tfrac{1}{E}]$ (since $\xi$ lifts the identity mod $u$), and $\theta\circ\varphi=\tfrac{pE(u)}{\varphi(E(u)}\varphi\circ\theta$. Since $\varphi(D)=D$, we see that $\theta(D)=\theta(\varphi^i(D))= \tfrac{pE}{\varphi(E)}\varphi(\tfrac{pE}{\varphi(E)})\ldots\varphi^{i-1}(\tfrac{pE}{\varphi(E)})\varphi^i(\theta(D))\subseteq u^{p^i}\M[\tfrac{1}{E}]$ for each $i\geq 1$. As $\theta$ is $S_{\max}[1/p]$-linear, it follows that $\theta=0$, as wanted.   

Thus, $\M\otimes \widehat{\fkS}$ is $N_{\nabla}$-stable $\widehat{\fkS}$-lattice in $D\otimes_{K_0}\widehat{\fkS}[\tfrac{1}{E}]$. Lemma \ref{lem: lattice stable monodromy} below then implies that $\M\otimes \widehat{\fkS}$ must be of the form $\mathrm{Fil}^0(D_K\otimes _K\widehat{\fkS}[\tfrac{1}{E}])$ for some filtration $\mathrm{Fil}^{\bullet}(D_K)$ on $D_K:=D\otimes_{K_0}K$, which is then necessarily given by the image of the filtration $\mathrm{Fil}^{\bullet}\varphi^*\M:=\varphi^*\M\cap E^{\mathbf{Z}}\M$ under the map $\varphi^*\M\twoheadrightarrow\varphi^*\M/E\simeq D_K$. In particular, we obtain a functor $\M\mapsto D(\M)$ from $\mathrm{Vect}^{(\varphi,N_{\nabla})}(S_{\max}[1/p])$ to the category $\mathrm{MF}^{\varphi}(K)$ of filtered $\varphi$-modules.

It can be checked that this functor agrees with the composition
\begin{equation}\label{diagram: compare with Kisin}
    \begin{tikzcd}
        \mathrm{MF}^{\varphi}(K)\arrow[rr,bend left,"D"]\ar[r] & \mathrm{Vect}^{(\varphi,N_{\rig})}(\O^{\rig})\ar[r,"{\eqref{diagram: equiv S_max and rig}}"] &\mathrm{Vect}^{(\varphi,N_{\nabla})}(S_{\max}[1/p]),
    \end{tikzcd}
\end{equation}
where the first arrow is the functor from \cite{KisinFcrys}. (More precisely, see \cite[Rmk. 3.6]{DatPrismatic} on the equivalence between Kisin's original construction and the construction via Beauville--Laszlo.)

Conversely, starting with a filtered $\varphi$-module $(D,\varphi,\mathrm{Fil}^{\bullet}D_K)$ over $K_0$, we can produce a $(\varphi,N_{\nabla})$-module $\M=\M(D)$ over $S_{\max}[1/p]$ as follows. First, the underlying module of $\M$ is defined by applying Beauville--Laszlo to the vector bundles $D\otimes S_{\max}[1/p][\tfrac{1}{E}]$ and $\mathrm{Fil}^0(D_K\otimes_K \widehat{\fkS}[\tfrac{1}{E}])$ (on $S_{\max}[1/p][\tfrac{1}{E}]$ and $(S_{\max}[1/p])^{\wedge}_{E}$ respectively) along the isomorphism $D\otimes \widehat{\fkS}[\tfrac{1}{E}]=\mathrm{Fil}^0(D_K\otimes_K\widehat{\fkS}[\tfrac{1}{E}])\otimes_{\widehat{\fkS}}\widehat{\fkS}[\tfrac{1}{E}]$; in other words, $\M:=(D\otimes S_{\max}[\tfrac{1}{E}])\cap \mathrm{Fil}^0(D_K\otimes \widehat{\fkS}[\tfrac{1}{E}])$ inside $D_K\otimes\widehat{\fkS}[\tfrac{1}{E}]$. From this description, it is clear that $\M$ is stable under the monodromy $1_D\otimes (E(u)u\tfrac{d}{du})$ on $D\otimes S_{\max}[1/p][\tfrac{1}{E}]$. Finally, the Frobenius structure on $\M$ is then given by the composition $\varphi^*\M\simeq \varphi^*D\otimes S_{\max}[1/p]\xrightarrow[\simeq]{\Phi_D}D\otimes S_{\max}[1/p]\hookrightarrow \M\otimes S_{\max}[\tfrac{1}{E}]$ (where for the first map we use again that $\varphi(E)$ is a unit in $S_{\max}[1/p]$). The assignment $D\mapsto \M(D)$ gives rise to a functor from the category of filtered $\varphi$-modules to $\mathrm{Vect}^{(\varphi,N_{\nabla})}(S_{\max}[1/p])$.
\begin{prop}[{cf. \cite[Thm. 1.2.15]{KisinFcrys}}]\label{prop: Kisin's construction}
    The constructions $D\mapsto \M(D)$ and $\M\mapsto D(\M)$ yield mutual inverse exact and $\otimes$-equivalences between the category of filtered isocrystals over $K_0$ and the category of $(\varphi,N_{\nabla})$-modules over $S_{\max}[\tfrac{1}{p}]$. In particular, the base change functor 
\begin{align*}
    \mathrm{Vect}^{(\varphi,N_{\rig})}(\O^{\mathrm{rig}})\to \mathrm{Vect}^{(\varphi,N_{\nabla})}(S_{\max}[\tfrac{1}{p}])
\end{align*}
is an equivalence of exact $\otimes$-categories.
\end{prop}
\begin{proof}
The second statement follows from the first since the first functor in diagram \eqref{diagram: compare with Kisin} is an exact and $\otimes$-equivalence by \cite[Theorem 1.2.15]{KisinFcrys}.

Now it already follows from our discussions above that $D$ and $\M$ are quasi-inverse equivalences of categories. Thus it remains to check that they are both exact and $\otimes$-compatible. Exactness follows from constructions and the fact that a sequence $0\to D'_K\to D_K\to D_K''\to 0$ of filtered $K$-vector spaces is exact if and only if the induced sequence $0\to \mathrm{Fil}^0(D'_K\otimes \widehat{\fkS}[\tfrac{1}{E}])\to \mathrm{Fil}^0(D_K\otimes \widehat{\fkS}[\tfrac{1}{E}])\to\mathrm{Fil}^0(D_K''\otimes\widehat{\fkS}[\tfrac{1}{E}])\to 0$ of $\widehat{\fkS}$-modules is exact. (The latter follows easily from a direct computation using that $\mathrm{Fil}^0(D_K\otimes\widehat{\fkS}[\tfrac{1}{E}])$ consists precisely of elements $\sum_{m\gg -\infty}x_mE^{m}\in D_K((E))$ with $x_m\in\mathrm{Fil}^{-m}D_K$.)

    Now given filtered $\varphi$-modules $D$ and $D'$, we need to show that the obvious morphism $\M(D)\otimes \M(D')\to \M(D\otimes_{K_0}D')$ is an isomorphism of $S_{\max}[1/p]$-modules. This can be checked after applying $(-)[\tfrac{1}{E}]$ and $(-)^{\wedge}_{E}$ respectively, in both of which cases the assertion follows from construction of the functor $\M$. Finally, suppose that $\M$ and $\M'$ are $(\varphi,N_{\nabla})$-modules over $S_{\max}[1/p]$. By construction of $D(-)$, there is a natural isomorphism $D(\M)\otimes_{K_0}D(\M')\to D(\M\otimes \M')$ of $\varphi$-modules over $K_0$. It remains to show that the induced $K$-linear map is a filtered isomorphism. This in turn follows if we can show that the obvious identification $(\varphi^*\M)^{\wedge}_{E}\otimes_{\widehat{\fkS}}(\varphi^*\M')^{\wedge}_{E}\simeq (\varphi^*(\M\otimes\M'))^{\wedge}_{E}$ is a filtered isomorphism (where the LHS is endowed with the tensor product filtration). Here, as before, $\mathrm{Fil}^{\bullet}(\varphi^*\M)^{\wedge}_{E}:=(\varphi^*\M)^{\wedge}_{E}\cap E^{\mathbf{Z}}\M^{\wedge}_{E}$ and similarly for other terms. Choose (as we can) an $\widehat{\fkS}$-basis $(e_i)$ for $(\varphi^*\M)^{\wedge}_{E}$ and integers $a_i$ such that $(E^{a_i}e_i)$ is a basis for $\M^{\wedge}_{E}$. Then for each $a\in\mathbf{Z}$, $\mathrm{Fil}^a(\varphi^*\M)^{\wedge}_{E}$ is freely generated by $E^{\max(0,a+a_i)}e_i$. Using this and similar descriptions for $\M'$ and $\M\otimes\M'$, the desired claim follows easily by a direct computation.
\end{proof}
\begin{lem}\label{lem: section identity mod u} Let $\M$ be a $\varphi$-module over $S_{\max}[1/p]$, and let $D:=\M/u\M$ endowed with the induced $\varphi$-structure. There is a unique $\varphi$-equivariant $K_0$-linear map $D\to \M[\tfrac{1}{E}]$ lifting the identity mod $u$. Moreover, the induced map $D\otimes S_{\max}[\tfrac{1}{E}]\to \M[\tfrac{1}{E}]$ is an isomorphism. 
\end{lem}
\begin{proof}
    Choose a basis $\beta$ of $\M$ and write $\varphi(\beta)=\beta C$ with $C\in \mathrm{GL}(S_{\max}[\tfrac{1}{E}])$. Let $\overline{C}\in \mathrm{GL}(K_0)$ be the image of $C$ under the reduction mod $u$ map. Then to give a map $D\to \M[\tfrac{1}{E}]$ as in the statement is to give a matrix $A\in \mathrm{Mat}(S_{\max}[\tfrac{1}{E}])$ with $A=C\varphi(A)\overline{C}^{-1}$ and $A=1\bmod u$. Choose $h\geq 0$ so that $C^{\pm 1}\in E^{-h}S_{\max}$; then $\overline{C}^{\pm 1}\in p^{-h}W(k)\subseteq E^{-h}S_{\max}$. We need to show there is a unique such $A$. If $A,A'$ both satisfy the conditions, then $A-A'\in uS_{\max}[\tfrac{1}{E}]$ and $A-A'=C\varphi(A-A')\overline{C}^{-1}$. An easy induction shows that $A-A'$ is infinitely divisible by $u$ in $S_{\max}[\tfrac{1}{E}]$ (hence also in $K_0[[u]]$), so must be zero. Now we show existence of $A$. Consider the sequence $(A_n)_{n\geq 1}$ with $A_1:=1$ and $A_{n+1}:=C\varphi(A_n)\overline{C}^{-1}$ for $n\geq 1$. We claim that $A_{n+1}-A_n\in \tfrac{u^{p^{n-1}}}{E^hp^{(2n-1)h+\delta}}S_{\max}$ for some $\delta>0$ and all $n\geq 1$. Using that $\tfrac{\varphi(E)}{p}$ is a unit in $S_{\max}$, it is easy to see that the claim for $n$ implies that for $n+1$. For $n=1$, we have $C-\overline{C}\in uS_{\max}[\tfrac{1}{p}][\tfrac{1}{E}]\cap E^{-h}S_{\max}=\footnotemark E^{-h}(uS_{\max}[\tfrac{1}{p}]\cap S_{\max})\subseteq E^{-h}p^{-\delta}uS_{\max}$ where $\delta:=1+\lfloor \tfrac{1}{e}\rfloor$\footnotetext{To see this, recall that $S_{\max}/E\simeq \O_K$ is $u$-torsion free.}. Thus, $A_2-A_1=(C-\overline{C})\overline{C}^{-1}\in E^{-h}p^{-(\delta+h)}uS_{\max}$. Since $p^{n-1}\gg (2n-1)h+\delta$ for $n\gg0$, $p|u^e$ in $S_{\max}$, and $S_{\max}$ is $u$-adically complete\footnote{Note that $S_{\max}[\tfrac{1}{p}]$ is not $u$-adically complete (its $u$-adic completion is $K_0[[u]]$), so here it is indeed necessary to work with the integral subring $S_{\max}$.}, we deduce that the sequence $(A_n)$ converges $u$-adically to some $A $ in $1+\tfrac{u}{E^h}S_{\max}[\tfrac{1}{p}]$ such that $A=C\varphi(A)\overline{C}^{-1}$, as wanted. 

    It remains to show that the map $D\otimes S_{\max}[\tfrac{1}{E}]\to \M[\tfrac{1}{E}]$ is an isomorphism, or equivalently that $A$ is invertible in $S_{\max}[\tfrac{1}{E}]$. For this consider the sequence $(B_n)_{n\geq 1}$ with $B_1=1$ and $B_{n+1}:=\overline{C}\varphi(B_n)C^{-1}$ for $n\geq 1$. Exactly as above, the $(B_n)$ converges $u$-adically to some $B\in 1+\tfrac{u}{E^h}S_{\max}[\tfrac{1}{p}]$ with $B=\overline{C}\varphi(B)C^{-1}$. Thus $AB=C\varphi(AB){C}^{-1}$. As in the argument showing uniqueness above, this implies that $AB=1$, so that $A$ is invertible. 
\end{proof}
\begin{lem}\label{lem: lattice stable monodromy}
    Let $V$ be a finite dimensional vector space over a field $K$ of characteristic $0$. Equip $V\otimes_K K((t))$ with the derivation $N_{\nabla}:=1_V\otimes (t\tfrac{d}{dt})$. Then a $K[[t]]$-lattice $\Xi$ in $V\otimes K((t))$ is $N_{\nabla}$-stable if and only if it is of the form $\mathrm{Fil}^0(V\otimes K((t)))$ for some filtration $\mathrm{Fil}^{\bullet}V$ on $V$.
\end{lem}
\begin{proof}
This is a special case of Lemma \ref{lem: nabla_0 cut flag variety} for the group $\check{G}=\mathrm{GL}(V)$. We can also argue directly as follows. 

Assume $\Xi$ is $N_{\nabla}$-stable. Define $\mathrm{Fil}^{\bullet}V$ on $V$ by $(\mathrm{Fil}^iV)t^{-i}=Vt^{-i}\cap \Xi$. Since $\Xi\subseteq t^{-N}V[[t]]$ for large $N$, we see that $\mathrm{Fil}^iV=0$ for all large $i$. Similarly, since $\Xi\supseteq t^NV[[t]]$ for $N$ large, $\mathrm{Fil}^iV=V$ for small $i$. Thus, $\mathrm{Fil}^{\bullet}V$ is indeed an exhaustive, separated filtration on $V$. We will show that $\Xi=\mathrm{Fil}^0(V\otimes K((t)))$. By definition of $\mathrm{Fil}^{\bullet}$, the RHS is precisely the submodule consisting of $f=\sum_{n\gg-\infty}a_nt^n\in V((t))$ with $a_nt^n\in \Xi$ for each $n$. Thus, it suffices to show that $a_nt^n\in \Xi$ whenever $
\sum_n a_nt^n\in \Xi$. We may assume that $a_mt^m=0$ for all $m<n$. Replacing $\Xi$ with $t^{-n}\Xi$, we may assume $n=0$ (note that $\Xi$ is $t\tfrac{d}{dt}$-stable if and only if $t^{-n}\Xi$ is). We now show that $a_0\in \Xi+t^mV[[t]]$ for all $m\geq 1$; this will imply that $a_0\in \Xi$, as wanted. The case $m=1$ is clear by design. Assume $a_0+t^mf\in \Xi$ with $f\in V[[t]]$. Applying $t\tfrac{d}{dt}$ yields $mt^mf+t^{m+1}\tfrac{df}{dt}\in \Xi$, and hence $t^mf+\tfrac{t^{m+1}}{m}\tfrac{df}{dt}\in \Xi$ as $K$ has characteristic $0$. Subtracting then gives $a_0\in \Xi+t^{m+1}V[[t]]$, as wanted.  
\end{proof}
\mysubsubsection{} The following discussions now follow immediately from Proposition \ref{prop: Kisin's construction} and the results in \cite{KisinFcrys}. Under the above equivalence $\M$, a $(\varphi,N_{\nabla})$-module over $S_{\max}[1/p]$ corresponds to a \textit{weakly admissible} filtered $\varphi$-module if and only if its underlying $\varphi$-module descends to a Breuil--Kisin module, which is then uniquely determined up to $p$-isogeny. By the (covariant) equivalence between weakly admissible filtered $\varphi$-modules and crystalline Galois representations, this gives rise to a functor 
\begin{align}\label{kisin embedding rational}
\mathrm{Rep}_{\mathbf{Q}_p}^{\mathrm{cris}}G_K\hookrightarrow \mathrm{Vect}^{\varphi}(\fkS)\otimes \mathbf{Q}_p.
\end{align}
which is exact and tensor (as the map $\fkS[1/p]\hookrightarrow \O^{\mathrm{rig}}$ is faithfully flat), and which furthermore turns out to be fully faithful. Moreover, for any Breuil--Kisin module $\fM$, there is a unique\footnote{This uniqueness essentially amounts to full faithfulness of the preceding functor.} operator $N$ on $\fM\otimes S_{\max}[\tfrac{1}{E}]$ over $N_{\nabla}=Eu\tfrac{d}{du}$ with $N\varphi=\tfrac{pE}{\varphi(E)}\varphi N$ and $N\bmod u=0$; and $\fM[1/p]$ belongs to the essential image if and only if $N$ preserves the submodule $\fM\otimes S_{\max}[1/p]$ (cf. \cite[Lem. 1.3.10]{KisinFcrys}). 

Finally, an argument using Beauville--Laszlo and the fact that vector bundles on the punctured spectrum $\Sp(\fkS)\setminus \{\m\}$ extend then show that \eqref{kisin embedding rational} extends further to an embedding 
\begin{align}\label{diag: Kisin embedding}
\fM(-): \mathrm{Rep}_{\mathbf{Z}_p}^{\mathrm{cris}}G_K\hookrightarrow \mathrm{Vect}^{\varphi}(\fkS), T\mapsto \fM(T), 
\end{align}
uniquely characterized by the fact that $T_{\infty}(\fM(T))\simeq T|_{G_{K_{\infty}}}$. Here $T_{\infty}$ is the (fully faithful) functor $\mathrm{Vect}^{\varphi}(\fkS)\hookrightarrow \mathrm{Vect}^{\varphi}(\fkS[\tfrac{1}{E}]^{\wedge}_{p})\simeq \mathrm{Rep}_{\mathbf{Z}_p}G_{K_{\infty}}$. 

\mysubsubsection{Extension to \texorpdfstring{$\check{G}$}{G}-objects} Recall our split reductive group $\check{G}/\mathbf{Z}_p$. We want to extend the above constructions to objects with $\check{G}$-structure. As usual, this is done via the Tannakian formalism.
\begin{example}\label{example: definition BK module}
Let $A$ be a $p$-adically complete $\mathbf{Z}_p$-algebra, and let $\C$ be the category of Breuil--Kisin modules with $A$-coefficients, i.e. finite projective $\fkS_A$-modules $\fM$ equipped with an isomorphism $(\varphi^*\fM)[\tfrac{1}{E}]\simeq \fM[\tfrac{1}{E}]$. By Theorem \ref{thm: torsorBroshi}, the category of $\check{G}$-objects in $\C$ (i.e. $\check{G}$-Breuil--Kisin modules) identifies with the category of $\check{G}$-torsors $P$ over $\fkS_A$ endowed with an isomorphism $(\varphi^*P)[\tfrac{1}{E}]\simeq P[\tfrac{1}{E}]$.
\end{example}

\begin{example}
Let $A$ be a finite $\mathbf{Z}_p$-algebra. Consider the category $\check{G}\mathrm{Rep}_AG_K$ of $\check{G}$-torsors $P$ over $\Sp(A)$ equipped with a (continuous) action $G_K\to \mathrm{Aut}_{\check{G}}(P)$. (Thus for $G=\mathrm{GL}_n$, this is the category of continuous representations of $G_K$ on rank $n$ projective $A$-modules.) Again by Theorem \ref{thm: torsorBroshi}, this is equivalent to the category $\check{G}$-$\mathrm{Rep}_AG_K$ of $\check{G}$-objects via $W\mapsto W\times^{\check{G}}P$. Since any $\check{G}$-torsor over $\Sp(A)$ is trivial (by Lemma \ref{lem: trivial torsor}), this also identifies with the groupoid of representations $\rho: G_K\to \check{G}(A)$, where $\mathrm{Hom}(\rho,\rho')$ is the set of $g\in \check{G}(A)$ such that $\rho=g\rho'g^{-1}$. 

If in addition $A$ is $p$-flat, then the above equivalence restricts to an equivalence between $\check{G}$-$\mathrm{Rep}_A^{\mathrm{cris}}G_K$ and the subcategory of crystalline representations $\rho: G_K\to \check{G}(A)$. 
\end{example}
Except for \eqref{diag: Kisin embedding}, all of our constructions above are exact and tensor compatible, and so they immediately extend to yield analogous functors between the corresponding categories of $\check{G}$-objects. Here we recall that \eqref{diag: Kisin embedding} is not exact because its construction involves the extension of a vector bundle on the punctured spectrum $\Sp(\fkS)\setminus\{\m\}$ to a vector bundle on $\Sp(\fkS)$, and this functor is not exact. This extension property nevertheless remains true for $\check{G}$-bundles by e.g. \cite[Thm. 1.1]{AnschutzTorsor}, giving the desired functor. 

The following summarizes our discussion above and also includes the generalization to finite flat $\O$-algebras. By naturality in $\check{G}$ and Tannakian considerations, this can be shown by reducing to the case $\check{G}=\mathrm{GL}_n$, where we can further reduce to the usual case $A=\mathbf{Z}_p$ by forgetting the $A$-module structure. 
\begin{prop}
Let $A$ be a finite flat $\mathbf{Z}_p$-algebra. 

\emph{(1)} There are natural embeddings
\begin{displaymath}
    \begin{tikzcd}
    & \check{G}\text{-}\mathrm{Vect}^{\varphi}(\fkS_A)\ar[d,hook,"T_{\infty}"] \\
        \{\text{crystalline rep. $G_K\to \check{G}(A)$}\}\ar[d]\ar[r,hook,"{\mathrm{res}}"] & \{\text{$G_{K_{\infty}}\to \check{G}(A)$}\}\ar[d]\\ 
        \{\text{crys. rep. $G_K\to \check{G}(A[\tfrac{1}{p}])$}\}\ar[r,hook,"{\mathrm{res}}"] &\{\text{$G_{K_{\infty}}\to \check{G}(A[\tfrac{1}{p}])$}\}
    \end{tikzcd}
\end{displaymath}
which are functorial in $\check{G}$, and which recover Kisin's constructions for $\check{G}=\mathrm{GL}_n$. 

\emph{(2)} Let $\fM$ be a $\check{G}$-Breuil--Kisin module with $A$-coefficients. Then there is a unique monodromy $N$ on $\fM\otimes_{\fkS_A} S_{\max,A}[\tfrac{1}{E}]$ over $N_{\nabla}=Eu\tfrac{d}{du}$ such that $N\varphi=\tfrac{pE}{\varphi(E)}\varphi N$ and $N\bmod u=0$. Furthermore, $T_{\infty}(\fM)[\tfrac{1}{p}]$ extends to a crystalline representation $G_K\to \check{G}(A[\tfrac{1}{p}])$ if and only if $N$ preserves $\fM\otimes S_{\max,A}[\tfrac{1}{p}]$.
\end{prop}
\subsection{Crystalline \texorpdfstring{$G_K$}{GK}-actions}
\begin{defn}\label{defn: crystalline GK action}
   Let $\Lambda$ be a finite flat $\O$-algebra, and $\fM$ be a $\check{G}$-Breuil--Kisin module over $\fkS_{\Lambda}$. A crystalline $G_K$-action on $\fM$ is a $\varphi$-commuting continuous semilinear action of $G_K$ on $\fM\otimes_{\fkS_{\Lambda}}A_{\inf,\Lambda}$ such that $(g-1)(m)\in u\varphi^{-1}(\mu)\fM\otimes_{\fkS_{\Lambda}}A_{\inf,\Lambda}$ and $(g_{\infty}-1)(m)=0$ for all $g\in G_K,g_{\infty}\in G_{K_{\infty}}, m\in \fM$\footnote{As usual, this can be understood after pushing to algebraic representations of $\check{G}$. Alternatively, after fixing a trivialization of $\fM$, such an action is given by elements $(Y_g)_{g\in G_K}$ in $\check{G}(A_{\inf,\Lambda})$, satisfying obvious conditions.}.  
\end{defn}
\begin{prop}\label{prop: crystalline classification via GK action}
    Forgetting the $G_K$-action defines an equivalence between the category of Breuil--Kisin modules over $\fkS_{\Lambda}$ equipped with a crystalline $G_K$-action and the full subcategory of Breuil--Kisin modules $\fM$ for which $T_{\infty}(\fM)$ extends to a crystalline representation $G_K\to \check{G}(\Lambda)$.
\end{prop}
\begin{proof}
    This reduces by the Tannakian formalism to the case $\check{G}=\mathrm{GL}_n$, where it is standard.
\end{proof}
\subsection{A new classification of lattices in crystalline Galois representations}\label{subsection: new classification}
The main result of this subsection is a description of the category of lattices in $\check{G}$-crystalline representations of Hodge type $\leq p$ in terms of Breuil--Kisin modules equipped with a $\varphi$-equivariant connection $\nabla: \fM\to \fM\otimes_{\fkS}S_{\max}\tfrac{du}{E(u)}$; see Theorem \ref{classification lattice}. 

As discussed above, the rings $\O^{\mathrm{rig}}$ and $S_{\max}[\tfrac{1}{p}]$ are similar in the sense that the categories of $\varphi$-modules over them are naturally equivalent and are both related to the category of rational crystalline $G_K$-representations. On the other hand, while the ring $\O^{\mathrm{rig}}$ is inherently rational, $S_{\max}[\tfrac{1}{p}]$ admits a natural integral variant, namely the subring $S_{\max}$. It is then natural to ask whether the above monodromy over $S_{\max}[\tfrac{1}{p}]$ associated to a crystalline $\mathbf{Z}_p$-representation in fact extends to $S_{\max}$. This has been proven in \cite{bartlettCompositio} and \cite{GaoLiuSen} for all $p>2$, and for $p=2$ under an extra condition on the uniformizer $\pi$. In Appendix \ref{appendix: title}, we will give a uniform argument showing that this is always the case by using the prismatic theory from \cite{prismatic-crystal}. By Tannakian considerations (Remark \ref{rem: lie algebra via tannaka}), this property also holds for $\check{G}$-Breuil--Kisin modules coming from crystalline representations $G_K\to\check{G}(\mathbf{Z}_p)$. 

Thus, it is natural to introduce the following integral version of the category $\mathrm{Vect}^{(\varphi,N_{\nabla})}(S_{\max}[\tfrac{1}{p}])$. 
\begin{defn}
Let $\mathrm{Vect}^{(\varphi,N_{\nabla})}(\fkS)$ be the category of Breuil--Kisin modules $\fM$ equipped with an operator $N$ on $\fM\otimes_{\fkS}S_{\max}$ such that 
\begin{itemize}
       \item $N$ is a derivation linear over $N_{\nabla}=Eu\tfrac{d}{du}$;
    \item $N\varphi=\tfrac{pE}{\varphi(E)}\varphi N$; 
    \item $N\bmod u=0$.
\end{itemize}
\end{defn}
More generally, we have the category $\check{G}$-$\mathrm{Vect}^{(\varphi,N_{\nabla})}(\fkS)$ of $\check{G}$-Breuil--Kisin modules equipped with a derivation\footnote{As usual, this can be understood after pushing into algebraic representations of $\check{G}$. See e.g. \cite[Defn. 4.1.4]{levinFL}.} satisfying the analogous properties. 

\refstepcounter{equation}
\label{arr:f}
The preceding discussion shows that the embedding \eqref{diag: Kisin embedding} lifts to a commutative diagram
\begin{equation*}
    \begin{tikzcd}
  \check{G}\text{-}\mathrm{Rep}_{\mathbf{Z}_p}^{\mathrm{cris}}G_K\ar[dr,"{\eqref{diag: Kisin embedding}}",hook,swap]\ar[r,"{(\theequation)}",hook] & \check{G}\text{-}\mathrm{Vect}^{(\varphi,N_{\nabla})}(\fkS)\ar[d,"\text{forget}"]\\
  & \check{G}\text{-}\mathrm{Vect}^{\varphi}(\fkS).
    \end{tikzcd}
\end{equation*}
As the vertical (forgetful) functor is evidently faithful (and in fact also full in this case), it follows formally that the horizontal functor \eqref{arr:f} is also fully faithful. Our main result in this subsection is then roughly that this embedding induces an equivalence between the subcategories of objects of height $\leq p$. 
\begin{thm}\label{classification lattice}
Let $\lambda\in X_*(\check{T})^+$ be a dominant cocharacter such that 
\begin{align*}
    \langle \alpha,\lambda\rangle\leq p
\end{align*}
for all roots $\alpha$. Then the embedding \eqref{arr:f} restricts to an equivalence between the category of crystalline representations $G_K\to\check{G}(\mathbf{Z}_p)$ of (parallel) Hodge type $\lambda$, and the subcategory of $\check{G}$-$\mathrm{Vect}^{(\varphi,N_{\nabla})}(\fkS)$ consisting of objects whose underlying Breuil--Kisin module has Hodge type $\lambda$. 
\end{thm}
\begin{proof}
    Let $\fM$ be a $\check{G}$-Breuil--Kisin module of Hodge type $\lambda$ equipped with a monodromy $N_{\nabla}$ on $\fM\otimes S_{\max}$ as above. By the above discussion, the existence of $N_{\nabla}[1/p]$ implies that $\fM[1/p]$ comes from a crystalline representation $\rho: G_K\to\check{G}(\mathbf{Q}_p)$. If $D$ is the filtered $\varphi$-module associated to $\rho$, then there is a $G_K$-equivariant isomorphism $D\otimes_{K_0}B_{\max}\simeq \rho\otimes B_{\max}$ of $\check{G}$-torsors (with $G_K$ acting trivially on $D$). Also, there is a $(\varphi,N_{\nabla})$-equivariant isomorphism $\fM\otimes_{\fkS}S_{\max}[\tfrac{1}{E}]\simeq D\otimes_{K_0}S_{\max}[\tfrac{1}{E}]$ (see \textsection \ref{subsection kisin construction S max} above). We need to show that the $G_K$-action on $V\otimes B_{\max}$ preserves the submodule\footnote{As usual, as we are working with $\check{G}$-torsors, this is understood after pushing into algebraic representations of $\check{G}$. We will not comment further on this point.} $\fM\otimes_{\fkS}A_{\inf}$. 

The actions of $G_K$ and $N_{\nabla}$ on $D\otimes_{K_0}S_{\max}[\tfrac{1}{E}]\subseteq D\otimes_{K_0}B_{\max}$ satisfy $(\sigma-1)=\sum_{n\geq 1}(\tfrac{N_{\nabla}}{E})^n\otimes \tfrac{\log([\epsilon(\sigma)])^n}{n!}$\footnote{Since both the actions on $D$ are trivial, this reduces to the case of $S_{\max}[\tfrac{1}{E}]\subseteq B_{\max}$, where it can be checked directly; see the first sentence of \cite[Lem. 20.9]{bartlettCompositio}.}. Here for each $\sigma\in G_K$, $\epsilon(\sigma):=\tfrac{\sigma(\pi^{\flat})}{\pi^\flat}\in [\epsilon]^{\mathbf{Z}_p}\subseteq A_{\inf}$. By our assumption that $N_{\nabla}$ maps $\fM\otimes_{\fkS}S_{\max}\subseteq D\otimes S_{\max}[\tfrac{1}{E}]$ into $\fM\otimes uS_{\max}$, and the Leibniz rule, this implies that $(\sigma-1)(\fM)\subseteq \fM\otimes_{\fkS}u\varphi^{-1}(\mu)A_{\max}$ for each $\sigma\in G_K$. See the first few sentences of \cite[Proof of Lem. 2.13 (2)]{BaoPotentialdiag}.

    Fix a trivialization $\beta$ of the underlying $\check{G}$-torsor $\fM$. Let $C\in \check{G}(\fkS[\tfrac{1}{E}])$ be the action of $\varphi$ on $\beta$. Fix any $g\in G_K$ and let $Y\in \check{G}(A_{\max})$ be the action of $g$ on $\beta$. Then $Y\in\check{G}(A_{\max},u\varphi^{-1}(\mu))$ by the preceding paragraph. Here for an ideal $I$ in a ring $R$, we abbreviate $\check{G}(R,I):=\ker(\check{G}(R)\to \check{G}(R/I))$. Also, $Y=C\varphi(Y)g(C)^{-1}$ by the commutation of $\varphi$ and $G_K$. We will show that these two properties imply that $Y\in \check{G}(A_{\inf})$ when $C$ has Hodge type $\leq p$. Remark that for this one really needs to work intrinsically in $\check{G}$ as the condition of having type $\leq p$ is already not preserved after pushing to the adjoint representation of $\check{G}$.
    
 We claim that for any $N\geq 0$, the image of $Y$ in $\check{G}(A_{\max}/u^{p^N}\varphi^{-1}(\mu)(E/p))$ belongs to the image of $\check{G}(A_{\inf})$. Granting this, we show $Y\in \check{G}(A_{\inf})$ as follows. The claim implies in particular that $\overline{Y}\in \check{G}(A_{\max}/u^n)$ is the image of some $Y_n\in \check{G}(A_{\inf}/u^n)$ for all $n$. Since $A_{\inf}/u^n\hookrightarrow A_{\max}/u^n$, the $Y_n$ form a compatible system in $\lim_n \check{G}(A_{\inf}/u^n)=\check{G}(A_{\inf})$ (as $A_{\inf}$ is $u$-adically complete). So there is some $y'\in \check{G}(A_{\inf})$ with $y'=y$ in $\check{G}(A_{\max}/u^n)$ for all $n$. Since $A_{\max}$ is also $u$-adically complete, this implies $y=y'\in \check{G}(A_{\inf})$, as wanted. 

Back to our claim. Assume $N=0$. By assumption, $Y$ is given by a ring map $g: \O(\check{G})\to A_{\max}$ such that $g(I)\subseteq u\varphi^{-1}(\mu)A_{\max}$, where $I\subseteq \O(\check{G})$ is the ideal defining the identity. As $A_{\max}=A_{\inf}+\tfrac{E}{p}A_{\max}$ and $\O(\check{G})=I+A_{\inf}$\footnote{Here we view $\check{G}$ as living over $A_{\inf}$.}, this implies $g(\O(\check{G}))\subseteq A_{\inf}+u\varphi^{-1}(\mu)\tfrac{E}{p}A_{\max}$, and so $\O(\check{G})\xrightarrow{g} A_{\max}\to A_{\max}/u\varphi^{-1}(\mu)\tfrac{E}p{A_{\max}}$ factors through the subring $A_{\inf}/u\varphi^{-1}(\mu)E\hookrightarrow A_{\max}/u\varphi^{-1}(\mu)\tfrac{E}{p}A_{\max}$ (note that $A_{\inf}\cap u\varphi^{-1}(\mu)A_{\max}=u\varphi^{-1}(\mu)A_{\inf}$\footnote{To see this, recall a classical fact due to Fontaine that $\varphi^{-1}(\mu) A_{\inf}$ is the ideal of $x\in A_{\inf}$ such that $\varphi^{n}(x)\in \ker(\theta)$ for all $n\geq 1$. Given this, it remains to check that $A_{\inf}\cap uA_{\max}=uA_{\inf}$, which in turn is a general property of the `max' rings (see Lemma \ref{lem: properties max construction} (2), noting that $A_{\max}=A_{\inf}\langle \tfrac{u^e}{p}\rangle$)).} and $A_{\inf}/E\simeq A_{\max}/(E/p)$). Thus, $\bar{g}\in\check{G}(A_{\max}/u\varphi^{-1}(\mu)\tfrac{E}{p})$ comes from $\check{G}(A_{\inf}/u\varphi^{-1}(\mu)E)$, which in turn lifts to $\check{G}(A_{\inf})$ as $\check{G}$ is smooth and $A_{\inf}$ is $E$-adically complete. Thus, the claim holds for $N=0$. 

Assume the claim holds for $N\geq 0$. We first show that 
\begin{align}\label{eqn: adjoint Ep}
\mathrm{Ad}(C)(\check{G}(A_{\max},E^pQ))\subseteq \check{G}(A_{\max},Q)    
\end{align}
for any ideal $Q\subseteq A_{\max}$ such that $A_{\max}$ is $Q$-adically complete and $A_{\max}[\tfrac{1}{E}]$ is $Q$-adically separated. Conjugation by $C$ induces an $\fkS[\tfrac{1}{E}]$-algebra automorphism $\mathrm{Ad}(C)^*$ of $\O(\check{G})\otimes_{\fkS}\fkS[\tfrac{1}{E}]$. As in the proof of \cite[Lem. 4.3.11]{LevinMinuscule}, the condition that $C$ has height $\leq p$ implies that 
\begin{align}\label{eqn: Levin estimate Ad}
    \mathrm{Ad}(C)^*(I)\subseteq \sum_{n= 1}^NI^n\otimes_{\fkS}E^{-pn}+I^{N+1}[\tfrac{1}{E}]\quad \text{inside $\O(\check{G})[\tfrac{1}{E}]$}
\end{align}
for all $N$. 
Now, a point $g\in\check{G}(A_{\max},E^pQ)$ amounts to an $\fkS$-ring map $g: \O(\check{G})\to A_{\max}$ such that $g(I)\subseteq E^pQ$. The point $\mathrm{Ad}(C)(g)\in \check{G}(A_{\max}[\tfrac{1}{E}])$ is then given by the composition
\begin{align*}
    \mathrm{Ad}(C)(g): \O(\check{G})\xrightarrow{can} \O(\check{G})[\tfrac{1}{E}]\xrightarrow[\simeq]{\mathrm{Ad}(C)^*}\O(\check{G})\otimes_{\fkS}\fkS[\tfrac{1}{E}]\xrightarrow{g\otimes id} A_{\max}[\tfrac{1}{E}]. 
\end{align*}
Using the estimate \eqref{eqn: Levin estimate Ad} and the assumption $g(I)\subseteq E^pQ$, it is easy to see that the above composition maps $I$ into $Q+\ldots+Q^N+Q^{N+1}[\tfrac{1}{E}]$ in $A_{\max}[\tfrac{1}{E}]$ for any $N$. If $A_{\max}$ is $Q$-adically complete and $A_{\max}[\tfrac{1}{E}]$ is $Q$-adically separated, this implies that in fact $\mathrm{Ad}(C)(g)(I)\subseteq Q$ in $A_{\max}$, hence defines a point in $\check{G}(A_{\max},Q)$, as wanted. 

Let $J_N:=u^{p^N}\varphi^{-1}(\mu)\tfrac{E}{p}A_{\max}$ and $I_N:=u^{p^{N+1}}\mu A_{\inf}$. Since $\varphi(E)=E^p\bmod{pA_{\inf}}$, $\varphi(A_{\max})\subseteq A_{\inf}\langle \varphi(E)/p\rangle= A_{\inf}\langle E^p/p\rangle\subseteq A_{\inf}+(E^p/p)A_{\max}$. Thus, $\varphi(J_N)=u^{p^{N+1}}\mu\varphi(\tfrac{E}{p}A_{\max})\subseteq u^{p^{N+1}}\mu A_{\inf}+E^pu^{p^{N+1}}\varphi^{-1}(\mu)\tfrac{E}{p}A_{\max}=I_{N}+E^pJ_{N+1}$ (recall that $\tfrac{\mu}{\varphi^{-1}(\mu)}\in EA_{\inf}^\times$). 

By the induction hypothesis, we can write $Y=K_NY_N$ for some $Y_N\in \check{G}(A_{\inf})$ and $K_N\in \check{G}(A_{\max},J_N)$. We have $Y=C\varphi(Y)g(C)^{-1}=\mathrm{Ad}(C)(\varphi(K_N))C\varphi(Y_N)g(C)^{-1}$. By the preceding paragraph and Lemma \ref{lem: key splitting lemma G(A,I)} below, we can write $\varphi(K_N)=K'_NK''_N$ where $K'_N\in \check{G}(A_{\max},E^pJ_{N+1})$ and $K''_N\in\check{G}(A_{\inf},I_N)$. Thus $Y=\mathrm{Ad}(C)(K_N')(CK_N''\varphi(Y_N)g(C)^{-1})$. 

Clearly $A_{\max}$ is $J_{N+1}$-adically complete. We also have $A_{\max}[\tfrac{1}{E}]$ is $u$- (and hence $J_{N+1}$-) adically separated. Indeed, by Lemma \ref{lem: properties max construction} (4), $B_{\max}^+:=A_{\max}[1/p]$ is $u$-adically separated. But since $E\bmod{u}$ is a unit in $B_{\max}^+$, we have $B_{\max}^+/u^n\simeq (B^+_{\max}/u^n)[\tfrac{1}{E}]$ for all $n$, which implies $B_{\max}^+[\tfrac{1}{E}]=A_{\max}[\tfrac{1}{E}]$ is $u$-adically separated, as wanted. 

Thus we can apply \eqref{eqn: adjoint Ep} to the ideal $Q:=J_{N+1}$ to get $\mathrm{Ad}(C)(K_N')\in \check{G}(A_{\max},J_{N+1})$. This then also implies $CK_N''\varphi(Y_N)g(C)^{-1}\in \check{G}(A_{\max})\cap \check{G}(A_{\inf}[\tfrac{1}{E}])=\check{G}(A_{\inf})$, finishing the induction step. Note that since $A_{\inf}\cap u\varphi^{-1}(\mu)A_{\max}=u\varphi^{-1}(\mu)A_{\inf}$, in fact $Y\in \ker(\check{G}(A_{\inf})\to \check{G}(A_{\inf}/u\varphi^{-1}(\mu)))$, and so we obtain a crystalline $G_K$-action on $\fM\otimes_{\fkS}A_{\inf}$ (in the sense of Definition \ref{defn: crystalline GK action}). 
\end{proof}
The following lemma was used above. Here recall that for a ring $R$ and ideal $J$, $\check{G}(R,J):=\ker(\check{G}(R)\to \check{G}(R/J))$. 
\begin{lem}\label{lem: key splitting lemma G(A,I)}
    Let $R\to A$ be a ring map. Let $J,L$ respectively be ideals in $R$ and $A$ such that $J$ is contained in the Jacobson radical of $R$. Let $g\in \check{G}(A)$ be such that the corresponding ring map $g: \O(\check{G})\to A$ satisfies $g(I)\subseteq J+L$ (where $I\subseteq \O(\check{G})$ is the ideal defining the identity). Then $g\in \check{G}(R,J)\check{G}(A,L)$. 
\end{lem}
\begin{proof}
Replacing $A$ by $R+L$ we may assume that the map $R\twoheadrightarrow \bar{R}:=A/L$ is surjective. Then replacing $A$ by $A/L$, we may further assume that $L=0$. Thus, we are reduced to the following easier-looking statement: given a surjection $R\twoheadrightarrow \bar{R}$, then any element $g\in\check{G}(\bar{R},\bar{J})$ comes from $\check{G}(R,J)$, where $\bar{J}\subseteq \bar{R}$ is the image of $J$, an ideal contained in the Jacobson radical of $R$. 

Consider the open immersion (the big cell)
$\check{U}^{-}\times\check{T}\times \check{U}^+\hookrightarrow \check{G}$, where $\check{U}^+:=\prod_{\alpha^+}\check{U}_{\alpha}$ and similarly for $\check{U}^{-}$. Since $\bar{J}$ is contained in the Jacobson ideal of $\bar{R}$ and $g=1$ in $\check{G}(\bar{R}/\bar{J})$, $g: \Sp(\bar{R})\to\check{G}$ factors through the open cell. Thus it suffices to consider the cases of $\check{U}^{\pm 1}$ and $\check{T}$, which in turn reduces to $\mathbf{G}_a$ and $\mathbf{G}_m$. The former case is clear since $g\in \mathbf{G}_a(\bar{R},\bar{J})=\bar{J}$ clearly lifts to $J=\mathbf{G}_a(R,J)$; the latter case follows since $g\in \mathbf{G}_m(\bar{R},\bar{J})=1+\bar{J}$ also lifts to $1+J=\mathbf{G}_m(R,J)$ (here we also used that $J$ is contained in the Jacobson ideal of $R$ to ensure $1+J\subseteq R^\times$). 

Alternatively, at least when $R$ and $\bar{R}$ are $J$-adically complete, there is a much softer argument as follows. Lifting inductively, it suffices to show that for each $n\geq 1$ the map $\check{G}(R/J^{n+1})\to \check{G}(R/J^n )\times_{\check{G}(\bar{R}/J^n)}\check{G}(\bar{R}/J^{n+1}))$ is surjective. In turn this will follow from surjectivity of $\check{G}(R/J^{n+1},J^n/J^{n+1})\to\check{G}(\bar{R}/\bar{J}^{n+1},\bar{J}^n/\bar{J}^{n+1})$, but the latter identifies with the surjection $\check{\g}(J^{n}/J^{n+1})\to \check{\g}(\bar{J}^{n}/\bar{J}^{n+1})$ on Lie algebras.    
\end{proof}
\begin{remark}
Let $S$ be the usual Breuil ring, defined as the $p$-completed PD envelope of $\fkS$ at the ideal $(E(u))$. Since the map $\varphi: S_{\max}\hookrightarrow S$ exchanges the monodromy operators $Eu\tfrac{d}{du}$ and $u\tfrac{d}{du}$ on $S_{\max}$ and $S$ (up to the unit $\varphi(E)/p$ in $S$) respectively, the connection over $\fM\otimes_{\fkS}S_{\max}$ can be thought of as a Frobenius descent of the monodromy over $\fM\otimes_{\fkS,\varphi}S$ appearing in Breuil's theory of strongly divisible lattices. In particular, for Hodge--Tate weights in $[0,p-2]$, Theorem \ref{classification lattice} (for $\check{G}=\mathrm{GL}_n$) follows from the main theorem of Breuil's theory, proved in \cite{liu-breuil}. We initially only expected Theorem \ref{classification lattice} to hold in the slightly larger range $[0,p-1]$ (in analogy with the fact that the theory of Breuil--Kisin modules allows a classification of $p$-divisible groups over $\O_K$ that also works for $p=2$, in contrast to Breuil's earlier classification over $S$, which requires $p>2$). As far as we are aware, Theorem \ref{classification lattice} is the first classification of crystalline Galois lattices that works for Hodge--Tate weights in the range $[0,p]$\footnote{Apart from classifications that work without any restriction, such as those in \cite{prismatic-crystal} or \cite{GaoGK}, of course.}.


\end{remark}
\begin{remark}
For applications, it is also important to define a mod $p$ version of the category $\mathrm{Vect}^{(\varphi,N_{\nabla})}(\fkS)$ above. A point here is that as $p|E$ in $S_{\max}$ by design, the derivation on $\fM\otimes S_{\max}$ induces a \textit{linear} operator $N$ over $\fM\otimes_{\fkS} S_{\max}/p\simeq (\overline{\fM}/u^e)[X]$. There are two natural specializations $S_{\max}/p\to k[u]/u^e$, either by $E/p\mapsto 0$ or $u^e/p\mapsto 0$. Extending $N$ along the first gives precisely the mod $p$ Sen operator in \cite{DatFgauge}, \cite{GaoLiuSen}, and extending along the second map gives a linear endomorphism $N_0$ of $\overline{\fM}/u^e$. These two operators are subject to certain compatibilities with Frobenius and filtrations. When the Hodge--Tate range is $[0,p-1]$, we expect that the map $N_0$ (together with the compatibilities it satisfies) in fact determines $N$\footnote{This is similar to the fact due to Breuil that in the definition of mod $p$ Breuil modules one can discard the divided power variables and work with the simpler ring $k[u]/u^{ep}$ when the range is $[0,p-2]$.}. In this direction, we mention the recent manuscript \cite{BaoPotentialdiag}, which uses $N_0$ to construct a new resolution of spaces of crystalline representations with Hodge--Tate range $[0,p-1]$, and (with a lot more work) show potential diagonalizability of crystalline representations of Hodge--Tate weights $(2,1,0)$ for $\mathrm{GL}_3$. 

On the other hand, when the range is $[0,p]$, we expect that the mod $p$ Sen operator contains interesting constraints (especially when $e=1$). Thus, to obtain a mod $p$ version of the category $\mathrm{Vect}^{(\varphi,N_{\nabla})}(\fkS)$ that accommodates the range $[0,p]$, it seems necessary to take into account the mod $p$ Sen operator and its compatibilities. This will be discussed in more detail in a subsequent work, where we will use the resulting mod $p$ category to extend the results of \cite{BaoPotentialdiag} to all $p$.

For our applications, we also need the following version of Theorem \ref{classification lattice} for general coefficients $A$. The proof is very similar and is left to the reader.
\begin{prop}\label{prop: classification lattice general A}
Let $\lambda=(\lambda_{\tau})_{\tau: K\hookrightarrow E}$ be a tuple of dominant cocharacters. Let $\Lambda$ be a finite flat $\O$-algebra. Let $C\in L\check{G}^{\leq\lambda}(\Lambda)$ and let $\fM$ be the (trivialized) Breuil--Kisin module over $\fkS_\Lambda$ defined by $C$. Assume that $\fM$ admits a derivation on $\fM\otimes_{\fkS_\Lambda} S_{\max,\Lambda}$ linear over $Eu\tfrac{d}{du}$ such that $N_{\nabla}\varphi=\tfrac{pE}{\varphi(E)}\varphi N_{\nabla}$ and $N_{\nabla}\bmod{u}=0$. Assume 
\begin{align*}
    \langle \alpha,\lambda_{\tau}\rangle\leq p
\end{align*}
for all $\tau: K\hookrightarrow E$ and all roots $\alpha$. Then $\fM\otimes_{\fkS_\Lambda}A_{\inf,\Lambda}$ admits a crystalline $G_K$-action. In particular, $T_{\infty}(\fM): G_{K_{\infty}}\to \check{G}(\Lambda)$ extends to a crystalline representation $G_K\to \check{G}(\Lambda)$.
\end{prop}


\end{remark}
\subsection{Main results}
\begin{prop}\label{prop: monodromy imply crystalline GK action}
     Let $\lambda=(\lambda_{jk})$ be a tuple of dominant cocharacters. Assume that $p-1\geq\sum_{k, h_{\lambda_{jk}}\geq 1} (h_{\lambda_{jk}}-1)$ for each $j\in \mathbf{Z}/f\mathbf{Z}$ and the inequality is strict for some $j$. 

Let $\Lambda$ be a finite flat $\O$-algebra. Let $C\in L\check{G}^{\leq\lambda}(\Lambda)$ and let $\fM$ be the (trivialized) Breuil--Kisin module over $\fkS_\Lambda$ defined by $C$. Assume $\fM$ admits a derivation on $\fM\otimes_{\fkS_\Lambda} S_{\max,\Lambda}[\tfrac{1}{p}]$ linear over $Eu\tfrac{d}{du}$ such that $N_{\nabla}\varphi=\tfrac{pE}{\varphi(E)}\varphi N_{\nabla}$ and $N_{\nabla}\bmod{u}=0$. Then $\fM\otimes_{\fkS_\Lambda}A_{\inf,\Lambda}$ admits a crystalline $G_K$-action. In particular, $T_{\infty}(\fM): G_{K_{\infty}}\to \check{G}(\Lambda)$ extends to a crystalline representation $G_K\to \check{G}(\Lambda)$.
\end{prop}
\begin{proof}
This follows from Proposition \ref{prop: classification lattice general A} and Lemma \ref{lem: Bao's 1} below.
\end{proof}
Let $\Lambda$ be a finite flat $\O$-algebra. Under $\fkS_{\Lambda}\simeq \prod_{j}\Lambda[[u]]$, the Frobenius on $\fkS_{\Lambda}$ identifies with the endomorphism $(f_j)_j\mapsto (\varphi(f_{j-1}))_j$; here we denote also by $\varphi$ the $\Lambda$-linear map $\Lambda[[u]]\to\Lambda[[u]], u\mapsto u^p$. Similarly, $S_{\max,\Lambda}:=\fkS_{\Lambda}[\tfrac{E}{p}]^{\wedge}_{p}\simeq \prod_j S_{\max,j}$ where $S_{\max,j}:=\Lambda[[u]][\tfrac{E_j}{p}]^{\wedge}_{p}$.  

The following key estimate was used above. 
\begin{lem}\label{lem: Bao's 1}
Let $\lambda=(\lambda_{jk})_{j,k}$ be a tuple of dominant cocharacters. Assume that $p-1\geq\sum_{k, h_{\lambda_{jk}}\geq 1} (h_{\lambda_{jk}}-1)$ for each $j\in \mathbf{Z}/f\mathbf{Z}$ and the inequality is strict for some $j.$

Let $\Lambda$ be a finite flat $\O$-algebra. If $R\in \check{\g}(S_{\max,\Lambda}[\tfrac{1}{p}])$ satisfies 
    \begin{align*}
        \dlog(C)+pu^{p-1}\mathrm{Ad}(C)(\varphi(\tfrac{R}{E}))=\tfrac{R}{E}
    \end{align*}
    with $C\in LG^{\leq \lambda}(\Lambda)$, then in fact $R\in \check{\g}(S_{\max,\Lambda})$. 
\end{lem}
\begin{proof}
Write $h_{jk}:=h_{\lambda_{jk}}$. We view $C$ and $R$ as tuples $(C_j)_{\mathbf{Z}/f\mathbf{Z}}$ and $(R_j)_{\mathbf{Z}/f\mathbf{Z}}$ with $C_j\in LG^{\leq \lambda_j}(\Lambda)$ and $R_j\in \check{\g}(S_{\max,j}[\tfrac{1}{p}])$. Letting $\mathrm{Ad}^*(C_j):=(\prod_{k}(u-\pi_{jk})^{\max(h_{jk},1)})\mathrm{Ad}(C_j)$ and $\dlog^*(C_j):=\prod_{k}(u-\pi_{jk})^{\max(h_{jk},1)}\dlog(C_j)$, we can write the given equation as
    \begin{align}\label{eqn: Bao's 1}
        \underbrace{\dlog^*(C_j)}_{\text{$\in \check{\g}(\Lambda[[u]])$ by Lem. \ref{lem: estimate on dlog leq lambda}}}+\tfrac{p}{\varphi(E_{j-1})} u^{p-1}\mathrm{Ad}^*(C_j)(\varphi(R_{j-1}))=\prod_{h_{jk}\geq 1} (u-\pi_{jk})^{h_{jk}-1}R_j
    \end{align}
    for $j\in\mathbf{Z}/f\mathbf{Z}$. Choose $m\in\mathbf{Z}_{\geq 1}$ so that $R_j\in \check{\g}(\tfrac{S_{\max,j}}{\pi^m})$ for all $j$. Assume that $R_j\in \check{\g}(\tfrac{(\pi,u^{N_j})S_{\max,j}}{\pi^m})$ for each $j$, where $N_j\geq 0$. (Thus, this holds for $N_j=0$ by our choice of $m$.)  We will show that $R_j\in \tfrac{(\pi,u^{N_j+1})S_{\max,j}}{\pi^m}$ for each $j$. Since $p|u^e$ in $S_{\max,j}$, this will imply that $R_j\in \check{\g}(\tfrac{S_{\max,j}}{\pi^{m-1}})$, and we can continue this argument to obtain $R_j\in \check{\g}(S_{\max,j})$, as wanted.

    First, $u^{\sum_{h_{jk}\geq 1}(h_{jk}-1)}\in\pi{\Lambda}[[u]]+\prod_{h_{jk}\geq 1}(u-\pi_{jk})^{h_{jk}-1}$, so $u^{p-1}\in u^{\delta_j}(\pi{\Lambda}[[u]]+\prod_{h_{jk}\geq 1}(u-\pi_{jk})^{h_{jk}-1}S_{\max,j})$. Here $\delta_j:=p-1-\sum_{h_{jk}\geq 1}(h_{jk}-1)$. (Thus, by our assumption $\delta_j\in\mathbf{Z}_{\geq 0}$ for all $j$, and $>0$ for some $j$.) Also $\varphi(E)=E^p+pA$ for some unit $A\in \fkS$, so $\tfrac{p}{\varphi(E)}\in \fkS[[\tfrac{E^p}{p}]]$, and {so $p/\varphi(E_{j-1})\in \Lambda[[u]][[E_j^p/p]]$. Again since $\varphi(E)=E^p\bmod p\fkS$, we also have $\varphi(E_{j-1})\in E_{j}^p+p\Lambda[[u]]$ whence $\varphi(S_{\max,j-1})\subseteq \Lambda[[u]][[E_j^p/p]]$}. Since $p-1\geq h_{jk}-1$ for all $(j,k)$, $E_j^{p-1}\in \prod_{h_{jk}\geq 1} (u-\pi_{jk})^{h_{jk}-1}S_{\max,j}$. Thus by writing $(E_j^p/p)^n=E_j^{p-1}(E_j/p)^{p(n-1)+1}p^{(p-1)(n-1)}$ for each $n>0$, we see that ${\Lambda}[[u]][[E_j^p/p]]\subseteq \Lambda[[u]]+\prod_{h_{jk}\geq 1} (u-\pi_{jk})^{h_{jk}-1}S_{\max,j}$. Combining we get
    \begin{align}\label{eqn in Bao lemma}
        \tfrac{p}{\varphi(E_{j-1})}u^{p-1}\varphi(S_{\max,j-1})\subseteq u^{\delta_j}(\pi\Lambda[[u]]+(\prod_{h_{jk}\geq 1} (u-\pi_{jk})^{h_{jk}-1})S_{\max,j})\subseteq \pi\Lambda[[u]]+u^{\delta_j}(\prod_{h_{jk}\geq 1} (u-\pi_{jk})^{h_{jk}-1})S_{\max,j},
    \end{align}
    and so
    \begin{align*}
        \tfrac{p}{\varphi(E_{j-1})}u^{p-1}\mathrm{Ad}^*(C_j)(\varphi(R_{j-1})) &\in 
        \check{\g}(\tfrac{\pi\Lambda[[u]]}{\pi^m})+(\prod_{h_{jk}\geq 1} (u-\pi_{jk})^{h_{jk}-1})\check{\g}(\tfrac{(\pi,u^{pN_{j-1}+\delta_j})S_{\max,j}}{\pi^m})
    \end{align*}
    by Lemma \ref{lem: estimate Ad C leq lambda}. Since $\pi\Lambda[[u]]\cap \prod_{h_{jk}\geq 1} (u-\pi_{jk})^{h_{jk}-1}S_{\max,j}[\tfrac{1}{p}]=\pi(\prod_{h_{jk}\geq 1}(u-\pi_{jk})^{h_{jk}-1}){\Lambda}[[u]]$, it follows by combining with \eqref{eqn: Bao's 1} that $R_j\in \check{\g}(\tfrac{(\pi,u^{pN_{j-1}+\delta_j})S_{\max,j}}{\pi^m})$ for each $j$. Repeat this argument, we deduce that $R_j\in \check{\g}(\tfrac{(\pi,u^{p(pN_{j-2}+\delta_{j-1})+\delta_j})S_{\max,j}}{\pi^m})$,..., and finally that $R_j\in \check{\g}(\tfrac{(\pi,u^{p^fN_{j}+\delta_j+p\delta_{j-1}+\ldots+p^{f-1}\delta_{j-f+1}})S_{\max,j}}{\pi^m})\subseteq \check{\g}(\tfrac{(\pi,u^{N_j+1})S_{\max,j}}{\pi^m})$ for each $j$. (The last inclusion is where we use our assumption on the $\delta_j$.) 
\end{proof}
\begin{prop}\label{prop: G infty stable imply G K stable}
Assume that $p-1\geq\sum_{k, h_{\lambda_{jk}}\geq 1} (h_{\lambda_{jk}}-1)$ for each $j\in \mathbf{Z}/f\mathbf{Z}$ and the inequality is strict for some $j$. 

Let $\O'$ be the ring of integers in a finite extension of $E$ and $\rho: G_K\to \check{G}(\O'[\tfrac{1}{p}])$ be a crystalline representation of Hodge type $\lambda$. If $\rho(G_{K_{\infty}})\subseteq \check{G}(\O')$, then $\rho(G_K)\subseteq \check{G}(\O')$.
\end{prop}
\begin{proof}
Any such $\rho: G_{K_{\infty}}\to \check{G}(\O')$ comes from a Breuil--Kisin module over $\fkS_{\O'}$. Hence the result follows from Proposition \ref{prop: monodromy imply crystalline GK action}.
\end{proof}
\begin{remark}\label{rmk: stable lattice counterexample GLS}
(1) When all $h_{\lambda_{jk}}=1$, Proposition \ref{prop: G infty stable imply G K stable} recovers (for $\check{G}=\mathrm{GL}_n)$ the standard fact that any $G_{K_{\infty}}$-stable lattice in a crystalline $G_K$-representation of height $\leq 1$ is in fact $G_K$-stable. 


(2) The condition that the given bound is strict for some $j\in\mathbf{Z}/f\mathbf{Z}$ cannot be removed already when $\check{G}=\mathrm{GL}_2$. We illustrate this in both cases $e=1$ and $e>1$.
\begin{itemize}
    \item[(i)] When $e=1$, the above bound becomes: $h_j\leq p$ for all $j$, {and} $h_j<p$ for some $j$. The strict inequality cannot be removed. Otherwise the arguments below would imply that the mod $p$ crystalline stack $\overline{\X}_2^{\mathrm{cris},(0,p)}$ of parallel weight $\{0,p\}^{[K:\mathbf{Q}_p]}$ is irreducible. But it is known that this has two irreducible components. 
    \item[(ii)] Take any $e>1,p>2$ and let $K/\mathbf{Q}_p$ be a totally ramified extension of degree $e$. In this case, the above bound is $\sum_{k,h_{\lambda_k}\geq 1}(h_{\lambda_k}-1)<p-1$. Let $c$ be the class of the fixed uniformizer $\pi$ of $K$ in $H^1(G_K,\mathbf{F}(1))=K^\times/(K^\times)^{p}$. Then $c$ is nonzero, but it becomes zero after restricting to $H^1(G_{K_{\infty}},\mathbf{F}(1))$. By the proof of \cite[Prop. 5.2.9]{GLS12CrysExtension}, up to enlarging $\O$, there is a crystalline $E$-representation $V$ of $G_K$ and a $G_K$-stable $\O$-lattice $V_0\subseteq V$ whose reduction is the extension $0\to \mathbf{F}(1)\to \overline{V}_0\to \mathbf{F}\to 0$ given by $c$, and whose labeled Hodge--Tate weights are $\lambda_k=(-h_{k},0)$, where $h_{1}=p$ and $h_k=1$ for all $1\ne k\leq e$. Note that $\sum_{k,h_{\lambda_k}\geq 1}(h_{\lambda_k}-1)=p-1$. To finish, we will construct a $G_{K_{\infty}}$-stable $\O$-lattice in $V$ which is not $G_K$-stable. Since $c|_{G_{K_{\infty}}}=0$, there is a $G_{K_{\infty}}$-stable complement $l$ of $\mathbf{F}(1)$ in $\overline{V}_0$. Let $V_1$ be the inverse image of $l$ in $V_0$. Then $\varpi V_0\subseteq V_1\subseteq V_0$, so $V_1$ is a $G_{K_{\infty}}$-stable $\O$-lattice in $V$. Furthermore, since $c\ne 0$, the projection $l\xrightarrow{\simeq}\mathbf{F}$ is not $G_K$-equivariant, so $l$ (and hence $V_1$) is not $G_K$-stable, as wanted.
\end{itemize}
\end{remark}
\begin{remark}\label{rmk: counter example PGL2}
For a general finite flat $\O$-algebra $\Lambda$ (instead of $\O'$), a representation $\rho: G_{K_{\infty}}\to \check{G}(\Lambda)$ as above only admits a Breuil--Kisin model after enlarging $\Lambda$ in $\Lambda[\tfrac{1}{p}]$, so the preceding argument no longer works for $\Lambda$-valued representations. Indeed, Proposition \ref{prop: G infty stable imply G K stable} is false for $\Lambda$ in general; see the next paragraph for an example when $\check{G}=\mathrm{PGL}_2$. On the other hand, when $\check{G}=\mathrm{GL}_n$, the proposition still holds for $\Lambda$: one can simply forget the $\Lambda$-action and reduce to the case $\Lambda=\O$ treated above. 

Let $\check{G}=\mathrm{PGL}_2$ with diagonal torus $\check{T}$, $K=\mathbf{Q}_2, \pi=2$. Recall $X_*(\check{T})\simeq \mathbf{Z}$ with basis $a\mapsto [\mathrm{diag}(a,1)]$ and $X^*(\check{T})\simeq \mathbf{Z}$ with basis $\alpha:\mathrm{diag}(a,b)\mapsto \tfrac{a}{b}$. Also, $\Phi(\check{G})^+=\{\alpha\}$, $\alpha^{\vee}=2$ $X_*(\check{T})^+=\mathbf{Z}_{\geq 0}$ and $W=\{\pm 1\}$ acts on $X_*(\check{T})=\mathbf{Z}$ by $n\mapsto -n$.

Consider the representations 
\begin{align*}
    \rho_{+}: G_{\mathbf{Q}_p}\xrightarrow{\chi}\mathbf{G}_m(\mathbf{Z}_p)\xrightarrow{a\mapsto[\mathrm{diag}(a,1)]}\mathrm{PGL}_2(\mathbf{Z}_p)\;\text{and}\;\rho_{-}: G_{\mathbf{Q}_p}\xrightarrow{\chi}\mathbf{G}_m(\mathbf{Z}_p)\xrightarrow{a\mapsto[\mathrm{diag}(a^{-1},1)]}\mathrm{PGL}_2(\mathbf{Z}_p),
\end{align*}
where $\chi$ is the cyclotomic character. Then $\rho_{\pm 1}$ are both crystalline with Hodge type $1\in X_*(\check{T})$.

We claim that $\rho_{+}\equiv \rho_{-}\bmod{16}$ on $G_{\mathbf{Q}_{p,\infty}}$. Indeed, $\mathbf{Q}_{2,\infty}$ contains $\sqrt{2}=\zeta_8+\zeta_8^{-1}$, So $\chi(h)\equiv \pm 1\bmod{8}$ and hence $\chi^2(h)\equiv 1\bmod{16}$ for all $h\in G_{\mathbf{Q}_{p,\infty}}$. On the other hand, choose $g\in G_{\mathbf{Q}_p}$ with e.g. $\chi(g)=3$, then $\rho_+(g)\not\equiv \rho_{-}(g)\bmod{16}$.

Let $\Lambda:=\mathbf{Z}_2\times_{\mathbf{Z}/16}\mathbf{Z}_2$. Then $\Lambda$ is a finite flat $\mathbf{Z}_2$-algebra, $\Lambda[\tfrac{1}{p}]=\mathbf{Q}_2\times\mathbf{Q}_2$, and $\rho:=(\rho_+,\rho_{-}): G_{\mathbf{Q}_p}\to \mathrm{PGL}_2(\Lambda[\tfrac{1}{p}])$ satisfies $\rho(G_{\mathbf{Q}_{p,\infty}})\subseteq \mathrm{PGL}_2(\Lambda)$ but $\rho(G_{\mathbf{Q}_{p}})\nsubseteq \mathrm{PGL}_2(\Lambda)$. Finally, $\rho$ is also of Hodge type $\lambda=1$ and clearly $h_{\lambda}-1<p-1=1$.  
\end{remark}
\begin{prop}\label{prop: full faithfulness on torsion}
Let $\check{G}=\mathrm{GL}_n$. Assume that $p-1\geq\sum_{k, h_{\mu_{jk}}\geq 1} (h_{\mu_{jk}}-1)$ for each $j\in \mathbf{Z}/f\mathbf{Z}$, and that there is some $j$ so that the inequality is strict. 

Let $\Lambda$ be a finite flat $\O$-algebra and let $\Lambda\twoheadrightarrow A$ be a surjection onto a finite Artinian $\O$-algebra. Let $\rho,\rho': G_K\to \mathrm{GL}_n(\Lambda)$ be crystalline of Hodge type $\mu$, and let $\overline{\rho},\overline{\rho}'$ be the induced representations into $\mathrm{GL}_n(A)$. Then the restriction map 
\begin{align*}
    \Hom_{G_K}(\overline{\rho},\overline{\rho}')\simeq\Hom_{G_{K_{\infty}}}(\overline{\rho},\overline{\rho}')
\end{align*}
    is a bijection.
\end{prop}
\begin{proof}
  By definition, an element in $\mathrm{Hom}_{G_{K_{\infty}}}(\overline{\rho},\overline{\rho}')$ is given by an element $\bar{g}\in \check{G}(A)$ such that $\overline{\rho}'(\sigma)=\bar{g}\overline{\rho}(\sigma)\bar{g}^{-1}$ for all $\sigma\in G_{K_{\infty}}$. We need to show that this in fact holds for all $\sigma\in G_K$. By smoothness of $\check{G}$, $\bar{g}$ lifts to some $g\in \check{G}(\Lambda)$. Consider $\Lambda\times_{A}\Lambda$. This is a finite flat $\mathbf{\O}$-algebra with $(\Lambda\times_{A}\Lambda)[\tfrac{1}{p}]=\Lambda[\tfrac{1}{p}]\times \Lambda[\tfrac{1}{p}]$. Then the (crystalline) representation $\rho'':=(\rho',g\rho g^{-1}): G_K\to \check{G}(\Lambda[\tfrac{1}{p}]\times \Lambda[\tfrac{1}{p}])$ maps $G_{K_{\infty}}$ into $\check{G}(\Lambda)\times_{\check{G}(A)}\check{G}(\Lambda)=\check{G}(\Lambda\times_{A}\Lambda)$. As explained in Remark \ref{rmk: counter example PGL2}, Proposition \ref{prop: G infty stable imply G K stable} holds for any finite flat $\O$-algebra (in place of $\O'$) when $\check{G}=\mathrm{GL}_n$, and so $\rho''$ itself lands in $\check{G}(\Lambda\times_{A}\Lambda)$. In other words, $\overline{\rho}'=\bar{g}\overline{\rho}\bar{g}^{-1}$ on $G_K$. 
\end{proof}
\begin{remark}
	After writing an initial version of this paper, we learned that Propositions \ref{prop: G infty stable imply G K stable} and \ref{prop: full faithfulness on torsion} for parallel weights and $\check{G}=\mathrm{GL}_n$ have essentially been proven previously by Ozeki in \cite[Thm. 1.2, Cor. 4.21]{OzekiTorsionfull}. In contrast to our proof (which deduces the torsion statement from the characteristic $0$ statement), Ozeki first proves the full faithfulness result on torsion representations and then uses it to deduce the result in characteristic $0$.  For the former, he makes use of the theory of $(\varphi,\widehat{G})$-modules of Liu, and also relies crucially on the combinatorial classification of so-called maximal torsion Breuil--Kisin modules by Caruso--Liu. 
\end{remark}
\section{Stacks of Breuil--Kisin modules}
\subsection{Stacks of Breuil--Kisin modules} 
Let $A$ be a $p$-adically complete $\mathbf{Z}_p$-algebra, and let $\fM$ be a $\check{G}$-Breuil--Kisin module over $\fkS_A$. Up to passing to a cover $\Spf(A')\to \Spf(A)$, the torsor $\fM$ becomes trivial, say $\beta: \E_0\simeq \fM$. The isomorphism $\Phi_{\fM}$ is then given by an element $C\in \check{G}(\fkS_A[\tfrac{1}{E}])=L\check{G}(A)$. Changing the trivialization $\beta$ by $\beta g$ for $g\in \check{G}(\fkS_A)$ replaces $C$ by $g^{-1}C\varphi(g)$. Thus, the stack $Y$ over $\Spf(\O)$ taking a $p$-nilpotent $\O$-algebra $A$ to the groupoid of $\check{G}$-Breuil--Kisin modules with $A$-coefficients is represented by the quotient $[(L\check{G})^{\wedge}_{p}/_{\varphi}(L^+\check{G})^{\wedge}_{p}]$ of $(L\check{G})^{\wedge}_{p}$ by the right action $(C,g)\mapsto g^{-1}C\varphi(g)$. 
\begin{remark}\label{rmk: not literal BK module}
We note however that, for a general $p$-adically complete (not necessarily $p$-nilpotent) algebra $A$, the $\Spf(A)$-points of $[(L\check{G})^{\wedge}_{p}/_{\varphi}(L^+\check{G})^{\wedge}_{p}]$ are $\check{G}$-torsors $\fM$ over $\fkS_{A}$ with an isomorphism $(\varphi^*\fM)[\tfrac{1}{E}]^{\wedge}_{p}\simeq \fM[\tfrac{1}{E}]^{\wedge}_{p}$, so are not literally Breuil--Kisin modules!
\end{remark}
Let $\lambda$ be a Hodge type, viewed as a tuple of dominant cocharacters as usual. 
\begin{defn}
We define $Y^{\leq \lambda}$ to be the closed substack $[(L\check{G}^{\leq \lambda})^{\wedge}_{p}/_{\varphi} (L^+\check{G})^{\wedge}_{p}]$.     
\end{defn}
This is represented by a flat, finitely presented $p$-adic formal algebraic stack over $\Spf(\O)$. Moreover, by Lemma \ref{lem: Bhatt algebraization}, for each $p$-adically complete $\O$-algebra $A$, the $\Spf(A)$-points of $Y^{\leq\lambda}$ can indeed be interpreted as (certain) Breuil--Kisin modules with $A$-coefficients. This resolves the issue in Remark \ref{rmk: not literal BK module}.

\begin{remark}
    When $\check{G}=\mathrm{GL}_n$, there is a standard notion of Breuil--Kisin modules of height in $[0,h]$ and one often works within the resulting stack $Y^{\leq h}$. As all $\check{G}$-torsor maps are isomorphisms, this does not quite make sense for a general $\check{G}$. The stack $Y^{\leq\lambda}$ above will play the role of $Y^{\leq h}$ and simply serves as a \textit{finite type} ambient space for our considerations with $\check{G}$-Breuil--Kisin modules.
\end{remark}

\mysubsubsection{Imposing monodromy condition} Let $A$ be a $p$-adically complete and \textit{flat} $\O$-algebra, and let $\fM\in Y^{\leq\lambda}(A)$ be a $\check{G}$-Breuil--Kisin module. As for the classical case when $A=\mathbf{Z}_p$, we claim that there is a unique derivation $N$ over $\fM\otimes S_{\max,A}[\tfrac{1}{E}]$ over $N_{\nabla}=Eu\tfrac{d}{du}$ such that $N\varphi=\tfrac{pE}{\varphi(E)}\varphi N$ and $N\bmod u=0$. Passing to a cover of $\Spf(A)$, we may assume that $\fM$ admits a trivialization so that the Frobenius on $\fM$ is given by some $C\in \check{G}(\fkS_A[\tfrac{1}{E}])$. Then the monodromy $N$ corresponds\footnote{More precisely, $N_{\infty}$ is the difference between $N$ and the trivial derivation on $\fM\otimes S_{\max,A}[\tfrac{1}{E}]$ (with respect to the chosen trivialization of $\fM$). See \cite[\textsection 4.1]{levinFL} for more details.} to an element $N_{\infty}=N_{\infty}(C)$  in $\check{\g}(uS_{\max,A}[\tfrac{1}{E}])$ such that 
\begin{align}\label{equation N infty}
N_{\infty}=\tfrac{pE}{\varphi(E)}\mathrm{Ad}(C)(\varphi(N_{\infty}))+Eu\dlog(C)    
\end{align}
This has a unique solution by the next lemma. 
\begin{lem}
    Equation \eqref{equation N infty} has a unique solution in $\check{\g}(uS_{\max,A}[\tfrac{1}{E}])$.  
\end{lem}
\begin{proof}
    For uniqueness, it suffices to show that if $X\in \check{\g}(uS_{\max,A}[\tfrac{1}{E}])$ satisfies $X=p\mathrm{Ad}(C)(\varphi(X))$, then $X=0$. But this is clear because then $X$ is infinitely divisible by $u$, and hence is zero as $S_{\max,A}[\tfrac{1}{E}]\subseteq (K_0\otimes_{\mathbf{Z}_p}A)[[u]]$ is $u$-adically separated.

    Now for existence, noting that the given equation can be written as $(1-p\mathrm{Ad}(C)\varphi)(\tfrac{N_{\infty}}{E})=u\dlog(C)$, it suffices to show that the terms of the series 
    \begin{align*}
    \sum_{n\geq 0}(p\mathrm{Ad}(C)\varphi)^n(u\dlog(C))
    \end{align*}
    tend to zero. More precisely, using Lemmas \ref{lem: estimate on dlog leq lambda}, \ref{lem: estimate Ad C leq lambda} and the fact that $\tfrac{\varphi(E)}{p}$ is a unit in $S_{\max}$, we see by induction that $(p\mathrm{Ad}(C)\varphi)^n(u\dlog(C))\in \tfrac{p^nu^{p^n}}{p^{nh}}\tfrac{1}{E^{h}}\check{\g}(S_{\max,A})$ for any $n\geq 0$, where $h:=\max_{j,k}(1,h_{\lambda_{jk}})$. Since $p|u^e$ in $S_{\max}$, it is clear that $\tfrac{u^{p^n}}{p^{nh}}\in uS_{\max}$ for all $n\gg 0$ and tends to $0$ in the $u$-adic topology on $S_{\max}$ (for which it is complete) as $n\to \infty$. Thus the series converges to a limit in $\check{\g}(\tfrac{u}{E^{h}}S_{\max,A}[\tfrac{1}{p}])$. 
\end{proof}
\begin{defn}
    With the above notation, we say that $\fM$ satisfies the monodromy condition (or simply the condition $\nabla_{\infty}$) if $N$ preserves $\fM\otimes S_{\max}[\tfrac{1}{p}]$, or equivalently, if the $N_{\infty}(C)\in \check{\g}(uS_{\max,A}[\tfrac{1}{p}])$. 
\end{defn}

As $S_{\max,A}[\tfrac{1}{p}]/E\simeq K\otimes_{\mathbf{Q}_p}A[\tfrac{1}{p}]$, the quotient $S_{\max,A}[\tfrac{1}{E}]/S_{\max,A}[\tfrac{1}{p}]$ is projective over $A[\tfrac{1}{p}]$. Thus, there is a \textit{closed} subscheme $\Sp(A[\tfrac{1}{p}])^{\nabla_{\infty}}$ of $\Sp(A[1/p])$ cutting the condition $N_{\infty}(C)\in \check{\g}\otimes uS_{\max,A}[1/p]$,  whose formation commutes (in the obvious sense) with any ring map $A\to B$ of flat $p$-adically complete $\O$-algebras. If $\Sp(A^{\nabla_{\infty}})$ is the flat closure of $\Sp(A[1/p])^{\nabla_{\infty}}$ in $\Sp(A)$, then its formation commutes with any \textit{flat} ring map $A\to B$ of flat $p$-adically complete $\O$-algebras. Pick a smooth cover $\Spf(A)\to Y^{\leq\lambda}$ for a $p$-flat $p$-adically complete $\O$-algebra $A$, and let $R:=\Spf(A)\times_{Y^{\leq\lambda}}\Spf(A)$ so that $[\Spf(A)/R]\simeq Y^{\leq\lambda}$. By the previous compatibility, it is easy to see that the closed subscheme $\Spf(A^{\nabla_{\infty}})$ is $R$-invariant (i.e. $\Spf(A^{\nabla_{\infty}})\times_{Y^{\leq\lambda}}\Spf(A)$ and $\Spf(A)\times_{Y^{\leq\lambda}}\Spf(A^{\nabla_{\infty}})$ identify inside $R$) and hence descends to a closed substack $Y^{\leq\lambda,\nabla_{\infty}}\hookrightarrow Y^{\leq\lambda}$, which has the property that for any $p$-adically complete \textit{flat} $\O$-algebra $A$, $Y^{\leq\lambda,\nabla_{\infty}}(A)$ is the subgroupoid of Breuil--Kisin modules $\fM\in Y^{\leq\lambda}(A)$ satisfying the condition $\nabla_{\infty}$. See the proof of \cite[Prop. 4.8.2]{EGstack}. In fact, by \cite[Prop. 4.8.6]{EGstack}, demanding this characterization of $A$-points for \textit{finite flat} $\O$-algebras $A$ already determines the closed substack $Y^{\leq\lambda,\nabla_{\infty}}$ uniquely. Moreover, by our discussion in \textsection \ref{section: p adic Hodge}, for a finite flat $\O$-algebra $A$, $Y^{\leq\lambda,\nabla_{\infty}}(A)$ is the subgroupoid of Breuil--Kisin modules $\fM\in Y^{\leq\lambda}(A)$ whose associated $G_{K_{\infty}}$-representations $T_{\infty}(\fM)[\tfrac{1}{p}]$ extend to crystalline representations $G_K\to \check{G}(A[1/p])$ (necessarily of Hodge type $\leq \lambda$ at all closed points\footnote{Note though that $\rho$ need not have a well-defined Hodge type in case $A[\tfrac{1}{p}]$ is not local.}, by Lemma \ref{rem: Hodge type for ring of integers} below).
\mysubsubsection{Fixing Hodge types}
We next show that, in the presence of the $\nabla_{\infty}$-condition, the condition of having a fixed Hodge type cuts out a \textit{closed} substack inside $Y^{\leq\lambda,\nabla_{\infty}}$. 
\begin{prop}
    For each Hodge type $\mu\leq \lambda$, there exists a flat $p$-adic formal algebraic closed substack $Y^{\mu,\nabla_{\infty}}$ of $Y^{\leq\lambda,\nabla_{\infty}}$, which is uniquely determined by the property that, its groupoid of $A$-valued points, for any finite flat $\O$-algebra $A$, consists of $\check{G}$-Breuil--Kisin modules $\fM$ whose associated $G_{K_{\infty}}$-representations $T_{\infty}(\fM)[1/p]$ extend to crystalline $G_K$-representations of Hodge type $\mu$. Moreover, $Y^{\leq\lambda,\nabla_{\infty}}$ is the scheme-theoretic union of the $Y^{\mu,\nabla_{\infty}}$ for $\mu\leq \lambda$. 
\end{prop}
\begin{proof}
    We first consider the case $\check{G}=\mathrm{GL}_n$. Let $A$ be a topologically of finite type $p$-adically complete, flat $\O$-algebra and let $\fM\in Y^{\leq\lambda,\nabla_{\infty}}(A)$. Pushing the filtration $\mathrm{Fil}^{i}\varphi^*\fM:=\varphi^*\fM\cap E^i\fM, i\in \mathbf{Z}$ along $\varphi^*\fM\twoheadrightarrow\varphi^*\fM/E$ and inverting $p$, this gives a filtration $(\mathrm{Fil}^i\varphi^*\fM/E\fil{i-1}\varphi^*\fM)[1/p]$ on the finite projective $K\otimes_{\mathbf{Z}_p}A$-module $(\varphi^*\fM/E)[1/p]$. We claim that the formation of this filtration is compatible with base
changes $A\to B$ of $p$-adically complete topologically of finite type flat $\O$-algebras. For later use, we note that this implies in particular that the graded pieces of this filtration are finite projective $K\otimes_{\mathbf{Z}_p}A$-modules. Exactly as in the proof of \cite[Prop. 4.7.2]{EGstack}, we are reduced to showing that the map $K(A[1/p]/\m)\otimes_{A[1/p]/\m}B[1/p]/\m_B\to K(B[1/p]/\m_B)$ is an isomorphism for any maximal ideal $\m_B$ of $B[1/p]$ (see \textit{loc. cit.} for the notation, noting that the ring $A$ there is our $A[1/p]$ and similarly for $B$). This again follows by comparison with the de Rham filtration on the corresponding $G_K$-representations. This last step is where we use the assumption that $\fM[1/p]$ satisfies the $\nabla_{\infty}$-condition. By working with a smooth cover $\Spf(A)\to Y^{\leq\lambda,\nabla_{\infty}}$, the existence of the closed substack $Y^{\mu,\nabla_{\infty}}$ then follows easily from the claim (see the proof of \cite[Prop. 4.8.2]{EGstack}). 

Now consider the case of general $\check{G}$. For each representation $\chi: \check{G}\to\mathrm{GL}_n$, we have a natural map $Y_G^{\leq\lambda,\nabla_{\infty}}\to Y_{\mathrm{GL}_n}^{\leq h,\nabla_{\infty}}$ for some $h\gg 0$ depending on $\lambda$. Let $Y^{\mu,\nabla_{\infty}}$ be the $\O$-flat part of the intersection of the closed substacks $Y_G^{\leq\lambda,\nabla_{\infty}}\times_{ Y_{\mathrm{GL}_n}^{\leq h,\nabla_{\infty}}}Y_{\mathrm{GL}_n}^{\chi\circ\mu,\nabla_{\infty}}$ as $\chi$ varies. Then the $A$-points of $Y^{\mu,\nabla_{\infty}}$, for any finite flat $\O$-algebra $A$, are as claimed. Uniqueness of $Y^{\mu,\nabla_{\infty}}$ is \cite[Prop. 4.8.6]{EGstack}.

Finally, we show that the morphism $\coprod_{\mu\leq\lambda}Y^{\mu,\nabla_{\infty}}\to Y^{\leq\lambda,\nabla_{\infty}}$ is scheme-theoretically dominant. Let $\Z$ be its scheme-theoretic image; this is a $p$-flat closed substack of $Y^{\leq\lambda,\nabla_{\infty}}$. Thus, to show that $\Z=Y^{\leq\lambda,\nabla_{\infty}}$, it suffices by \cite[Prop. 4.8.6]{EGstack} to show that any map $\Spf(A)\xrightarrow{\rho} Y^{\leq\lambda,\nabla_{\infty}}$ for a finite flat $\O$-algebra $A$ factors through $\Z$. By design, $\rho$ comes from a crystalline representation $\rho: G_K\to\check{G}(A[\tfrac{1}{p}])$. Write $A[\tfrac{1}{p}]=\prod_i B_i$ as a finite product of local rings, and let $A_i$ be the image of $A\to B_i$. Then each $A_i[\tfrac{1}{p}]$ is local and the map $\coprod_i \Spf(A_i)\to \Spf(A)$ is scheme-theoretically dominant. Thus, it suffices to show that each restriction $\rho|_{A_i}$ factors through a $Y^{\mu,\nabla_{\infty}}$ for some $\mu\leq \lambda$. This is clear since $\rho|_{A_i}: G_K\to \check{G}(A_i[\tfrac{1}{p}])$ has a well-defined Hodge type (as $A_i[\tfrac{1}{p}]$ is local), which is necessarily $\leq \lambda$ by the Bruhat decomposition for $L\check{G}_E^{\leq \lambda}$ and Lemma \ref{rem: Hodge type for ring of integers} (applied to the closed point of $A_i[\tfrac{1}{p}]$). 
\end{proof}
\mysubsubsection{Hodge types via Breuil--Kisin modules} Let $\O'$ be the ring of integers in a finite extension $E'$ of $E$. Let $\fM$ be a $\check{G}$-Breuil--Kisin module over $\fkS_{\O'}$. Then the torsor $\fM$ is trivial and as usual $\varphi_{\fM}$ is given by an element $C\in L\check{G}(\O')$ which is well-defined up to $\varphi$-conjugation by $(L^+\check{G})(\O')$. In particular, $C[\tfrac{1}{p}]$ yields a well-defined element in $L^+\check{G}(E')\backslash L\check{G}(E')/L^+\check{G}(E')$, and hence by the Bruhat decomposition, a tuple of dominant cocharacters $\mu\in X_*(\check{T})^{+}_{\tau: K\hookrightarrow E}$. Said differently, we have $C[\tfrac{1}{p}]\in L\check{G}^{\mu}_E(E')$ (by definition of $L\check{G}_E^{\mu}$). 

Now assume in addition that $\fM[\tfrac{1}{p}]$ satisfies the monodromy condition $\nabla_{\infty}$ so that it arises from a (unique) crystalline representation $\rho: G_K\to \check{G}(E')$. This has a well-defined Hodge type (as $\Sp(E')$ is connected). 
\begin{lem}\label{rem: Hodge type for ring of integers}
    The Hodge type of $\rho$ agrees with $\mu$. 
\end{lem}
\begin{proof}
Let $\mu'$ be the Hodge type of $\rho$, again viewed as a geometric conjugacy class of a tuple of cocharacters in $X_*(\check{T})$. By e.g. \cite[Lem. 3.0.10]{balajithesis}, it suffices to show that for any representation $r:\check{G}\to\mathrm{GL}_n$, $r\circ\mu$ and $r\circ\mu'$ are $\prod_{\tau}\mathrm{GL}_n(\overline{E})$-conjugate. As the formations of $\mu$ and $\mu'$ are functorial in $\check{G}$, we are reduced to the case $\check{G}=\mathrm{GL}_n$ where the lemma is well-known.  
\end{proof}
\begin{construction}
    We let $L\check{G}^{\leq\lambda,\nabla_{\infty}}$ be the inverse image of the closed substack $Y^{\leq\lambda,\nabla_{\infty}}$ under the map $(L\check{G}^{\leq\lambda})^{\wedge}_{p}\to Y^{\leq\lambda}$. (Thus, by definition $L\check{G}^{\leq\lambda,\nabla_{\infty}}$ is a functor on $p$-nilpotent rings, and as usual for a $p$-adically complete ring $A$, we write $L\check{G}^{\leq\lambda,\nabla_{\infty}}(A):=L\check{G}^{\leq\lambda,\nabla_{\infty}}(\Spf(A))$.) 

Similarly, we define the closed subfunctor $L\check{G}^{\mu,\nabla_{\infty}}\subseteq L\check{G}^{\leq\lambda,\nabla_{\infty}}$ for each Hodge type $\mu\leq \lambda$. Recall also the locally closed subfunctor $L\check{G}_E^{\lambda}$ of $L\check{G}_E$.
\end{construction} 
\begin{lem}\label{lem: isolate LG^mu}
    Let $\Lambda$ be a finite flat $\O$-algebra. Let $C\in L\check{G}^{\leq\lambda,\nabla_{\infty}}(\Lambda)$. Let $\mu\leq\lambda$. Then $C\in L\check{G}^{\mu,\nabla_{\infty}}(\Lambda)$ if and only if $C[\tfrac{1}{p}]\in (L\check{G}_E^{\mu})(\Lambda[\tfrac{1}{p}])$. 
\end{lem}
More precisely, here we use Lemma \ref{lem: Bhatt algebraization} to view $C\in L\check{G}^{\mu,\nabla_{\infty}}(\Lambda)\subseteq (L\check{G}^{\leq\lambda})^{\wedge}_p(\Spf(\Lambda))\simeq L\check{G}^{\leq\lambda}(\Lambda)$ as a $\Sp(\Lambda)$-point of $L\check{G}^{\leq\lambda}\subseteq L\check{G}$. In particular, $C\in L\check{G}_E(\Lambda[\tfrac{1}{p}])$ and it then makes sense to speak of this being a point of the subfunctor $L\check{G}^{\mu}_E$.

\begin{proof}
Assume that $C[\tfrac{1}{p}]\in (L\check{G}_E^{\mu})(\Lambda[\tfrac{1}{p}])$. Write $\Lambda[\tfrac{1}{p}]=\prod_{i}B_i$ as a finite product of local rings. For each $i$, let $\Lambda_i$ be the image of $\Lambda\to B_i$. Then each $\Lambda_i[1/p]$ is local and the map $\coprod_i \Spf(\Lambda_i)\to \Spf(\Lambda)$ is scheme-theoretically dominant. Thus, to show that the map $\Spf(\Lambda)\xrightarrow{C
} L\check{G}^{\leq\lambda,\nabla_{\infty}}$ factors through the 
\textit{closed} subfunctor $L\check{G}^{\mu,\nabla_{\infty}}$, we may replace $\Lambda$ by each $\Lambda_i$ and so assume that $\Lambda[\tfrac{1}{p}]$ is local. Let $\fM$ be the (trivialized) Breuil--Kisin module given by $C$. Then by assumption, $\fM[\tfrac{1}{p}]$ comes from a crystalline representation $\rho: G_K\to \check{G}(\Lambda[\tfrac{1}{p}])$. We need to show that $\rho$ is of Hodge type $\mu$. But since $\Sp(\Lambda[\tfrac{1}{p}])$ is connected, $\rho$ has a well-defined Hodge type, which then has to be $\mu$ if $C[1/p]\in (L\check{G}^{\mu})(\Lambda[1/p])$ by applying Lemma \ref{rem: Hodge type for ring of integers} to the closed point of $\Lambda[\tfrac{1}{p}]$. 

Conversely, assume $C\in L\check{G}^{\mu,\nabla_{\infty}}(\Lambda)$. In particular, $C\in L\check{G}^{\leq\mu}(\Spf(\Lambda))=L\check{G}^{\leq\mu}(\Lambda)$. We want to show that the point $\Sp(\Lambda[\tfrac{1}{p}])\xrightarrow{C} L\check{G}_E^{\leq\mu}$ factors through the \textit{open} subfunctor $L\check{G}_E^{\mu}$. Thus, by considering $(\Lambda[\tfrac{1}{p}])_{\mathrm{red}}$ and decomposing, we may assume that $\Lambda[\tfrac{1}{p}]$ is a finite extension $E'$ of $E$. Then $\Lambda\subseteq \O_{E'}$, and the result again follows from Lemma \ref{rem: Hodge type for ring of integers}. 
\end{proof}
\subsection{\texorpdfstring{$\check{G}$}{G}-crystalline lifting rings}
In this subsection we show that under the bound in Proposition \ref{prop: G infty stable imply G K stable}, the stack $Y^{\mu,\nabla_{\infty}}$ gives a ``resolution'' of the space of crystalline representations of Hodge type $\mu$.

Let $\overline{\rho}: G_K\to \check{G}(\mathbf{F})$ be a continuous representation. Let $R^{\square}_{\overline{\rho}}$ be the universal lifting $\O$-algebra of $\overline{\rho}$, with universal lift $\rho: G_K\to \check{G}(R^{\square}_{\overline{\rho}})$. 

\begin{thm}\label{thm: balaji}
For each Hodge type $\mu$, there is a unique $\O$-flat quotient $R^{\mathrm{cris},\mu}_{\overline{\rho}}$ of $R^{\square}_{\overline{\rho}}$ with the property that an $\O$-map $R^{\square}_{\overline{\rho}}\to B$ to a finite $E$-algebra factors through $R_{\overline{\rho}}^{\mathrm{cris},\mu}$ if and only if the composite $G_K\to\check{G}(R_{\overline{\rho}}^{\square})\to\check{G}(B)$ is crystalline of Hodge type $\mu$. 

Furthermore, $R_{\overline{\rho}}^{\mathrm{cris},\mu}[\tfrac{1}{p}]$ and $R_{\overline{\rho}}^{\mathrm{cris},\mu}\otimes \mathbf{F}$ are both zero or both equidimensional of dimension $\dim_E\check{G}_E+\sum_{\tau:K\hookrightarrow E}\dim_E \mathrm{Fl}_{\mu_{\tau}}$.
\end{thm}
\begin{proof}
    This is \cite{balajithesis}, except for the claim about $R_{\overline{\rho}}^{\mathrm{cris},\mu}\otimes \mathbf{F}$, which follows from the claim for $R_{\overline{\rho}}^{\mathrm{cris},\mu}[\tfrac{1}{p}]$ by a commutative algebra argument (see \cite[Lem. 2.1]{BM14}). 
\end{proof}
Let $Y^{G_K}/\Spf(\O)$ be the stack of Breuil--Kisin modules equipped with a crystalline $G_K$-action and $Y^{\mu,G_K}$ be the closed substacks of objects of Hodge type $\mu$ from \cite[\textsection 16]{bartlettCompositio} (these would be denoted by $Y_{\check{G}}$ and $Y_{\check{G}}^{\mu}$ in \textit{loc. cit.}). Recall that $Y^{\mu,G_K}$ is a $p$-flat finite type $p$-adic formal algebraic stack over $\Spf(\O)$.
\begin{lem}\label{lem: iso of stacks of GK and nabla infty}
Assume that $p-1\geq\sum_{k, h_{\mu_{jk}}\geq 1} (h_{\mu_{jk}}-1)$ for each $j\in \mathbf{Z}/f\mathbf{Z}$ and that the inequality is strict for some $j$. 

Then forgetting the $G_K$-action defines an isomorphism $Y^{\mu,G_K}\xrightarrow{\simeq} Y^{\mu,\nabla_{\infty}}$. Moreover, $Y^{\mu,G_K}_{\mathbf{F}}$ is precisely the inverse image of $Y_{\mathbf{F}}^{\mu,\nabla_{\infty}}$ under the forgetful map $Y^{G_K}_{\mathbf{F}}\to Y_{\mathbf{F}}$.  
\end{lem}
\begin{proof}
For the first assertion, the main point here is that, under the bound on $\mu$, the $\Lambda$-points of $Y^{\mu,G_K}$ and $Y^{\mu,\nabla_{\infty}}$ are isomorphic for all finite flat $\O$-algebras $\Lambda$ by Propositions \ref{prop: crystalline classification via GK action} and \ref{prop: monodromy imply crystalline GK action}. The desired isomorphism of stacks then follows by a general stack-theoretic result. More precisely, let $Y^{\mu,\G_K}\to Y^{\leq \mu}$ be the forgetful map. Then the closed immersion $Y^{\mu,G_K}\times_{Y^{\leq \mu}}Y^{\mu,\nabla_{\infty}}\hookrightarrow Y^{\mu,G_K}$ is an isomorphism by \cite[Prop. 4.8.6]{EGstack}. The resulting map $Y^{\mu,G_K}\to Y^{\mu,\nabla_{\infty}}$ is then an isomorphism by Lemma \ref{lem: iso of stacks via finite flat pts} below.

Now by the proof of \cite[Thm. 18.1]{bartlettCompositio}, under the given bound on $\mu$, a Breuil--Kisin module in $Y_{\mathbf{F}}^{\mu,\nabla_{\infty}}\hookrightarrow Y_{\mathbf{F}}^{\leq\mu}$ can only support at most one crystalline $G_K$-action. Combining with the first assertion, this implies that the map $Y_{\mathbf{F}}^{\mu,G_K}\to Y_{\mathbf{F}}^{G_K}\times_{Y_\mathbf{F}}Y_{\mathbf{F}}^{\mu,\nabla_{\infty}}\to Y_{\mathbf{F}}^{\mu,\nabla_{\infty}}$ is an isomorphism, as wanted.
\end{proof}
\begin{lem}\label{lem: iso of stacks via finite flat pts}
Let $X$ and $Y$ be $p$-flat finite type $p$-adic formal algebraic stacks over $\Spf(\O)$. Let $f: X\to Y$ be a morphism such that $f: X(\Lambda)\to Y(\Lambda)$ is an isomorphism for all finite flat $\O$-algebras $\Lambda$. Then $f$ is an isomorphism.
\end{lem}
\begin{proof}
Since $X$ and $Y$ are $p$-adic, $f$ is always representable by algebraic stacks. Assume first that $f$ is representable by algebraic spaces\footnote{This reduction is not strictly necessary, but we find it convenient to deal with sets rather than groupoids.}. Replacing $f$ by its pullback along a smooth chart $\Spf(B)\to \Y$, we may assume that $X$ and $Y$ are both $p$-adic formal algebraic spaces with $Y$ affine. It suffices to show that $f$ is a bijection on $A$-points for any finite local artinian $\O$-algebras $A$. Surjectivity follows from Corollary \ref{cor: lifting artinian pts stack} and surjectivity on finite flat $\O$-points. For injectivity, let $x_1,x_2\in X(A)$ with $f(x_1)=f(x_2)$. By Corollary \ref{cor: lifting artinian pts stack}, there exist $x_i'\in X(\Lambda_i)$ lifting $x_i$ via maps $\Lambda_i\to A$ for some finite flat $\Lambda_i$. Then $(f(x_1'),f(x_2'))$ defines a point in $Y(\Lambda_1)\times_{Y(A)}Y(\Lambda_2)=Y(\Lambda_1\times_A \Lambda_2)$ (equality holds as $Y$ is affine). By assumption, this lifts to a point in $X(\Lambda_1\times_{A}\Lambda_2)$ (noting that $\Lambda_1\times_A \Lambda_2$ is finite flat over $\O$). Let $\tilde{x_i}\in X(\Lambda_i)$ be the induced points. By design, $f(\tilde{x_i})=f(x_i')$ and so $\tilde{x_i}={x_i'}$ by assumption. Thus, $x_1=x_2$ in $X(A)$, as wanted.   

Now for a general $f$, the diagonal $X\to X\times_YX$ is always representable by sheaves (and hence by algebraic spaces). It is also a bijection on finite flat $\O$-points. Thus, by the above discussion, this is an isomorphism onto the flat part of $X\times_YX$, and in particular is an monomorphism. This means that $f$ is always representable by algebraic spaces.
\end{proof}
We finish by briefly recalling the relationship between the stack $Y^{\mu,G_K}$ (hence also the stack $Y^{\mu,\nabla_{\infty}}$ via Lemma \ref{lem: iso of stacks of GK and nabla infty}) and the crystalline lifting ring $R_{\overline{\rho}}^{\mathrm{cris},\mu}$.

As recalled in \cite[Construction 16.5]{bartlettCompositio}, there is a proper and scheme-theoretically dominant morphism of schemes $\L_{\overline{\rho}}^{\mu}\to \Sp(R_{\overline{\rho}}^{\mathrm{cris},\mu})$ which is an isomorphism after inverting $p$, and a flat morphism $\L_{\overline{\rho}}^{\mu}\otimes_{\O}\mathbf{F}\to Y^{\mu,G_K}\otimes_{\O}\mathbf{F}$. (Roughly, these fit into a Cartesian diagram 
\begin{displaymath}
    \begin{tikzcd}
    (\L_{\overline{\rho}}^{\mu})^{\wedge}\ar[d]\ar[r,twoheadrightarrow] & \Spf(R_{\overline{\rho}}^{\mathrm{cris},\mu})\ar[r,hook] &{\Spf(R_{\overline{\rho}}^{\square})}\ar[d]\\ 
Y^{\mu,G_K}\ar[rr] & & {\text{\' etale $(\varphi,\Gamma_K)$-modules in $\check{G}$-bundles}},
    \end{tikzcd}
\end{displaymath}
where $(-)^{\wedge}$ denotes the $\m_{R_{\overline{\rho}}^{\square}}$-adic completion of $\L^{\mu}_{\overline{\rho}}$. We mention the stack of \' etale $(\varphi,\Gamma_K)$-modules in $\check{G}$-bundles here mainly for expository purposes; one can define the fiber $(\L_{\overline{\rho}}^{\mu})^{\wedge}$ directly as in \cite{bartlettCompositio}.)

\section{A mod \texorpdfstring{$p$}{p} local model}
\subsection{Preliminary lemmas}


\begin{lem}\label{lem: lifting artinian points}
    Let $(R,\m)$ be a complete local Noetherian $\mathbf{Z}_p$-algebra with finite residue field. Assume $R$ is $p$-flat. Then any $\mathbf{Z}_p$-map $R\to A$ to a finite Artinian $\mathbf{Z}_p$-algebra factorizes as $R\to C\twoheadrightarrow A$ for some finite flat $\mathbf{Z}_p$-algebra $C$.
\end{lem}
\begin{proof}
We claim that the case of general $A$ follows from the case when $A=R/\m^N$ for some $N$. Indeed, we may assume that $A$ is local. Then the map $R\to A$ factors through $R/\m^N$ for some $N\geq 1$. By the case of $R/\m^N$, we have a factorization $R\to C\to R/\m^N\to A$ with $C$ finite flat over $\mathbf{Z}_p$. It remains to enlarge $C$ so that the composite $C\to A$ is surjective. If $\mathbf{F}/\mathbf{F}_p$ is the residue field of $A$, then $A$ naturally lives over $W(\mathbf{F})$, and we replace $C$ by $C\otimes_{\mathbf{Z}_p}W(\mathbf{F})$. Now, as $\m_A$ is $\mathbf{Z}_p$-finite, we can write $\m_A=\mathbf{Z}_px_1+..+\mathbf{Z}_px_k$ and choose $n$ large so that all $x_j^n=0$. Then the map $C[X_1,...,X_k]/(X_1^n,...,X_k^n)\to A, X_i\mapsto x_i$ is surjective, whose source is still finite flat over $\mathbf{Z}_p$, as claimed.

Thus, it suffices to show that the map $R\to R/\m^N$ factors as $R\to C\twoheadrightarrow R/\m^N$ for some finite flat $\mathbf{Z}_p$-algebra $C$. Since $R[1/p]$ is Noetherian, we have $\bigcap_{\p,n}\p^n=0$, where the intersection is taken over all maximal ideals $\p$ of $R[1/p]$ and all $n\geq 1$. To simplify notation, write the set of ideals $\{\p^n\cap R\}_{\p,n}$ as $\{\q_i\}_i$ (for some index set). Since $R\hookrightarrow R[1/p]$ by flatness of $R$, $\bigcap_i \q_i=0$. We claim that there is a \textit{countable} subset $\{\q_1,\q_2,\ldots\}$ of the $\{\q_i\}$ whose intersection is still $0$. For each $i$ we have $\q_i=\cap_n (\q_i+\m^n)$ by Artin--Rees. Thus $\cap_i \q_i=\cap_{n}\cap_i(\q_i+\m^n)$. But since $R/\m^n$ is finite (by our assumption that $R/\m$ is finite), the set $\{\q_i+\m^n\}_i$ is actually finite. This implies the claim since $\q_i+\m^n\supseteq 
    \q_i$. 

    Now let $\p_j:=\cap_{1\leq i\leq j}\q_i$. Then the $(\p_j)_j$ is a decreasing sequence of ideals in $R$ whose intersection is $0$. We claim that for any $N\geq 1$, there exist $j$ so that $\p_j\subseteq \m^N$. To see this, since $R/\m^N$ is Artinian, the sequence $\{\p_j+\m^N\}_j$ stabilizes for $j\geq j_0$ large enough. Similarly, the sequence $\{p_j+\m^{N+1}\}_{j\geq j_0}$ stabilizes for $j\geq j_1>j_0$ large enough. Continuing this, we obtain a sequence $j_0<j_1<\ldots$ such that $\p_{j_k}\equiv \p_{j_i}\bmod{\m^{N+i}}$ for all $k>i\geq 0$. Choose any $x_0\in\mathfrak p_{j_0}$. By the previous sentence, we may recursively choose \(x_{i+1}\in\mathfrak p_{j_{i+1}}\) such that \(x_{i+1}\equiv x_i\pmod{\mathfrak m^{N+i}}\) for all $i\geq 0$. By completeness of $R$, there is some \(x\in R\) so that \(x\equiv x_i\pmod{\mathfrak m^{N+i}}\) for every \(i\geq 0\). Then for any $i$, we have $x\in \cap_{k\geq i}(\p_{j_k}+\m^{N+k})\subseteq \cap_{k\geq i}(\p_{j_i}+\m^{N+k})=\p_{j_i}$, and so $x\in \cap_{i}\p_{j_i}=0$. In particular, $x_0\in \m^{N}$. Since $x_0\in \p_{j_0}$ is arbitrary, we have $\p_{j_0}\subseteq \m^N$, as wanted.
    
    To finish the proof of the lemma, it remains to show that $C:=R/\p_j$ is a finite flat $\mathbf{Z}_p$-algebra. By construction, $C$ embeds into a finite product of rings of the form $R[1/p]/\p^n$ for maximal ideals $\p$ of $R[1/p]$ and any such quotient is finite over $\mathbf{Q}_p$ (as the residue field of $R[1/p]$ at $\p$ is a finite extension of $\mathbf{Q}_p$). Thus, we are left to show that any $\mathbf{Z}_p$-algebra map from $R$ to a finite $\mathbf{Q}_p$-algebra lands in some finite $\mathbf{Z}_p$-subalgebra. This is standard; see e.g. \cite[Lem. 4.8.7]{EGstack} for a more general result. 
    \end{proof}
\begin{remark}
    Lemma \ref{lem: lifting artinian points} generalizes with a similar proof \cite[Lem. 4.1.2]{BartlettSigma}, which proves the same statement under the extra assumption that $R$ is reduced. This is a useful improvement as reducedness is often nontrivial to establish in practice. For instance, in our case we will apply it to the stacks $Y^{\lambda,\nabla_{\infty}}$, which are not obviously analytically unramified.

    By reversing the above argument, one can also show that the $p$-flatness assumption on $R$ is in fact necessary for the lemma to hold. 
\end{remark}
\begin{cor}\label{cor: lifting artinian pts stack}
    Let $\Z$ be a $p$-flat and finite type $p$-adic formal algebraic stack over $\Spf(\O)$. Then any $A$-point of $\Z$, for $A$ a finite Artinian $\O$-algebra, comes from an $\Lambda$-point for some finite flat $\O$-algebra $\Lambda$ (via a surjection $\Lambda\twoheadrightarrow A$).  
\end{cor}
\begin{proof}
    We may assume $A$ is local, say with residue field $\mathbf{F}'$ (a finite extension of $\mathbf{F}$). Let $x_0$ be the $\mathbf{F}'$-point induced by the given point $x\in\Z(A)$, and let $\Spf(R)\to \Z$ be a versal ring of $\Z$ at $x_0$. Then $R$ is a $p$-flat complete local Noetherian $\O$-algebra with residue field $\mathbf{F}'$. By versality, there is a map $\Sp(A)\to \Spf(R)$ lifting the given point $x$. We can then use Lemma \ref{lem: lifting artinian points} to lift this point further to a $\Lambda$-point of $\Spf(R)$ (hence of $\Z$) for some finite flat $\O$-algebra $\Lambda$, as desired.  
\end{proof}
\subsection{The mod \texorpdfstring{$p$}{p} local model}
The following lemma is the key to the proof of the mod $p$ local model theorem (Theorem \ref{thm: local model}). 
\begin{lem}\label{lem: nabla 0 vs infty}
Assume $\mu=(\mu_{jk})_{j,k}$ is a tuple of dominant cocharacters such that
\begin{align}\label{bound for key lemma}
    \sum_{k, h_{\mu_{jk}}\ge 1}(h_{\mu_{jk}}-1)\le p-1
\end{align}
for each $j\in\mathbf{Z}/f\mathbf{Z}$ \emph{and} the inequality is strict for some $j$. 

Let $\Lambda$ be a finite flat $\O$-algebra. 
\begin{itemize}
    \item[\emph{(1)}] For any $C\in L\check{G}^{\mu,\nabla_{\infty}}(\Lambda)$, there exists $C'\in L\check{G}^{\mu,\nabla_{0}}(\Lambda)$ so that $C=C'$ in $L\check{G}^{\leq\mu}(\Lambda/\pi)$. 
    \item[\emph{(2)}] For any $C\in L\check{G}^{\mu,\nabla_{0}}(\Lambda)$, there exists $C'\in L\check{G}^{\mu,\nabla_{\infty}}(\Lambda)$ so that $C=C'$ in $L\check{G}^{\leq\mu}(\Lambda/\pi)$. 
\end{itemize}
\end{lem}
In the proof below, the readers may find it useful to first consider the case $f=1$; the argument for general $f$ is similar, but more involved due to the ``cyclic'' structure on the embeddings $j\in\mathbf{Z}/f\mathbf{Z}$. One could try to work throughout with $\mathrm{Res}_{W(k)/\mathbf{Z}_p}\check{G}$ in place of $\check{G}$ to reduce to the case $f=1$, but this would result in a slightly more restrictive bound (and one would also not be able to formulate the condition that \eqref{bound for key lemma} is strict for some $j$).  
\begin{proof}
Let $h_{jk}:=h_{\mu_{jk}}$. As usual, we view $C=(C^{(j)})_j$ where $C^{(j)}\in \check{G}(\Lambda[[u]][\tfrac{1}{E_j}])$. 

(1) Let $C\in L\check{G}^{\mu,\nabla_{\infty}}(\Lambda)$. By definition, there is $N\in \tfrac{u}{E}\check{\g}(S_{\max,\Lambda}[\tfrac{1}{p}])$ such that $N=u\dlog(C)+\mathrm{Ad}(C)(p\varphi(N))$. By Lemma \ref{lem: Bao's 1}, in fact $N\in \tfrac{u}{E}\check{\g}(S_{\max,\Lambda})$. Write $N=\tfrac{u}{E}R$ for some $R\in\check{\g}(S_{\max,\Lambda})$. We are going to find $A\in \ker(\check{G}(\mathfrak{S}_{\Lambda})\to \check{G}(\mathfrak{S}_{\Lambda}/\pi))$ such that $u\dlog(CA)\in \frac{u}{E}\check{\g}(\mathfrak{S}_{\Lambda})$. It suffices to show $u\dlog(CA)\in \frac{u}{E}\check{\g}(S_{\max,\Lambda})$. Note that 
    \[
    u\dlog(CA)=u\dlog(C)+\mathrm{Ad}(C)(u\dlog(A))=N+u\mathrm{Ad}(C)(\dlog(A)-u^{p-1}\tfrac{p}{\varphi(E)}\varphi(R)).
    \]
Let $P_j=\prod_{k, h_{jk}\ge 1}(u-\pi_{jk})^{h_{jk}-1}$. Then $\deg(P_j)<p$ by the given bound on $\mu$. By Lemma \ref{lem: estimate Ad C leq lambda}, it is enough to solve for each embedding $j$
\[\dlog(A^{(j)})-u^{p-1}\tfrac{p}{\varphi(E_{j-1})}\varphi(R^{(j-1)})\equiv 0 \bmod P_j\check{\g}(S_{\max,j})\]
such that $A^{(j)}\in \ker(\check{G}(\Lambda[[u]])\to \check{G}(\Lambda[[u]]/\pi))$. 
    By \eqref{eqn in Bao lemma}, we can write $u^{p-1}\tfrac{p}{\varphi(E_{j-1})}\varphi(R^{(j-1)})\equiv \pi B_j \bmod P_j\check{\g}(S_{\max,j})$ for some $B_j\in \check{\g}(\Lambda[[u]])$. Thus, it suffices to solve $\dlog(A_j)\equiv \pi B_j \bmod P_j\check{\g}(\Lambda[[u]])$. This is possible by Lemma \ref{lem: solution in truncated ring} below. Now let $C':=CA$. Then $C'\in L\check{G}^{\leq\mu,\nabla_0}(\Lambda)$ and $C\equiv C'\bmod \pi$. Since $C[\tfrac{1}{p}]\in L\check{G}_E^{\mu}(\Lambda[\tfrac{1}{p}])$ by Lemma \ref{lem: isolate LG^mu}, also $C'\in L\check{G}^{\mu,\nabla_{0}}(\Lambda)$. \\

(2) Let $C\in L\check{G}^{\mu,\nabla_0}(\Lambda)$. We will construct by induction a sequence $(C_n,R_n)_{n\geq 1}$ with $C_1=C$ such that
\begin{itemize}
    \item[(i)] $C_{n+1}=C_nA_n$ with $A_n\in \ker(\check{G}(\fkS_{\Lambda})\to \check{G}(\fkS_{\Lambda}/\pi^{1+d(n)}))$;
    \item[(ii)] $R_n\in u\check{\g}(S_{\max,\Lambda})$ and $R_{n}-R_{n-1}\in \pi^{d(n)}u\check{\g}(S_{\max,\Lambda})$;
    \item[(iii)] $u\mathrm{dlog}(C_n)+\mathrm{Ad}(C_n)(p\varphi(\tfrac{R_{n-1}}{E}))=\tfrac{R_n}{E}$,
\end{itemize}
for each $n\geq 1$ (where $R_0:=0$). Here $0=d(1)\leq d(2)\leq d(3)\leq \ldots$ is a non-decreasing sequence with $d(n+ef)>d(n)$ for all $n$ (all we need is that $d(n)$ is unbounded).

By (i), the sequence $(C_n)$ will then converge $p$-adically to some $C'\in L\check{G}^{\leq\mu}(\Lambda)$ of the form $C'=CA'$ for some $A'\in \ker(\check{G}(\fkS_{\Lambda})\to \check{G}(\fkS_{\Lambda}/\pi))$. In particular, $C'\in L\check{G}_E^{\mu}(\Lambda[\tfrac{1}{p}])$, and also $C'=C$ in $L\check{G}^{\leq\mu}(\Lambda/\pi)$. As the $d(n)$ is unbounded, (ii) implies that $(R_n)$ converges $p$-adically to some $R\in \check{\g}(uS_{\max,\Lambda})$. Then $u\dlog(C')+p\mathrm{Ad}(C')(\varphi(\tfrac{R}{E}))=\tfrac{R}{E}$ by (iii), and so $C'\in L\check{G}^{\mu,\nabla_{\infty}}(\Lambda)$ by Lemma \ref{lem: isolate LG^mu}.

Set $R_1:= Eu\dlog(C)$. Then $R_1\in \check{\g}(u\fkS_{\Lambda})\subseteq \check{\g}(uS_{\max,\Lambda})$ as $C\in L\check{G}^{\leq\mu,\nabla_0}(\Lambda)$. Assume $n\geq 1$ and we have constructed $(C_m,R_m,d(m))_{m\leq n}$. We first construct $(C_{n+1},R_{n+1})$ with $d(n+1)=t$, where $t:=d(n)$. Write $C_{n+1}=C_nA_n$ (with $A_n$ to be constructed), and define $R_{n+1}$ by
\[u\mathrm{dlog}(C_nA_n)+\mathrm{Ad}(C_nA_n)(p\varphi(\tfrac{R_{n}}{E}))=\tfrac{R_{n+1}}{E}.\]
Then $R_{n+1}=R_n+E\mathrm{Ad}(C_n)(u\dlog(A_n)+(\mathrm{Ad}(A_n)-1)(p\varphi(\frac{R_n}{E}))+p\varphi(\frac{R_n-R_{n-1}}{E}))$. We first claim that we can choose $A_n=(A_n^{(j)})\in \ker(\check{G}(\mathfrak{S}_{\Lambda})\to \check{G}(\mathfrak{S}_{\Lambda}/\pi^{1+t}))$ so that for each $j\in\mathbf{Z}/f\mathbf{Z}$, 
\[u\dlog(A_n^{(j)})+(\mathrm{Ad}(A_n^{(j)})-1)(p\varphi(\tfrac{R_n^{(j-1)}}{E_{j-1}}))+p\varphi(\tfrac{R_n^{(j-1)}-R_{n-1}^{(j-1)}}{E_{j-1}})\equiv 0 \bmod  uP_j\check{\g}(S_{\max,j}).\]
This will imply that $R_{n+1}\in u\check{\g}(S_{\max,\Lambda})$.

To this end, by (ii) and \eqref{eqn in Bao lemma}, we can write $p\varphi(\tfrac{R_n^{(j-1)}}{E_{j-1}})\equiv \pi uB_n^{(j)} \bmod u^{1+\delta_j}P_j\check{\g}(S_{\max,j})$ and $p\varphi(\tfrac{R_n^{(j-1)}}{E_{j-1}})-p\varphi(\tfrac{R_{n-1}^{(j-1)}}{E_{j-1}})=p\varphi(\tfrac{R_n^{(j-1)}-R_{n-1}^{(j-1)}}{E_{j-1}})\equiv \pi^{t}\pi uC_n^{(j)}\bmod \pi^{t}u^{1+\delta_j}P_j\check{\g}(S_{\max,j})$ for $B_n^{(j)},C_n^{(j)}\in\check{\g}(\Lambda[[u]])$. Then it suffices to solve 
\begin{align*}
    u\dlog(A_n^{(j)})+(\mathrm{Ad}(A_n^{(j)})-1)(\pi uB_n^{(j)})\equiv -\pi^{1+t}uC_n^{(j)}\bmod  uP_j\check{\g}(\Lambda[[u]]).
\end{align*}
This is again possible by Lemma \ref{lem: solution in truncated ring} below.

We now check that $R_{n+1}-R_n\in \pi^{t}u\check{\g}(S_{\max,\Lambda})$. We have $(R_{n+1}-R_n)=E\mathrm{Ad}(C_n)(u\dlog(A_n)+(\mathrm{Ad}(A_n)-1)(p\varphi(\tfrac{R_n}{E}))+p\varphi(\tfrac{R_n-R_{n-1}}{E}))$, or 
\begin{savenotes}
\begin{multline*}
   P_j(R^{(j)}_{n+1}-R^{(j)}_n)={\mathrm{Ad}^*(C_n^{(j)})}(\underbrace{u\dlog(A^{(j)}_n)}_{\in\mbox{\footnote{This follows the condition on $A_n$ and naturality of $\dlog$ with respect to the ring map $\fkS_{\Lambda}\to\fkS_{\Lambda}/\pi^{1+t}$.}} \pi^{1+t}u\check{\g}(\Lambda[[u]])}+\\ (\underbrace{\mathrm{Ad}(A^{(j)}_n)-1)(p\varphi(\tfrac{R_n^{(j-1)}}{E_{j-1}}))}_{\in\mbox{\footnote{Similarly, $\mathrm{Ad}(A_n)-1$ maps $\check{\g}(S_{\max,\Lambda})$ into $\pi^{1+t}\check{\g}(S_{\max,\Lambda})$ by naturality of the adjoint action.}} \pi^{1+t}p\varphi(\check{\g}(\tfrac{uS_{\max,j-1}}{E_{j-1}})))}+\underbrace{p\varphi(\tfrac{R_n^{(j-1)}-R_{n-1}^{(j-1)}}{E_{j-1}})}_{\in\pi^t p\varphi(\check{\g}(\tfrac{u S_{\max,j-1}}{E_{j-1}}))}),
\end{multline*}
\end{savenotes}
where as before $\mathrm{Ad}^*(C_n^{(j)}):=E_jP_j\mathrm{Ad}(C_n^{(j)})$.  Applying \eqref{eqn in Bao lemma} again (and Lemma \ref{lem: estimate Ad C leq lambda}) we get $P_j(R_{n+1}^{(j)}-R_n^{(j)})\in \pi^{1+t}u\check{\g}(\Lambda[[u]])+\pi^{t}u^{1+\delta_j}P_j\check{\g}(S_{\max,j})$. It follows that
\begin{align}\label{eqn: estimate R n+1 - R n}
    R_{n+1}^{(j)}-R_n^{(j)}\in \pi^{1+t}u\check{\g}(\Lambda[[u]])+\pi^{t}u^{1+\delta_j}\check{\g}(S_{\max,j})\subseteq \pi^{t}u\check{\g}(S_{\max,j}).
\end{align} 
Note that by repeating the above process, we have now constructed the $(C_m,R_m,d(m))$ for all $m\geq 1$, satisfying all the required conditions, except possibly for the property that $d(n+[K:\mathbf{Q}_p])>d(n)$. We now show how to achieve this last condition. This is where we use the assumption that $\delta_j>0$ for some $j$.

Namely, by using \eqref{eqn: estimate R n+1 - R n} and \eqref{eqn in Bao lemma} repeatedly\footnote{This is similar to the argument in Lemma \ref{lem: Bao's 1}, but is slightly more involved here as we are also varying the index $n$ (and not just the embeddings $j\in\mathbf{Z}/f\mathbf{Z}$).}, we deduce that  
\[R_{n+k+1}^{(j+k)}-R_{n+k}^{(j+k)}\in \pi^{1+t}u\check{\g}(\Lambda[[u]])+\pi^tu(\pi, u^{p^{k}\delta_j+p^{k-1}\delta_{j+1}+\cdots+\delta_{j+k}})\check{\g}(S_{\max,j+k}),\]
for all $j$ and $k\geq 0$.
Take $k=ef-1$ we get $R_{n+ef}^{(j-1)}-R_{n+ef-1}^{(j-1)}\in \pi^{1+t}u\check{\g}(\Lambda[[u]])+\pi^t u(\pi,u^e)\check{\g}(S_{\max,j})\subseteq \pi^{1+t}u\check{\g}(S_{\max,j})$ since $p^k\delta_j+\cdots+\delta_{j+k}\ge e(\delta_0+\delta_1+\cdots+\delta_{f-1})\ge e$ and $u^e\in \pi S_{\max,\Lambda}$. We are done. 
\end{proof}
The following lemma was used above. 
\begin{lem}\label{lem: solution in truncated ring}
    Let P be a monic polynomial over $\Lambda$ of degree $q<p$ such that $P\equiv u^q\bmod \pi$. Let $B,C\in \check{\g}(\Lambda[[u]])$ and let $m$ be a positive integer. Then there exists $A\in \ker(\check{G}(\Lambda[[u]])\to \check{G}(\Lambda[[u]]/\pi^m))$ such that
    \[\dlog(A)+(\mathrm{Ad}(A)-1)(\pi B)\equiv \pi^m C \bmod P\check{\g}(\Lambda[[u]]).\]
\end{lem}
\begin{proof}
The result is clear if $q=0$ (i.e. $P=1$). Assume that $q>0$. Define $T\colon \check{G}(\Lambda[[u]])\to \check{\g}(\Lambda[[u]])$ by $T(A)=\pi^mC-\dlog(A)-(\mathrm{Ad}(A)-1)(\pi B)$. We construct $(A_r)_{r\geq m}$ in $\check{G}(\Lambda[[u]])$, starting from $A_m=1$, such that $A_{r+1}\equiv A_r \bmod \pi^r$, and 
    \[T(A_r) \in \pi^r\check{\g}(\Lambda[[u]])+P\check{\g}(\Lambda[[u]])\quad\text{for all $r\geq m$}.\]
    Then these $A_r$ converge to an element $A\in\check{G}(\Lambda[[u]])$ satisfying all the desired conditions.

Since $q>0$, we have $\Lambda[[u]]\simeq \Lambda[u]^{\wedge}_{P}$ (by e.g. Lemma \ref{lem: A[[u]] A p complete}), so $\Lambda[[u]]=P\Lambda[[u]]+\Lambda[u]_{<q}$. Since $q<p$ by assumption, $\tfrac{d}{du}: u\Lambda[u]_{<q}\to \Lambda[u]_{<q}$ is an isomorphism. Thus, given $A_r$, there is $X_r\in \check{\g}(u\Lambda[u]_{<q})$ such that $T(A_r)\equiv \pi^r \tfrac{dX_r}{du} \bmod P\check{\g}(\Lambda[[u]])$. We can view $\pi^r X_r$ as an element of $\check{\g} (\pi^r\Lambda[[u]]/\pi^{r+1}\Lambda[[u]])\simeq \ker(\check{G}(\Lambda[[u]]/\pi^{r+1})\to \check{G}(\Lambda[[u]]/\pi^r))$. Lift $\pi^r X_r$ to an element $U_r\in \check{G}(\Lambda[[u]])$, then $U_r\equiv 1\bmod \pi^r$ and $\dlog (U_r)\equiv \pi^r \tfrac{dX_r}{du} \bmod \pi^{r+1}$\footnote{This can be checked by reducing to the case $\check{G}=\mathrm{GL}_n$, where it is easy.}. Set $A_{r+1}=A_rU_r$, then  
    \[T(A_{r+1})=T(A_r)-\mathrm{Ad}(A_r)(\dlog(U_r)+(\mathrm{Ad}(U_r)-1)(\pi B))\in \pi^{r+1}\check{\g}(\Lambda[[u]])+P\check{\g}(\Lambda[[u]]).\qedhere\]
\end{proof}
\begin{remark}
Lemma \ref{lem: solution in truncated ring} is a new technical improvement that ultimately allows us to obtain the bound $\leq p+e-1$ in Theorem \ref{main thm intro}, as opposed to the more restrictive bound $\leq p$ from \cite{bartlettCompositio}. In \textit{loc. cit.} (see also \cite[Lem. C.3.2]{BaoFeng1}), the approach is to first solve some differential equations \textit{rationally} and then find an integral truncation $A$ of the solution (see \cite[Lem. 17.12]{bartlettCompositio}). Here, we observe that it suffices to solve the differential equations modulo suitable polynomials and for this we can find the integral solution $A$ directly, under a better bound.
\end{remark}
\mysubsubsection{} Let $L^+_N\check{G}$ be the kernel of reduction mod $u^N$ on $L^+\check{G}$. The quotient $L^+\check{G}_{\mathbf{F}}/L^+_N \check{G}_{\mathbf{F}}$ identifies with the group $\check{\G}_N:=(\mathrm{Res}_{(k[u]/u^N)/\mathbf{F}_p}\check{G})_{\mathbf{F}}$; this is a smooth connected algebraic group over $\mathbf{F}$. 

As is now standard, there is $N\gg 0$ (depending on $\lambda)$ such that the actions of $L^+_N \check{G}_{\mathbf{F}}$ on $L\check{G}^{\leq\lambda}_{\mathbf{F}}$ are equivalent, i.e., for all $g\in L^+_N \check{G}_{\mathbf{F}}$ and $X\in L\check{G}^{\leq\lambda}_{\mathbf{F}}$ there is a unique $h\in L^+_N \check{G}_{\mathbf{F}}$ so that $gX=h^{-1}X\varphi(h)$, and conversely. Thus, there is a (necessarily unique) isomorphism ${L^+_N \check{G}_{\mathbf{F}}}\backslash L\check{G}^{\leq \lambda}_{\mathbf{F}}\simeq [L\check{G}^{\leq\lambda}_{\mathbf{F}}/_{\varphi} L^+_N \check{G}_{\mathbf{F}}]$, compatible with the natural maps from $L\check{G}^{\leq\lambda}_{\mathbf{F}}$. This fits into a diagram 
\begin{displaymath}
    \begin{tikzcd}
        & L_N^+{\check{G}}_{\mathbf{F}}\backslash L\check{G}^{\leq \lambda}_{\mathbf{F}}\simeq L\check{G}^{\leq\lambda}_{\mathbf{F}}/_{\varphi} L_N^+{\check{G}}_{\mathbf{F}} \ar[ld,"\pi",swap] \ar[rd,"\psi"] &\\
        Y_{\leq\lambda,\mathbf{F}} & & (Y^{\leq \lambda})_{\mathbf{F}}\\
        M_{\mu,{\mathbf{F}}} \ar[u,hook] \arrow[rr, leftrightarrow, dashed] & & (Y^{\mu,\nabla_{\infty}})_{\mathbf{F}}\ar[u,hook]
    \end{tikzcd}
\end{displaymath}
of stacks over $\mathbf{F}$, where now both arrows are torsors for the finite type group scheme $\check{\G}_N$.   
\begin{thm}[The mod $p$ local model]\label{thm: local model}
Assume $\mu=(\mu_{jk})_{j,k}$ is a dominant cocharacter such that
\begin{align*}
    \sum_{k, h_{jk}\geq 1}(h_{\mu_{jk}}-1)\leq p-1
\end{align*}
for all $j\in \mathbf{Z}/f\mathbf{Z}$ and the inequality is strict for some $j$.

Then under the above diagram, the closed substacks $(Y^{\mu,\nabla_{\infty}})_{\mathbf{F}}$ and $(M_{\mu})_{\mathbf{F}}$ correspond to each other, i.e., we have $\pi^{-1}((M_{\mu})_{\mathbf{F}})=\psi^{-1}((Y^{\mu,\nabla_{\infty}})_{\mathbf{F}})$ as substacks of ${L^+_{N}\check{G}_{\mathbf{F}}}\backslash L\check{G}^{\leq\lambda}_{\mathbf{F}}$.  
\end{thm}
\begin{proof}
    We have $\pi^{-1}((M_{\mu})_{\mathbf{F}})=L^+_N {\check{G}}_{\mathbf{F}}\backslash L\check{G}^{\mu,\nabla_0}_{\mathbf{F}}$ and $\psi^{-1}((Y^{\mu,\nabla_{\infty}})_{\mathbf{F}})=[L\check{G}^{\mu,\nabla_{\infty}}_{\mathbf{F}}/_{\varphi}L^+_N  {\check{G}}_{\mathbf{F}}]$, and both are $\mathbf{F}$-finite type closed algebraic substacks of $L^+_N  {\check{G}}_{\mathbf{F}}\backslash L\check{G}^{\leq\lambda}_{\mathbf{F}}\simeq L\check{G}^{\leq\lambda}_{\mathbf{F}}/_{\varphi}L^+_N  {\check{G}}_{\mathbf{F}}$. It suffices to show that they have the same $A$-points for any finite $\mathbf{F}$-algebras $A$. By Corollary \ref{cor: lifting artinian pts stack}, any such $A$-point of $\pi^{-1}((M_{\mu})_{\mathbf{F}})$ comes from a $\Lambda$-point of $(L^+_{N} \check{G})^{\wedge}_{p}\backslash (L\check{G}^{\mu,\nabla_0})^{\wedge}_{p}$ for some finite flat $\O$-algebra $\Lambda$, which in turn lifts to a $\Lambda$-point of $(L\check{G}^{\mu,\nabla_0})^{\wedge}_{p}$ (as any $\check{G}$-torsor over $\fkS_{\Lambda}$ is trivial by Lemma \ref{lem: trivial torsor}). Similarly, any such $A$-point of $[L\check{G}^{\mu,\nabla_{\infty}}_{\mathbf{F}}/_{\varphi}L^+_N {\check{G}}_{\mathbf{F}}]$ also comes from a $\Lambda$-point of $L\check{G}^{\mu,\nabla_{\infty}}$ for some $\Lambda$. The result therefore follows from Lemma \ref{lem: nabla 0 vs infty}. 
\end{proof}

\section{Equivariant localization and cycle identities}
\subsection{Equivariant localization}
\mysubsubsection{Equivariant homology}
In this subsection, we recall some notions from equivariant (co)homology, following \cite{BaoFeng1}. The key takeaways are equivariant Borel--Moore homology, equivariant formality, and the equivariant localization theorem; these will be the key ingredients in the proof of the cycle identity in Theorem \ref{thm: cycle identity model}.

Let $X$ be a separated scheme of finite type over an algebraically closed field $k$. Fix a prime $\ell\in k^\times$. The ($\ell$-adic) Borel--Moore homology of $X$ is defined as $H_i^{BM}(X)=H^{-i}(X,\pi^{!}\mathbf{Q}_{\ell}(-i/2))$ where $\pi: X\to \Sp(k)$ is the structure map. More generally, for a map $\pi: X\to S$, the relative Borel--Moore homology of $X/S$ is $H_i^{BM}(X/S):=H^{-i}(X,\pi^!\mathbf{Q}_{\ell,S}(-i/2))$. (Note that since $k=\bar{k}$, the Tate twists can be trivialized.) 

When $X$ is defined over a general field $k$, we define the (geometric) Borel--Moore homology of $X$ (and similarly for other notions, such as the equivariant version) to be that of the base change $X\times_{k}\bar{k}$ for some fixed algebraic closure $\bar{k}$ of $k$ and denote them by the same notation. 

For a proper map $f: X\to Y$ over $k$, there is a natural map $f_*: H_{*}^{BM}(X)\to H_*^{BM}(Y)$. For an ind-scheme $X=\varinjlim X_i$, we define
\begin{align*}
    H_*^{BM}(X)=\varinjlim_i H_i^{BM}(X_i)
\end{align*}
with transition maps induced (as in the previous sentence) by the closed immersions $X_i\hookrightarrow X_j$. 

Now assume that $X$ is equipped with an action of an algebraic group $H$. The $H$-equivariant cohomology of $X$, denoted $H^*_H(X)$,
is the $\ell$-adic cohomology of the quotient stack $[X/H]$. 

The $H$-equivariant Borel--Moore homology $H_{*}^{BM,H}$ of $X$ is defined as the relative Borel--Moore homology of the map $[X/H]\to [\Sp(k)/H]$ (\cite[\textsection 5.1]{BaoFeng1}). 

For each $d$, let $Z_d(X)$ be the abelian group of $d$-dimensional cycles in $X$ (i.e. the free abelian group on the set of integral closed subschemes of $X$ of dimension $d$). The Chow group $\mathrm{CH}_d(X)$ is the quotient of $Z_d(X)$ modulo rational equivalence. When $d=\dim(X)$, $Z_d(X)=\mathrm{CH}_d(X)$ via the natural map. When $Z\hookrightarrow X$ is a equidimensional closed subscheme of dimension $d$, we write $[Z]\in Z_d(X)$ for the cycle associated to $Z$.

\mysubsubsection{The cycle class map} There is a cycle class map 
\begin{align*}
    \mathrm{CH}_d(X)\to H_{2d}^{BM}(X). 
\end{align*}
This map is injective when $d=\dim(X)$. In particular, to establish an identity of top dimensional cycles in $X$, it suffices to do so after pushing them into $H^{BM}_{2d}(X)$. This is the starting point of our proof of Theorem \ref{thm: cycle identity model} via equivariant homology. 

For a closed subscheme $Z\hookrightarrow X$ equidimensional of dimension $d$ as above, we sometimes abusively write $[Z]$ to denote its image in $\mathrm{CH}_d(X)$ or $H_{2d}^{BM}(X)$ where there is no potential confusion.  

As before, the formation of equivariant Borel--Moore homology is also functorial with respect to proper maps between $H$-schemes, and one similarly defines $H_{*}^{BM,\check{T}}(X)$ for an ind-scheme $X=\varinjlim_i X_i$ with compatible $H$-actions on the $X_i$ by taking colimit. 

\mysubsubsection{Specialization maps} Suppose $S$ is the spectrum of a discrete valuation ring, with generic point $\eta$ and special point $s$. Let $\X\to S$ be a finite type map of schemes. There is a specialization map 
\begin{align*}
    \mathfrak{sp}: \mathrm{CH}_{m}(\X_{\eta})\to \mathrm{CH}_m(\X_{s})
\end{align*}
that can be defined by sending a cycle class $[W_{\eta}]$ (of some $W_{\eta}\subseteq \X_{\eta}$) to $[W_s]$, where $W\subseteq \X$ is the Zariski closure of $W_{\eta}$. The formation of $\mathfrak{sp}$ is functorial with respect to proper maps in $\X$.

Similarly, there is a specialization map for (geometric) Borel--Moore homology 
\begin{align*}
   \mathfrak{sp}: H_{*}^{BM}(\X_{\eta})\to H_*^{BM}(\X_s). 
\end{align*}
See \cite[\textsection 2.6.2]{BaoFeng1}. This is functorial in proper maps in $\X$, and also compatible with the specialization map on Chow groups via the cycle class map. In case $\X/S$ has an $H$-action by some algebraic group $H$, we also have a similar map for equivariant homology. 

\mysubsubsection{Equivariant formality} From now on, we assume that $H=\check{T}$ is a split torus. Pulling back along $[X/\check{T}]$ and taking cup product cohomology gives a natural module structure on equivariant Borel--Moore homology over equivariant cohomology $\mathbb{S}=H^*_{\check{T}}(pt)$:
\begin{align*}
    H^{2n}(B\check{T},\mathbf{Q}_{\ell}(n))\otimes H_{m}^{BM,\check{T}}(X)\to H_{m-2n}^{BM,\check{T}}(X).
\end{align*}
Each character $\chi: \check{T}\to\mathbf{G}_m$ gives rise to a line bundle $\L_{\chi}$ on $B\check{T}$ and taking the first Chern class gives an isomorphism $X^*(\check{T})\otimes_{\mathbf{Z}}\mathbf{Q}_{\ell}\simeq H^2(B\check{T},\mathbf{Q}_{\ell}(1))$, which in turn yields a graded isomorphism 
\begin{align*}
    \mathrm{Sym}(X^*(\check{T})\otimes_{\mathbf{Z}}\mathbf{Q}_{\ell})\simeq \oplus_{n\geq 0}H^{2n}(B\check{T},\mathbf{Q}_{\ell}(n))=H^*_{\check{T}}(pt)=\mathbb{S}.
\end{align*}
The pullback diagram 
\begin{displaymath}
    \begin{tikzcd}
        X\ar[d] \ar[r] & {[X/\check{T}]}\ar[d]\\
        *\ar[r] & {[*/\check{T}]}
    \end{tikzcd}
\end{displaymath}
induces an augmentation map $\mathbb{S}=H_{\check{T}}^*(pt)\to \mathbf{Q}_{\ell}$, and a map
\begin{align*}
    H_{*}^{BM,\check{T}}(X)\otimes_{\mathbb{S}}\mathbf{Q}_{\ell}\to H_*^{BM}(X).
\end{align*}
We say that $X$ is $\check{T}$-equivariantly formal if this map is an isomorphism. In this case, $H_{*}^{BM,\check{T}}(X)$ is a free $\mathbb{S}$-module. 

\begin{remark}
By topological invariance of \' etale cohomology, equivariant formality of $X$ depends only on $X_{\mathrm{red}}$.
\end{remark}

\begin{remark}[{\cite[Rmk 5.2.1]{BaoFeng1}}]
    If $X$ is $\check{T}$-equivariantly formal and equidimensional of dimension $d$, then the map 
    \begin{align*}
        H_{2d}^{BM,\check{T}}(X)\to H_{2d}^{BM}(X)
    \end{align*}
    is an isomorphism. In particular, the cycle $[X]$ of $X$ has a unique equivariant lift, which we denote by $[X]_{\check{T}}$. 
\end{remark}
We next recall a standard criterion for equivariant formality. Recall that an affine paving on $X$ is a filtration $X_0\subseteq X_1\subseteq\ldots\subseteq X_n=X$ by closed subschemes such that each $X_i\setminus X_{i-1}$ is an affine space. 
\begin{lem}
    If $X$ admits an affine paving, then $X$ is $\check{T}$-equivariantly formal. 
\end{lem}
\mysubsubsection{Equivariant localization}
Let $\check{T}$ be a split torus acting on $X$. Recall that $H_{*}^{BM,\check{T}}(X)$ is naturally a module over $\mathbb{S}:=H_{\check{T}}^*(pt)$. Let $\iota: X^{\check{T}}\hookrightarrow X$ be the inclusion of $\check{T}$-fixed points.

The following theorem roughly allows one to compute the equivariant homology of $X$ in terms of its $\check{T}$-fixed points. 
\begin{thm}[Equivariant Localization Theorem]\label{thm: equivariant localization}
The map $\iota_*: H_*^{BM,\check{T}}(X^{\check{T}})\to H_*^{BM,\check{T}}(X)$ of $\mathbb{S}$-modules becomes an isomorphism after applying $\otimes_{\mathbb{S}}\mathrm{Frac}(\mathbb{S})$. 
\end{thm}
We refer the reader \cite[\textsection 5.3]{BaoFeng1} and the references therein for a more precise statement of the above theorem. 

Note that the structure of $H^{BM,\check{T}}_*(X^{\check{T}})$ is simple. Namely, as $\check{T}$ acts trivially on $X^{\check{T}}$ there is a canonical identification $H_*^{BM,\check{T}}(X^{\check{T}})\simeq \mathbb{S}\otimes_{\mathbf{Q}_{\ell}}H_*^{BM}(X^{\check{T}})$. If $X^{\check{T}}$ is discrete, this is free over $\mathbb{S}$, with a free basis given by $[x]$ for $x\in X^{\check{T}}$. Here we view $[x]$ as an element of $H_*^{BM,\check{T}}(X^{\check{T}})$ via the map $H_{0}^{BM,\check{T}}(\{x\})\to H_0^{BM,\check{T}}(X^{\check{T}})$ induced by the inclusion $\{x\}\hookrightarrow X^{\check{T}}$. 

Thus, by Theorem \ref{thm: equivariant localization}, one has a map 
\begin{align*}
\mathrm{Loc}_{\check{T}}: H_{*}^{BM,\check{T}}(X)\to H_*^{BM,\check{T}}(X^{\check{T}})\otimes_{\mathbb{S}}\mathrm{Frac}(\mathbb{S})=\bigoplus_{x\in X^{\check{T}}}\mathrm{Frac}(\mathbb{S})[x].
\end{align*}
Assume in addition that $X$ is equivariantly formal and equidimensional of dimension $d$, so that we have the equivariant fundamental cycle $[X]_{\check{T}}\in H^{BM,\check{T}}_{2d}(X)$. It is then a natural question to ask what the coefficient of $[x]$ in the image of $[X]_{\check{T}}$ under the map $\mathrm{Loc}_{\check{T}}$ above is. In the next example we discuss this in a special case, which will be all that we will need for the proof of Theorem \ref{thm: cycle identity model}; we refer the reader to \cite[Lem. 5.4.1]{BaoFeng1} for a more general statement.
\begin{example}\label{example: flag varierty localization}
Let $\lambda\in X_*(\check{T})^+$ be a {regular} dominant cocharacter and let $X=\check{P}_{\lambda}\backslash\check{G}$ be the associated flag variety (recall $\check{P}_{\lambda}$ is the parabolic generated by the root groups for roots $\alpha$ with $\langle\lambda,\alpha\rangle\geq 0$). Let $\check{T}$ act on $X$ by right multiplication. Then the fixed point locus $X^{\check{T}}$ is identified with the finite discrete scheme $W$, where $w\in W$ corresponds to the point $\check{P}_{\lambda}\dot{w}$ of $X$ for any lift $\dot(w)\in N(\check{T})$ of $w$. Clearly if we embed $X$ into the affine Grassmannian (with loop variable $u$ as usual (by $g\mapsto L^+\check{G}u^{\lambda}g$), then these fixed points become $u^{w(\lambda)}$ for $w\in W$. 

In this case, the equivariant class $[X]_{\check{T}}$ satisfies 
\begin{align*}
    \mathrm{Loc}_{\check{T}}([X]_{\check{T}})=\sum_{w \in W}\tfrac{sgn(w)}{\beta}[u^{w(\lambda)}].
\end{align*}
Here $\beta\in \mathbb{S}$ is a nonzero element independent of $\lambda$, and $sgn(w):=(-1)^{\ell(w)}$.
\end{example}
\subsection{Cycle identities in the affine Grassmannian}
In this section, we will often work with a fixed $j\in\mathbf{Z}/f\mathbf{Z}$. In other words, we may assume $f=1$ and write $\mu_{k}$ for $\mu_{jk}$, etc., to simplify notation; the cycle identity for general $f$ follows from this case by taking product as the relevant spaces have an obvious product structure.

\begin{thm}[{\cite[Thm. 12.1]{bartlettCompositio}}]\label{thm: cycle identity model}
    Fix $j$. Let $\mu=(\mu_k)_{1\leq k\leq e}$ be a tuple of $e$ regular dominant cocharacters in $X_*(\check{T})^+$. Assume 
\begin{align*}
    \sum_{1\leq k\leq e}\langle \alpha,\mu_k\rangle\leq p+e-1\quad
\end{align*}
for all roots $\alpha$ of $\check{G}$.

Then 
     \begin{align}\label{eqn: cycle identity model}
        [M_{(\mu_1,\ldots,\mu_e),\mathbf{F}}]=\sum_{\lambda\in X_*(\check{T})^+}m_{\lambda}[M_{(\lambda+\rho,\rho,\ldots,\rho),\mathbf{F}}]\quad\text{as $e|\Phi^+|$-dimensional cycles in $\mathrm{Gr}_{\check{G},\mathbf{F}}$.}
    \end{align}
Here for each $\lambda$ dominant, $m_{\lambda}\in\mathbf{Z}$ denotes the multiplicity of the (dual) Weyl module $W(\lambda)$ of highest weight $\lambda\in X^*(T)^+\simeq X_{*}(\check{T})^+$ in $W(\mu_1-\rho)\otimes_{k}\ldots \otimes_{k}W(\mu_e-\rho)$ in the Grothendieck group of algebraic representations of $G_k$\footnote{As $G$ and the $W(\lambda)$ are in fact defined over $\O_K$, one can also alternatively define the multiplicity $m_{\lambda}$ using the algebraic representations of $G_{K}$ over $K$. This shows that the $m_{\lambda}$ are in fact $\geq 0$ as $W(\lambda)$ is irreducible over $K$. Alternatively, this follows from the (non-trivial) fact that each tensor product $W(\mu_1-\rho)\otimes_{k}\ldots \otimes_{k}W(\mu_e-\rho)$ admits a filtration with graded pieces $W(\lambda)$ (a ``good filtration'').}.
\end{thm}
As in \cite{bartlettCompositio}, we access the cycles $[M_{\mu,\mathbf{F}}]$ by viewing them inside the ambient space $S(\lambda)_{\mathbf{F}}^{\nabla_0}:=S(\lambda)_{\mathbf{F}}\cap \mathrm{Gr}_{\check{G},\mathbf{F}}^{\nabla_0}$ where $\lambda:=\mu_1+\ldots+\mu_e$. Namely, \textit{loc. cit.} proceeds by describing the (top dimensional) irreducible components of $S(\lambda)_{\mathbf{F}}^{\nabla_0}$ and then access the cycles $[M_{\mu,\mathbf{F}}]$ through these components. Here we will establish the cycle identity \eqref{eqn: cycle identity model} of the $M_{\mu,\mathbf{F}}$ directly by applying the equivariant localization theorem for $S(\lambda)_{\mathbf{F}}^{\nabla_0}$ (with its natural $\check{T}$-action), without passing to its irreducible components.  

As a first step, we need to consider the cycles $[M_{\mu,\mathbf{F}}]$ as suitable equivariant homology classes of $S(\lambda)_{\mathbf{F}}^{\nabla_0}$. To ensure that this process (of viewing cycles as equivariant homology classes) retains enough information about the original cycles, one needs a sufficient control on the space $S(\lambda)_{\mathbf{F}}^{\nabla_0}$. 
\begin{prop}\label{prop: stratification nabla0}
    Let $\lambda$ be a dominant cocharacter such that 
   \begin{align*}
    \langle \alpha,\lambda\rangle\leq p+e-1
\end{align*}
for all roots $\alpha$ of $\check{G}$. Then $S(\lambda)_{\mathbf{F}}^{\nabla_0}$ admits an affine paving. In particular, $S(\lambda)_{\mathbf{F}}^{\nabla_0}$ is equivariantly formal and the $\mathbb{S}$-module $H_{*}^{BM,\check{T}}(S(\lambda)_{\mathbf{F}}^{\nabla_0})$ is torsion free. Moreover, $\dim(S(\lambda)_{\mathbf{F}}^{\nabla_0})=\max_{\mu\leq\lambda,\;\text{$\mu$ dominant}}\sum_{\alpha\in \Phi^+}\min(e,\langle \mu,\alpha\rangle)$\footnote{This dimension was also proved in \cite{bartlettCompositio}.}. 
\end{prop}
We note that under the same bound on $\lambda$, \cite{bartlettCompositio} shows that each term $S^{\circ}(\mu)$ in the Bruhat decomposition $S(\lambda)^{\nabla_0}=\coprod_{\mu\in X_*(\check{T})^+, \mu\leq\lambda}S^{\circ}(\mu)^{\nabla_0}$ has a dense open affine subspace (of certain explicit dimension). Unfortunately, this is not enough to guarantee equivariant formality of $S(\lambda)_{\mathbf{F}}^{\nabla_0}$. 

For this reason, we will need to use the finer stratification of $S(\lambda)_{\mathbf{F}}$ into Iwahori orbits in the affine Grassmannian (the Bruhat stratification above being given by the $L^+{\check{G}}$-orbits). The point here is that each $S(\lambda)_{\mathbf{F}}$ is a projective variety, and passing to the Iwahori orbits will decompose it further into affine spaces, ultimately giving the desired affine paving. The toy model here is the usual decomposition $\mathbf{P}^1=\mathbf{A}^1\coprod \{*\}$.  

To this end, let us recall some facts about Iwahori orbits in the affine Grassmannian. Let $\bar{I}$ be the opposite Iwahori, i.e. the inverse image of the Borel opposite to $\check{B}$ under the reduction map $L^+\check{G}\to \check{G}$. For each $\lambda$ dominant, the open Schubert variety for $\lambda$ decomposes into $\bar{I}$-orbits
\begin{align*}
S^{\circ}(\lambda)_{\mathbf{F}}:=L^+\check{G}_{\mathbf{F}}\backslash L^+\check{G}_{\mathbf{F}}u^{\lambda}L^+\check{G}_{\mathbf{F}}=\coprod_{\mu\in W\lambda}L^+\check{G}\backslash L^+\check{G}u^{\mu}\bar{I}
\end{align*}
indexed by (not necessarily dominant) weights in the Weyl orbit of $\lambda$. Each $S_{\mu}:=L^+\check{G}\backslash L^+\check{G}u^{\mu}\bar{I}$ is an affine space of dimension $\sum_{\alpha\in \Phi^+}|\langle \alpha,\mu\rangle|-\#\{\alpha\in \Phi^+\;|\;\langle \mu,\alpha\rangle<0\}$ (this can be deduced from the explicit coordinates of $S_{\mu}$ in the proof below). 

For $\mu=\lambda$ dominant, $S_{\lambda}\subseteq S^{\circ}(\lambda)$ is an open dense subspace (by the preceding dimension formula). Moreover, the decomposition 
\begin{align*}
    \mathrm{Gr}_{\check{G},\mathbf{F}}=\coprod_{\mu\in X_*(\check{T})}S_{\mu}
\end{align*}
is a stratification in that the closure $\overline{S}_{\mu}$ of $S_{\mu}$ is 
\begin{align*}
    \overline{S}_{\mu}=\coprod_{\substack{\gamma\in X_*(\check{T})\\w^*_{-\gamma}\leq w^*_{-\mu}}}S_{\gamma}.
\end{align*}
Here $w^*_{-\gamma}$ is the unique element of maximal length in the coset $(-\gamma)W$ inside the extended affine Weyl group $W_{\mathrm{ext}}:=X_*(\check{T})\rtimes W$ and $\leq$ is the partial order on $W_{\mathrm{ext}}$ defined as usual using the Bruhat order on the affine Weyl group (using reflections across the walls of the dominant base alcove as Coxeter generators) and the stabilizer of the base alcove. See \cite[p. 390]{AcharBookperverse}\footnote{This reference views affine Grassmannians as left cosets, so one needs to take the inverse when applying the results there (hence the above minus sign in $(-\gamma)W$).} or also \cite[Lem. 2.22]{BessonIwahoriOrbit}.

\begin{proof}[Proof of Proposition \ref{prop: stratification nabla0}]
By the above discussion, $S(\lambda)_{\mathbf{F}}=\overline{S}_{\lambda}$ has a finite stratification into certain $S_{\mu}$. By Lemma \ref{lem: stratification affine paving} below, it suffices to show that for all $S_{\mu}$ occurring in $S(\lambda)$, $(S_{\mu})^{\nabla_0}$ is an affine space. We note firstly that when $S_{\mu}\subseteq S(\lambda)$, we have $\mu\leq\lambda$ and so $\mu$ also inherits the same bound from $\lambda$, i.e. $\langle \alpha,\mu\rangle\leq p+e-1$ for all roots $\alpha$. Indeed, as $u^{\mu}\in S_{\mu}\subseteq S(\lambda)$, we also have $u^{w(\mu)}=wu^{\mu}w^{-1}\in S(\lambda)$, where $w(\mu)$ is the unique dominant element in the Weyl orbit of $\mu$. As the $\check{T}$-fixed points in $S(\lambda)$ are precisely the $u^{W\gamma}$ for dominant $\gamma\leq \lambda$, it follows that $\mu\leq w(\mu)\leq \lambda$.

To describe $(S_{\mu})^{\nabla_0}$, we will need the following explicit coordinates on $S_{\mu}$. As
\begin{align}\label{eq: iwahori orbit quotient}
   \bar{I}\cap \mathrm{Ad}(u^{-\mu})(L^+\check{G})\backslash \bar{I} \simeq  L^+\check{G}\backslash L^+\check{G}u^{\mu}\bar{I}\quad\text{via}\quad g\mapsto u^{\mu}g,
\end{align}
it suffices to determine the affine root groups that contribute to the LHS. 
The affine root groups contained in $\bar{I}$ are $U_{\alpha,i}$ where $i\geq 1$ if $\alpha\in \Phi^+$ and $i\geq 0$ if $\alpha\in \Phi^{-}$. Also, $\mathrm{Ad}(u^{\mu})(U_{\alpha,i})=U_{\alpha,i+\langle \mu,\alpha\rangle}$ is contained in $L^+\check{G}$ if and only if $i\geq -\langle \mu,\alpha\rangle$. Thus, $U_{\alpha,i}$ contributes to the LHS of \eqref{eq: iwahori orbit quotient} if and only if $\delta_{\alpha>0}\leq i<-\langle \mu,\alpha\rangle$ (where $\delta_{\alpha>0}:=1$ if $\alpha\in \Phi^+$ and $0$ if $\alpha\in \Phi^{-}$). 

It follows that if $\tilde{N}_{\mu}$ denotes the image of the morphism 
\begin{align*}
    \prod_{\alpha\in \Phi_{\mu}}\prod_{\delta_{\alpha>0}\leq i<\langle -\mu,\alpha\rangle}U_{\alpha,i}\to \bar{I},
\end{align*}
then $\tilde{N}_{\mu}$ is a unipotent affine subgroup of $\bar{I}$ such that the natural map $u^{\mu}\tilde{N}_{\mu}\xrightarrow{\simeq} S_{\mu}$ is an isomorphism. Here $\Phi_{\mu}$ denotes the set of roots $\alpha$ with $\langle \mu,\alpha\rangle<-\delta_{\alpha>0}$. 

The set $\Phi_{\mu}$ has the following basic properties:
\begin{itemize}
    \item $\alpha+\beta\ne 0$ for all $\alpha,\beta\in \Phi_{\mu}$;
    \item given elements $\alpha_i\in \Phi_{\mu}$, their sum $\alpha_1+\ldots+\alpha_r$ is also in $\Phi_{\mu}$ as long as it is a root (noting that if $\alpha_i\in \Phi$ such that $\alpha_1+\ldots+\alpha_r\in \Phi^+$, then $\alpha_i\in \Phi^+$ for some $i$). 
\end{itemize}
Let $g=\prod_{\alpha\in \Phi_{\mu}} x_{\alpha}(f_{\alpha})$ be in $\tilde{N}_{\mu}$. Then the $\nabla_0$ condition on $\dlog(u^{\mu}g)$ amounts to $\mathrm{Ad}(u^{\mu})(\dlog(g))\in \tfrac{1}{u^e}\lie\;L^+\check{G}$. By the above properties of $\Phi_{\mu}$, we see by the same argument as in the proof of Lemma \ref{lem: nabla_0 cut flag variety} (cf. Footnote \ref{footnote dlog expansion}) that $\dlog(g)$ has the form 
\begin{align*}
    \sum_{\alpha\in \Phi_{\mu}}dx_{\alpha}(\tfrac{df_{\alpha}}{du}+C_{\alpha}),
\end{align*}
where each $C_{\alpha}$ is a universal polynomial in the coefficients $f_{\beta,j}$ of the $f_{\beta}$ where $\beta\in \Phi_{\mu},\alpha<_{\mu}\beta$. Here $\leq_{\mu}$ denotes the relation on $\Phi$ defined by $\beta\leq_{\mu}\gamma$ if $\beta-\gamma$ is of the form $\sum_{\langle \mu,\alpha\rangle<0}\mathbf{Z}_{\geq 0}\alpha$; this is clearly a partial order by the defining property of $\Phi_{\mu}$.

Thus, the condition on $g$ is that the polynomial $\tfrac{df_{\alpha}}{du}+C_{\alpha}$ is divisible by $u^{\langle -\mu,\alpha\rangle-e}$ for all $\alpha\in \Phi_{\mu}$. Of course this is automatic if $\langle -\mu,\alpha\rangle\leq e$. Otherwise let $d:={\langle -\mu,\alpha\rangle-e}\geq 1$. Write $f_{\alpha}=\sum_{\delta_{\alpha>0}\leq i<\langle -\mu,\alpha\rangle}f_{\alpha,i}u^i$. Then there is no condition on the $f_{\alpha,i}$ for all $d+1\leq i<\langle -\mu,\alpha\rangle$. Moreover, by our assumption that $\langle -\mu,\alpha\rangle\leq p+e-1$, $i\in\mathbf{F}$ is invertible for all $1\leq i\leq d$. Thus the desired condition uniquely solves the $f_{\alpha,i}$ for $1\leq i\leq d$ as certain universal polynomials in the coefficients $f_{\beta,j}$ of the $f_{\beta}$ for $\beta\in \Phi_{\mu}$ and $\alpha<_{\mu}\beta$. Thus, in all cases we see that the subspace $(S_{\mu})^{\nabla_0}$ cut out by the condition $\nabla_0$ is an affine space of dimension $\sum_{\alpha\in \Phi_{\mu}}(\min(e,\langle-\mu,\alpha\rangle)-\delta_{\alpha>0}).$ This also implies easily that $S(\lambda)^{\nabla_0}$ (being the union of the closures of the $S^{\circ}(\mu)^{\nabla_0}$ for dominant $\mu\leq\lambda$) is of dimension $\max_{\mu\leq\lambda,\;\text{$\mu$ dominant}}\sum_{\alpha\in \Phi^+}\min(e,\langle \mu,\alpha\rangle)$, and hence finishes the proof. 
\end{proof}
\begin{lem}\label{lem: stratification affine paving}
Let $X$ be a scheme. Assume $X$ has a finite stratification $X=\coprod_{i\in I} X_i$ into locally closed subschemes. Let $Z\hookrightarrow X$ be a subscheme. If each $X_i\cap Z$ is an affine space, then $Z$ has an affine paving\footnote{It is not true however that intersecting a stratification with a closed subspace $Z$ always yields a stratification on $Z$.}.
\end{lem}
\begin{proof}
    Recall that by definition of a stratification, the indexed set $I$ is equipped with a partial order $\leq$ so that for each $i$, 
    \begin{align}\label{eqn: stratification lemma}
        \overline{X}_i=\coprod_{j\leq i}X_j.
    \end{align}
    Choose a total order $\leq^*$ on $I$ so that
    \begin{align}\label{eqn: linear extension}
    i\leq j\Rightarrow i\leq^*j.    
    \end{align}
    Number $I$ as $I=\{i_1<^* i_2<^*\ldots <^*i_n\}$. For each $k\in\{1,\ldots,n\}$, let $X'_k:=\coprod_{j\leq^* i_k}X_{j}$. Then $\overline{X}'_k=X'_k$ by \eqref{eqn: stratification lemma} and \eqref{eqn: linear extension}, i.e. each $X'_k$ is closed. Also, each $X'_k\cap Z\setminus X'_{k-1}\cap Z=X_{i_k}\cap Z$ is an affine space by assumption. Thus, $Z\cap X'_1\subseteq \ldots \subseteq Z\cap X'_n=Z$ is an affine paving on $Z$, as wanted. 
\end{proof}
We are now ready to prove Theorem \ref{thm: cycle identity model}.
\begin{proof}[Proof of Theorem \ref{thm: cycle identity model}]
Note that if $W(\lambda)$ appears in $W(\mu_1-\rho)\otimes_{k}\ldots\otimes_{k}W(\mu_e-\rho)$, then $\lambda \leq \mu_1+\ldots+\mu_e-e\rho$. Thus, by Lemmas \ref{lem: Pappas Zhu weaker} and \ref{lem: model contained in nabla 0}, the cycles $[M_{\mu,\mathbf{F}}]$ and $[M_{(\lambda+\rho,\rho,\ldots,\rho),\mathbf{F}}]$ can be considered as $e|\Phi^+|$-dimensional cycles in $X:=(S(\mu_1+\ldots+\mu_e)_{\mathbf{F}}^{\nabla_0})_{\mathrm{red}}$. By Proposition \ref{prop: stratification nabla0} and our assumption on the $\mu_i$, $X$ is equivariantly formal and of dimension $d:=e|\Phi^+|$ (but possibly not equidimensional).

Consider the diagram below
\begin{equation}\label{big diagram cycles}
\begin{tikzcd}
Z_d(M_{\mu,E})\ar[urrd,bend left=15,"{[M_{\mu,E}]\mapsto [M_{\mu,E}]_{\check{T}}}"]\ar[d,"\mathfrak{sp}_{p\to 0}"] \ar[r] & H^{BM}_{2d}(M_{\mu,E})\ar[d] & H_{2d}^{BM,\check{T}}(M_{\mu,E})\ar[d] \ar[l,"\simeq",swap,red] \ar[r] & H_{2d}^{BM,\check{T}}(\mathrm{Gr}_{E})\ar[d]\ar[r] & H_{*}^{BM,\check{T}}(\mathrm{Gr}_{E})\otimes_{\mathbb{S}}\mathrm{Frac}(\mathbb{S})\ar[d,"\mathfrak{sp}_{p\to 0}"]\\
Z_d(M_{\mu,\mathbf{F}})\ar[d,hook]\ar[r] & H^{BM}_{2d}(M_{\mu,\mathbf{F}})\ar[d] & H_{2d}^{BM,\check{T}}(M_{\mu,\mathbf{F}})\ar[d] \ar[l,swap] \ar[r] & H_{2d}^{BM,\check{T}}(\mathrm{Gr}_{\mathbf{F}})\ar[r] & H_{*}^{BM,\check{T}}(\mathrm{Gr}_{\mathbf{F}})\otimes_{\mathbb{S}}\mathrm{Frac}(\mathbb{S})\\
Z_d(X)\ar[r,hook,red]& H^{BM}_{2d}(X) & H_{2d}^{BM,\check{T}}(X) \ar[l] \ar[ur]\ar[r,hook,red] & H_{*}^{BM,\check{T}}(X)\otimes_{\mathbb{S}}\mathrm{Frac}(\mathbb{S})\ar[ur,hook,red];
\end{tikzcd} 
\end{equation}
it is commutative by naturality of the various constructions. Here we let $d:=e|\Phi^+|$ be the common dimension of the spaces $M_{\mu,E}, M_{\tilde{\lambda},E}$ and their special fibers $M_{\mu,\mathbf{F}}, M_{\tilde{\lambda},\mathbf{F}}$. 

Recall that $M_{\mu,E}$ is a product of $e$ flag varieties, so is equivariantly formal by Lemma \ref{lem: stratification affine paving} (using the standard stratification). Thus, one obtains a canonical equivariant lift $[M_{\mu,E}]_{T}\in H_{2d}^{BM,\check{T}}(M_{\mu,E})$ of the fundamental cycle $[M_{\mu,E}]$. By Example \ref{example: flag varierty localization}, its image in
\begin{align*}
    H_{2d}^{BM,\check{T}}((\mathrm{Gr}_{\check{G},E})^{\check{T}})\otimes_{\mathbb{S}}\mathrm{Frac}(\mathbb{S})=\bigoplus_{(\lambda_i)\in (X_{*}(\check{T}))^e}\mathrm{Frac}(\mathbb{S})[((u-\pi_1)^{\lambda_1},\ldots,(u-\pi_e)^{\lambda_e})]
\end{align*}
is given by 
\begin{align*}
 [M_{\mu,E}]_{\check{T}}=   \sum_{(w_k)\in W^e}\tfrac{sgn(w_1\ldots w_e)}{\beta^e}[((u-\pi_1)^{w_1(\mu_1)},\ldots,(u-\pi_e)^{w_e(\mu_e)})].
\end{align*}
Thus, we can compute
\begin{align*}
    \mathfrak{sp}_{p\to 0}([M_{\mu,E}]_{\check{T}})=\sum_{(w_k)\in W^e}\tfrac{sgn(w_1\ldots w_e)}{\beta^e}[u^{w_1(\mu_1)+\ldots+w_e(\mu_e)}]\quad \text{in $H_{*}^{BM,\check{T}}(\mathrm{Gr}_{\mathbf{F}})\otimes_{\mathbb{S}}\mathrm{Frac}(\mathbb{S})$},
\end{align*}
and similarly for each $\widetilde{\lambda}$. Indeed, the $E$-point $((u-\pi_1)^{w_1(\mu_1)},\ldots,(u-\pi_e)^{w_e(\mu_e)})$ of $\mathrm{Gr}_{\check{G}}\otimes_{\O}E\simeq \prod_k \mathrm{Gr}_{\check{G}_E,k}$ extends to the $\O$-point $(u-\pi_1)^{w_1(\mu_1)}\ldots(u-\pi_e)^{w_e(\mu_e)}$, which in turn induces the $\mathbf{F}$-point $u^{w_1(\mu_1)+\ldots+w_e(\mu_e)}$ of $\mathrm{Gr}_{\mathbf{F}}$.

We denote by $[M_{\mu,\mathbf{F}}]_{\check{T}}$ the image of $ \mathfrak{sp}_{p\to 0}([M_{\mu,E}]_{\check{T}})\in H_{2d}^{BM,\check{T}}(M_{\mu,\mathbf{F}})$ in $H_{2d}^{BM,\check{T}}(X)$. By commutativity of \eqref{big diagram cycles}, $[M_{\mu,\mathbf{F}}]_{\check{T}}\mapsto [M_{\mu,\mathbf{F}}]\in H_{2d}^{BM}(X)$ under the map $H_{2d}^{BM,\check{T}}(X)\to H_{2d}^{BM}(X)$. (As $X$ is equivariantly formal of dimension $d$, this map is even an isomorphism, and so $[M_{\mu,\mathbf{F}}]_{\check{T}}$ is the unique equivariant lift of $[M_{\mu,\mathbf{F}}]$ but we won't need to know this.)  

We claim that 
\begin{align}\label{eqn: cycle identity from weyl}
[M_{\mu,\mathbf{F}}]_{\check{T}}=\sum_{\lambda}m_{\lambda}[M_{(\lambda+\rho,\ldots,\rho),\mathbf{F}}]_{\check{T}}\quad\text{in $H^{BM,\check{T}}_{2d}(\mathrm{Gr}_{\mathbf{F}})\otimes_{\mathbb{S}}\mathrm{Frac}(\mathbb{S})$.}
\end{align}
By our preceding discussion, this reduces to the equality 
\begin{align}\label{eqn: identity from weyl}
\sum_{(w_k)\in W^e}sgn(w_1\ldots w_e)[u^{w_1(\mu_1)+\ldots+w_e(\mu_e)}]=\sum_{\lambda}m_{\lambda}\sum_{(w_k)\in W^e}sgn(w_1\ldots w_e)[u^{w_1(\lambda+\rho)+w_2(\rho)+\ldots +w_e(\rho)}]
\end{align}
in 
\begin{align*}
H_{*}^{BM,\check{T}}(\mathrm{Gr}_{\mathbf{F}})\otimes_{\mathbb{S}}\mathrm{Frac}(\mathbb{S})=    \bigoplus_{\mu\in X_{*}(\check{T})}\mathrm{Frac}(\mathbb{S})[u^{\mu}]
\end{align*}
This follows from the Weyl character formula, as we now explain. Let $K_0(\mathrm{Rep}_kG)$ be the Grothendieck ring of $\mathrm{Rep}_kG$ the category of algebraic representations of $G_k$ (with multiplication given by the tensor product). This is a free abelian group on the Weyl modules $[W(\lambda)]$ for $\lambda\in X^*(T)^+$. Recall also that $K_0(\mathrm{Rep}_kG)\simeq \mathbf{Z}[X^*(T)]^{W}$ by sending a representation $V$ to its character $\mathrm{ch}(V):=\sum_{\lambda\in X^*(T)}\dim(V_{\lambda})e^{\lambda}$ (here $e^{\lambda}$ is the basic element corresponding to $\lambda \in X^*(T)$, and $V_{\lambda}$ is the $\lambda$-weight space of $V$). The Weyl character formula states that 
\begin{align*}
    ch(W(\lambda))=\dfrac{\sum_{w\in W}sgn(w)e^{w(\lambda+\rho)}}{\sum_{w\in W}sgn(w)e^{w(\rho)}}\quad \text{in $\mathbf{Z}[X^*(T)]$}.
\end{align*}
By definition of the $m_{\lambda}$, we have 
\begin{align}
    [W(\mu_1-\rho)\otimes_{k}\ldots\otimes_k W(\mu_e-\rho)]=\sum_{\lambda}m_{\lambda}[W(\lambda)]\quad\text{in $K_0(\mathrm{Rep}_kG)$}.
\end{align}
Taking characters gives 
\begin{align*}
(\sum_{w_1\in W}sgn(w_1)e^{w_1(\mu_1)})\ldots (\sum_{w_e\in W}sgn(w_e)e^{w_e(\mu_e)})=\sum_{\lambda\in X^*(T)^+}m_{\lambda}(\sum_{w}sgn(w)e^{w(\lambda+\rho})\left(\sum_w sgn(w)e^{w(\rho)}\right)^{e-1}\;\text{in $\mathbf{Z}[X^*(T)]$}. 
\end{align*}
It is easy to check that this is equivalent to the desired equality \eqref{eqn: identity from weyl} (by comparing coefficients of the natural bases $X_*(\check{T})\simeq X^*(T)$).  

It is clear that the map $H_{*}^{BM,\check{T}}(X^{\check{T}})\to H_{*}^{BM,\check{T}}(\mathrm{Gr}_{\mathbf{F}}^{\check{T}})$ is a split injection as it identifies with the map $\oplus_{X^{\check{T}}} \mathbb{S}\hookrightarrow \oplus_{(\mathrm{Gr}_{\mathbb{F}})^{\check{T}}}\mathbb{S}$ induced by $X^{\check{T}}\subseteq (\mathrm{Gr}_{\mathbf{F}})^{\check{T}}$). Thus by the equivariant localization theorem, the map $H_{*}^{BM,\check{T}}(X)\otimes_{\mathbb{S}}\mathrm{Frac}(\mathbb{S})\hookrightarrow H_{*}^{BM,\check{T}}(\mathrm{Gr}_{\mathbf{F}})\otimes_{\mathbb{S}}\mathrm{Frac}(\mathbb{S})$ is also injective. Furthermore, as $X$ is equivariantly formal, the map $H_{*}^{BM,\check{T}}(X)\hookrightarrow H_{*}^{BM,\check{T}}(X)\otimes_{\mathbb{S}}\mathrm{Frac}(\mathbb{S})$ is also injective. Thus, we already have 
\begin{align*}
    [M_{\mu,\mathbf{F}}]_{\check{T}}=\sum_{\lambda}m_{\lambda}[M_{(\lambda+\rho,\ldots,\rho),\mathbf{F}}]_{\check{T}}\quad\text{in $H^{BM,\check{T}}_{2d}(X)$.}
\end{align*}
Forgetting the $\check{T}$-equivariance then gives 
    \begin{align*}
    [M_{\mu,\mathbf{F}}]=\sum_{\lambda}m_{\lambda}[M_{(\lambda+\rho,\ldots,\rho),\mathbf{F}}]\quad\text{in $H^{BM}_{2d}(X)$.}
\end{align*}
Finally, as $\dim(X)=d$, the cycle class map $Z_d(X)\hookrightarrow H_{2d}^{BM}(X)$ is injective. This implies the desired cycle identity in $Z_d(X)$, as wanted.
\end{proof}
\begin{remark}[Optimality]\label{rem: optimal bound}
In this remark, we show that the bound $p+e-1$ from Theorem \ref{thm: cycle identity model} is optimal when $\check{G}=\mathrm{GL}_2$. This answers a question from \cite{bartlettCompositio}. It also seems plausible that the computations below can be extended to some extent, but we have not tried to do this. 

Let $\check{G}=\mathrm{GL}_2, \rho=(1,0),\Phi^+=\Delta=\{\alpha\}$. Let $e=2, p>2, E(u)=u^2-p=(u-\pi)(u+\pi)$. Let $\mu_1=(p,0),\mu_2=(2,0)$ so that $\langle \mu_1+\mu_2,\alpha\rangle =p+2>p+e-1$. Using the Weyl character formula, one checks easily that 
\begin{align*}
    [W(p-1,0)\otimes_k W(1,0)]=[W(p,0)]+[W(p-1,1)].
\end{align*}
Thus, the cycle identity \eqref{eqn: cycle identity model} in this case would amount to
\begin{align}\label{eqn: hypothetical identity cycle optimal}
   [M_{((p,0),(2,0)),\mathbf{F}}]=
   [M_{((p+1,0),(1,0)),\mathbf{F}}]+
   [M_{((p,1),(1,0)),\mathbf{F}}]. 
\end{align}
We will show that this is not the case. As before, one can view both sides of \eqref{eqn: hypothetical identity cycle optimal} as $2$-dimensional cycles inside the ambient space $S(p+2,0)_{\mathbf{F}}$. We will find an open $V\subseteq S^{\circ}(p+2,0)_{\mathbf{F}}$ so that $M_{((p,0),(2,0)),\mathbf{F}}\cap V\ne M_{((p+1,0),(1,0)),\mathbf{F}}\cap V$ (as closed subsets of $V$). This will contradict \eqref{eqn: hypothetical identity cycle optimal} as $M_{((p,1),(1,0)),\mathbf{F}} \cap V=\emptyset$ (since $M_{((p,1),(1,0)),\mathbf{F}} \subseteq S(p+1,1)_{\mathbf{F}}$).

Writing $\lambda=\mu_1+\mu_2=(p+2,0)$, one can simply take $V$ to be the standard open $U_{\lambda}:=u^{\lambda}N_{\lambda}$ of $S^{\circ}(\lambda)_{\mathbf{F}}$ where $N_{\lambda}=x_{-\alpha}(R[u]_{<p+2})\subseteq L^+\check{G}_{\mathbf{F}}$ (as already used in the proof of \cite[Prop. 7.1]{bartlettCompositio} and also Lemma \ref{lem: nabla_0 cut flag variety} above). The key point is to compute the intersection $M_{((p,0),(2,0)),\mathbf{F}}\cap V$. For this we need to deform the open $V$ to a space over $\O$. This can be done by essentially adapting the definition of $V$ over $\O$.

More precisely, let $a,b\in\mathbf{Z}_{>0}$. This gives an $\O$-point $E_{a,b}:=\mathrm{diag}((u-\pi)^a(u+\pi)^b,1)$ of $\mathrm{Gr}_{\check{G},\O}$. Write also $E_{a,b}$ for the polynomial $(u-\pi)^a(u+\pi)^b$. Consider the subspace $V_{a,b}:=E_{a,b}\prod_{0\leq i<a+b}U_{-\alpha,i}$ of $\mathrm{Gr}_{\check{G},\O}$. Concretely,
\begin{displaymath}
    V_{a,b}=\left\{\begin{pmatrix}
    E_{a,b} & 0\\
    h(u) & 1
    \end{pmatrix}\bigg| h\in R[u]_{< a+b} \right\}\simeq \mathbf{A}_{\O}^{a+b}.
\end{displaymath}
This is a fiberwise dense \textit{open}\footnote{More precisely, by checking over $E$, the monomorphism $V_{a,b}\hookrightarrow \mathrm{Gr}_{\check{G},\O}$ factors through the closed subscheme $S((a,0),(b,0))$. The map $V_{(a,b)}\hookrightarrow S((a,0),(b,0))$ of finite type $\O$-schemes is an open immersion (hence flat) on every fiber, so is itself flat by the fiberwise criterion for flatness \cite[\href{https://stacks.math.columbia.edu/tag/039E}{Tag 039E}]{stacks-project}. It is then open by \cite[\href{https://stacks.math.columbia.edu/tag/01UA}{Tag 01UA}]{stacks-project}, and hence an open immersion by \cite[\href{https://stacks.math.columbia.edu/tag/06NC}{Tag 06NC}]{stacks-project}.} subspace of the closed Schubert variety $S((a,0),(b,0))_{\O}$. Over $E$, the $V_{a,b}$ are disjoint as $a,b$ vary; indeed, we have $(V_{a,b})_E=V_{(a,0),E}\times V_{(b,0),E}$. On the other hand, the special fiber $(V_{a,b})_{\mathbf{F}}$ collapses to $V_{(a+b,0),\mathbf{F}}$, so depends only on $a+b$.   

Since $V_{a,b}\hookrightarrow S((a,0),(b,0))$ is open, $M_{((a,0),(b,0))}\cap V_{a,b}$ is the flat closure of $M_{((a,0),(b,0)),E}\cap (V_{a,b})_E\hookrightarrow (V_{a,b})_E$ in $V_{a,b}$. Recall $M_{((a,0),(b,0)),E}\simeq \check{B}\backslash \check{G}\times \check{B}\backslash \check{G}\hookrightarrow \mathrm{Gr}_{E,u-\pi}\times \mathrm{Gr}_{E,u+\pi}$ by $(g,g')\mapsto ((u-\pi)^{(a,0)}g,(u+\pi)^{(b,0)}g')$. It suffices to intersect $(V_{a,b})_E$ with the open dense $\mathbf{A}^1\times \mathbf{A}^1=\{\begin{pmatrix}
    1 & 0\\
    t & 1
\end{pmatrix},\begin{pmatrix}
    1 & 0\\
    t' & 1
\end{pmatrix}\}$ in $M_{((a,0),(b,0)),E}$. By the definition of $V_{a,b}$, one computes easily that this intersection is given by $h\in R[u]_{<a+b}$ such that $h\equiv R\bmod{(u-\pi)^a}$ and $h\equiv R\bmod{(u+\pi)^b}$ (where $R$ is a test $E$-algebra), or equivalently $h'\equiv 0\bmod{(u-\pi)^{a-1}(u+\pi)^{b-1}}$. By degree reasons, this means $h=A+B\int(u-\pi)^{a-1}(u+\pi)^{b-1}du$ for constants $A,B\in R$.

Now take $a=p, b=2$. In this case the only non-integral monomial in $\int(u-\pi)^{p-1}(u+\pi)du$ is $\pi(2-p)\tfrac{u^p}{p}\in \tfrac{1}{\pi}\O^\times {u^p}$ (since we assumed $p>2$). It follows that the flat closure of the above intersection in $V_{(a,b)}$ is given by $h=A+\pi B\int(u-\pi)^{a-1}(u+\pi)^{b-1}du$ for constants $A,B\in \O$. The special fiber $M_{((p,0),(2,0)),\mathbf{F}}\cap V_{(p+2,0),\mathbf{F}}$ is therefore given by the two-dimensional affine subspace $h=A+Bu^p$ (for constants $A,B\in \mathbf{F}$) of $\mathbf{F}[u]_{<p+2}$. 

Similarly, take $a={p+1}, b=1$. In this case, $\int(u-\pi)^{a-1}(u+\pi)^{b-1}du=\int (u-\pi)^pdu\in \O^\times u^{p+1}+\pi\O[u]$. The intersection $M_{((p+1,0),(1,0)),\mathbf{F}}\cap V_{(p+2,0),\mathbf{F}}$ is therefore given by the subspace $h=A+Bu^{p+1}$ (for constants $A,B$) of $\mathbf{F}[u]_{<p+2}$. Thus, the two intersections are distinct as closed subsets of $V_{(p+2,0),\mathbf{F}}$, finishing the proof that the cycle identity \eqref{eqn: hypothetical identity cycle optimal} does not hold in this case. 

Finally, we discuss the point where the approach of \cite{bartlettCompositio} breaks down in the above example (where the bound $p+e-1$ is violated). The computation of \cite[Prop. 7.1]{bartlettCompositio} shows that $V^{\nabla_0}$ (where $V=V_{(p+2,0),\mathbf{F}}$ is the open of $S^{\circ}(p+2,0)_{\mathbf{F}}$ considered above) is still an affine space, but now in $3>2$ coordinates, namely $V^{\nabla_0}=\{A+Bu^p+Cu^{p+1}\;|\;A,B,C\in R\}$. (Thus, our preceding computations can be rephrased as saying that $M_{((p,0),(2,0)),\mathbf{F}}\cap V^{\nabla_0}$ and $M_{((p+1,0),(1,0)),\mathbf{F}}\cap V^{\nabla_0}$ are precisely the closed subspaces $\{A+Bu^p\}$ and $\{A+Cu^{p+1}\}$ of $V^{\nabla_0}$, respectively.) This means the proof of Proposition 8.3 of \textit{loc. cit.} no longer applies in this case. Similarly, the proof of our Proposition \ref{prop: stratification nabla0} shows that $X=S(\mu_1+\mu_2)^{\nabla_0}_{\mathbf{F}}$ still admits an affine paving (hence is equivariantly formal), but is of dimension $3>2$. This means that in Theorem \ref{thm: cycle identity model}, the displayed cycle identity only holds in $H_{2d}^{BM}(X)$ (and not in $Z_d(X)$ as the preceding discussion shows). Thus, for our purpose of proving Theorem \ref{thm: cycle identity model}, the fact that $X$ has the ``correct'' dimension is as important as its equivariant formality!
\end{remark}
\begin{remark}
   In \cite[Thm. 9.1]{bartlettCompositio}, Bartlett also showed that under the bound $p+e-1$, the cycle $[M_{(\lambda+\rho,\rho,\ldots,\rho),\mathbf{F}}]$ is irreducible. The computations in Remark \ref{rem: optimal bound} above show that this can hold even beyond the bound $p+e-1$ in some cases. Namely, when $\lambda=(p,0)$ we showed above that $M_{((p+1,0),(1,0)),\mathbf{F}}$ contains an affine open subspace (of dimension $2$). Using a convolution as in the proof of \cite[Prop. 7.2 (2)]{BartlettFlagBM}, $M_{((p+1,0),(1,0)),\mathbf{F}}$ is irreducible, so must be also generically reduced. 
\end{remark}
\section{Applications to Breuil--Mézard}
\begin{theorem}\label{thm: main thm}
    Let $\overline{\rho}: G_K\to \check{G}(\mathbf{F})$ be a continuous representation. Assume $\mu=(\mu_{\tau})_{\tau: K\hookrightarrow E}$ be a tuple of regular dominant cocharacters of $X_*(\check{T})$ such that
\begin{align}
    \sum_{\tau|_{K_0}=\tau_0}h_{\mu_{\tau}}\leq p+e-1
\end{align}
for all $\tau_0: K_0\hookrightarrow E$, and that the inequality is strict for some $\tau_0$.

Then
    \begin{align*}
[{R}_{\overline{\rho}}^{\mathrm{cris},\mu}\otimes\mathbf{F}]=\sum_{\lambda}m_{\lambda}[{R}_{\overline{\rho}}^{\mathrm{cris},\widetilde{\lambda}}\otimes\mathbf{F}]
    \end{align*}
    as $\dim\check{G}_E+[K:\mathbf{Q}_p]\dim(\check{G}/\check{B})_E$-dimensional cycles in $\Sp(R_{\overline{\rho}}^{\square}\otimes\mathbf{F})$. 
\end{theorem}
Here the sum runs over $\lambda=(\lambda_j)_j\in (X_*(\check{T})^+)^{f}$, we let $m_{\lambda}:=\prod_jm_{\lambda_j}$, where as before $m_{\lambda_j}$ is the multiplicity of $W(\lambda_j)$ in the algebraic representation $W(\mu_{j1}-\rho)\otimes_{k}\ldots\otimes_{k}W(\mu_{je}-\rho)$ of $G_k$. Recall also $\widetilde{\lambda}$ denotes the Hodge type with $\widetilde{\lambda}_j=$ $(\lambda_j+\rho,\rho,\ldots,\rho)$.
\begin{proof}
By Theorem \ref{thm: local model}, we have a local model diagram of algebraic stacks
\begin{displaymath}
    \begin{tikzcd}
        &X \ar[ld,"\pi",swap] \ar[rd,"\psi"] &\\
        Y_{\leq\mu,\mathbf{F}} & & Y^{\leq \mu}_{\mathbf{F}}\\
        M_{\mu,{\mathbf{F}}} \ar[u,hook] \arrow[rr, leftrightarrow, dashed] & & Y^{\mu,\nabla_{\infty}}_{\mathbf{F}}\ar[u,hook],
    \end{tikzcd}
\end{displaymath}
under which $M_{\mu,\mathbf{F}}$ (resp. $M_{\widetilde{\lambda},\mathbf{F}}$) corresponds to $Y_{\mathbf{F}}^{\mu,\nabla_{\infty}}$ (resp. $Y_{\mathbf{F}}^{\widetilde{\lambda},\nabla_{\infty}}$)\footnote{By our running assumption that the root system of $G$ is irreducible, we have $h_{\lambda_j+e\rho}\leq h_{\sum_k \mu_{jk}}=\sum_k h_{\mu_{jk}}$ so that given bound on $\mu$ implies the same for each $\widetilde{\lambda}$ with $m_{\lambda}\ne 0$.}. Here, we note that if $m_{\lambda}\ne 0$, then $\lambda_j+e\rho\leq \sum_k \mu_{jk}$ and so $S(\lambda_j+e\rho)_{\mathbf{F}}\subseteq S(\sum_{k}\mu_{jk})_{\mathbf{F}}$. Combining with Lemma \ref{lem: Pappas Zhu weaker}, this implies that $(Y_{\mathbf{F}}^{\leq\widetilde{\lambda}})_{\mathrm{red}}\hookrightarrow (Y_{\mathbf{F}}^{\leq\mu})_{\mathrm{red}}$\footnote{Note that in general we do not have $\widetilde{\lambda}\leq \mu$.} and so the $[Y_{\mathbf{F}}^{\widetilde{\lambda},\nabla_{\infty}}]$ can all be viewed as cycles in the common ambient space $(Y_{\mathbf{F}}^{\leq\mu})_{\mathrm{red}}$.

Thus, taking product over $j\in\mathbf{Z}/f\mathbf{Z}$ of the cycle identities from Theorem \ref{thm: cycle identity model} and transferring via the above diagram gives 
\begin{align*}
    [Y^{\mu,\nabla_{\infty}}_{\mathbf{F}}]=\sum_{\lambda}m_{\lambda}[Y^{\widetilde{\lambda},\nabla_{\infty}}_{\mathbf{F}}]\quad\text{in $(Y_{\mathbf{F}}^{\leq\mu})_{\mathrm{red}}$}.
\end{align*}
By Lemma \ref{lem: iso of stacks of GK and nabla infty}, this induces an analogous identity 
\begin{align*}
    [Y^{\mu,G_K}_{\mathbf{F}}]=\sum_{\lambda}m_{\lambda}[Y^{\widetilde{\lambda},G_K}_{\mathbf{F}}].
\end{align*}
Finally, pulling back along the flat morphism $\L_{\overline{\rho}}^{\mu}\otimes \mathbf{F}\to Y_{\mathbf{F}}^{\mu,G_K}$ and pushing along the map $\L_{\overline{\rho}}^{\mu}\otimes\mathbf{F}\to \Sp(R_{\overline{\rho}}^{\mu}\otimes\mathbf{F})$ yields the desired cycle identity at the level of crystalline lifting rings. 
\end{proof}
\begin{remark}
In this remark, we check that Theorem \ref{thm: main thm}, stated as above in terms of multiplicities of representations of the \textit{algebraic} group $G_k$, is indeed consistent with the Breuil--M\' ezard conjecture, as formulated in \cite{EGstack} in terms of multiplicities of representations of the \textit{finite} group $G(k)$ (so that the theorem really establishes new cases of the conjecture). This also justifies the statement of Theorem \ref{main thm intro} in the Introduction (see also Remark \ref{rem: independent of Hodge type lift} below).

A Serre weight for $G$ is by definition an isomorphism class of irreducible representations of $G(k)$ over $\overline{\mathbf{F}}$. The set of Serre weights of $G$ admits a combinatorial description as follows. Let 
\begin{align*}
    X_1(T) &:=\{\lambda\in X^*(T)\;|\;0\leq \langle \lambda,\alpha^{\vee}\rangle\leq p-1\;\text{for all $\alpha\in \Delta$}\},\;\text{and}\\
    X_0(T) &:=\{\lambda\in X^*(T)\;|\;\langle \lambda,\alpha^{\vee}\rangle=0\;\text{for all $\alpha\in \Delta$}\}.
\end{align*}
Let also $\gamma$ be the automorphism on $X_0(T)^f$ given by $\gamma(\lambda)_j=\lambda_{j+1}$. Then there is a bijection between 
$X_1(T)^f/(p-\gamma)X_0(T)^f$ and the set of Serre weights, taking $\lambda=(\lambda_j)_j$ to the representation $F(\lambda):=\otimes_{j\in\mathbf{Z}/f\mathbf{Z}}(L(\lambda_j)(k)\otimes_{k,\sigma_j}\mathbf{F})$ (with $G(k)$ acting diagonally on the right). Here $L(\lambda_j)\subseteq W(\lambda_j)$ is the irreducible algebraic representation of $G_k$ of highest weight $\lambda_j$, and $(-)(k)$ denotes its evaluation on $k$. See e.g. \cite[Lem. 9.2.4]{GHS}\footnote{This parametrization is the only place where we use our assumption that $G$ has simply connected derived subgroup.}. In particular, any Serre weight of $G$ (over $\overline{\mathbf{F}}$) is in fact defined over $\sigma_0: k\hookrightarrow\mathbf{F}$. Conversely, any irreducible representation of $G(k)$ over $k$ is absolutely irreducible. In other words, the functor $\mathrm{Rep}_kG(k)\to \mathrm{Rep}_{\mathbf{F}}(G(k))$ is a bijection on irreducible objects.  

Let $(\lambda_j)_j\in (X^*(T)^+)^f$ be such that $m_{\lambda}\ne 0$. We claim that $m_{\lambda}$ is precisely the multiplicity of the Serre weight $F(\lambda)$ in the $\mathbf{F}[G(k)]$-representation $\overline{W(\mu)}=\otimes_{j}(\otimes_{1\leq k\leq e}W(\mu_{jk}-\rho)(k))\otimes_{k,\sigma_j}\mathbf{F}$.

By definition, for each $j$ we have 
\begin{align*}
[\otimes_{k}W(\mu_{jk}-\rho)]=\sum_{\lambda_j}m_{\lambda_j}[W(\lambda_j)]\quad\text{in $K_0(\mathrm{Rep}_kG_k)$.}
\end{align*} 
Taking $\otimes_{k,\sigma_j}k$\footnote{Since $G/\O_K$ is split, $G$ is defined over $\mathbf{Z}_p$, and hence $G_k\otimes_{k,\sigma_j}k\simeq G_k$.} and then taking product over $j$ (and recalling $m_{\lambda}:=\prod_j m_{\lambda_j}$), gives 
\begin{align*}
    [\prod_j\prod_{1\leq k\leq e}W(\mu_{jk}-\rho)\otimes_{k,\sigma_j}k]=\sum_{\lambda=(\lambda_j)_j}m_{\lambda}[\prod_j W(\lambda_j)\otimes_{k,\sigma_j}k]\quad \text{in $K_0(\mathrm{Rep}_kG_k)$}.
\end{align*}
Let $\lambda=(\lambda_j)$ be a tuple with $m_{\lambda}\ne 0$. Then $\lambda_j+e\rho\leq \sum_{k}\mu_{jk}$ for each $j$. Under the given bound on $\mu$, this implies $\langle \lambda_j+\rho,\alpha\rangle\leq p$ for all $\alpha\in \Phi^+$, and so $W(\lambda_j)=L(\lambda_j)$ is already irreducible. Thus, the Serre weight $F(\lambda)$ is obtained by evaluating the algebraic representation $\prod_j W(\lambda_j)\otimes_{k,\sigma_j}k$ on $k$, and extending scalars along $\sigma_0: k\hookrightarrow\mathbf{F}$.   

For distinct tuples $\lambda\ne \lambda'$ with $m_{\lambda},m_{\lambda'}\ne 0$, we claim that the induced $\mathbf{F}$-representations $F(\lambda)$ and $F(\lambda')$ of the finite group $G(k)$ are also distinct. As noted above, both $\lambda_j+e\rho,\lambda_j'+e\rho$ are $\leq \sum_k \mu_{jk}$, and so $\lambda_j-\lambda_j'\in \mathbf{Z}\Phi$ (by definition of the $\leq$ order). Thus, by the parametrization of Serre weights recalled above, it suffices to note that $(\mathbf{Z}\Phi)^f\cap (p-\gamma)X_0(T)^f=0$, which follows easily from the fact that $(\mathbf{Z}\Phi)\cap X_0(T)=0$ (as $\mathbf{Z}\Phi$ spans a root system over $\mathbf{Q}$).

Thus, 
\begin{align*}
    [\bigotimes_{\sigma_j: k\hookrightarrow\mathbf{F}}\otimes_{\sigma|_{K_0}=\sigma_j}W(\mu_{\sigma}-\rho)\otimes_{k,\sigma_j}\mathbf{F}]=\sum_{\lambda=(\lambda_j)}m_{\lambda}[F(\lambda)]
\end{align*}
is really the decomposition of the LHS into its irreducible constituents in $\mathrm{Rep}_{\mathbf{F}}G(k)$, or equivalently, $m_{\lambda}$ is the multiplicity of the Serre weight $F(\lambda)$ in the LHS. Moreover, in terms of the notation in \cite[\textsection 8.2]{EGstack}, the LHS is precisely the representation denoted by $L_{\underline{\mu}}$. From this, one sees that Theorem \ref{thm: main thm} really proves instances of the Breuil-M\' ezard conjecture (for crystalline representations, and at the level of crystalline lifting rings) as formulated in \cite[Conj. 8.2.2]{EGstack} (or rather the obvious generalization for $G$). Indeed, given the discussion above, the remaining point is to note that for a Serre weight $F(\lambda)$ with $\langle \lambda_j+\rho,\alpha\rangle\leq p$ for all $\alpha\in \Phi$ and $j$, the conjecture forces the hypothetical cycle $Z(F(\lambda))$ to be $[\Sp(R_{\overline{\rho}}^{\mathrm{cris},\widetilde{\lambda}}\otimes\mathbf{F})]$.
\begin{remark}\label{rem: independent of Hodge type lift}
    Recall that for each $\sigma_j: K_0\hookrightarrow E$, we labeled the embeddings $K\hookrightarrow E$ extending $\sigma_j$ by $1\leq k\leq e$ and defined the ``lift'' $\widetilde{\lambda}$ of a Serre weight $\lambda=(\lambda_j)_j$ to be the Hodge type with $\widetilde{\lambda}_j=(\lambda_j+\rho,\rho,\ldots,\rho)$. As a consequence of Theorem \ref{thm: main thm}, the cycle of $R_{\overline{\rho}}^{\mathrm{cris},\widetilde{\lambda}}\otimes \mathbf{F}$ (hence also its underlying reduced subscheme) in fact does not depend on the choice of the numbering $1\leq k\leq e$ in the definition of the lift $\widetilde{\lambda}$. 
\end{remark}

\appendix
\titleformat{\section}{\centering\large\sc}{Appendix~\thesection.}{0.7em}{}
\section{Integrality of Kisin's monodromy \texorpdfstring{$N_{\nabla}$}{Nabla} via prismatic theory}\label{appendix: title}
In this appendix, we show that Kisin's operator $N_{\nabla}$ associated to a crystalline $\mathbf{Z}_p$-representation \cite{KisinFcrys} (or rather its variant over $S_{\max}[\tfrac{1}{p}]$ from Proposition \ref{prop: Kisin's construction}) extends to the integral subring $S_{\max}$. As mentioned earlier, this has been proven by Bartlett \cite{bartlettCompositio} and Gao--Liu \cite{GaoLiuSen} for all $p>2$, and for $p=2$ under an additional condition on the chosen uniformizer $\pi$. Both references exploit the relation between $N_{\nabla}$ and the (integral) Galois action on $\fM\otimes_{\fkS}A_{\inf}$, and this necessitates the aforementioned condition when $p=2$. Instead, here we use the prismatic approach introduced in \cite{prismatic-crystal}. Namely, we will construct a monodromy operator over $S_{\max}$ directly from the associated prismatic descent datum. One then checks that this agrees with Kisin's $N_{\nabla}$ after inverting $p$. Our argument is uniform for all $p$. 

Below we will recall just enough results from \cite{prismatic-crystal} needed for our discussion; the reader is referred to \textit{loc. cit.} for further details. 

As the result is purely $p$-adic Hodge theoretic, we allow $K/\mathbf{Q}_p$ to be any complete discretely valued extension with perfect residue field. Fix a uniformizer $\pi$ of $K$ and let $E(u)$ be the associated Eisenstein polynomial. As before, we write $S_{\max}:=\fkS[\tfrac{E}{p}]^{\wedge}_{p}$. Let $T\in\mathrm{Rep}_{\mathbf{Z}_p}^{\mathrm{cris}}(G_K)$ be a crystalline Galois representation on a finite free $\mathbf{Z}_p$-module. Let $\fM$ be the Breuil--Kisin module associated to $T$ (for the chosen $\pi$). 

We want to construct a derivation $N_{\nabla}: \fM\otimes S_{\max}\to \fM\otimes S_{\max}$ linear over $N_{\nabla}:=E(u)\tfrac{d}{du}$\footnote{In the body of the paper, we write $N_{\nabla}:=Eu\tfrac{d}{du}$ (and correspondingly, add the extra requirement that $N_{\nabla}\bmod u=0$); we hope that this won't cause any confusion.} on $S_{\max}$. 
\begin{construction}
(1) Define the ring map $d: S_{\max}\to S_{\max}[\epsilon]$ given by $f\mapsto f\oplus\epsilon N_{\nabla}(f)$ where $\epsilon^2=0$ (this is a ring map as $N_{\nabla}$ is a derivation).\\

\noindent (2) Extend the Frobenius on $S_{\max}$ to $S_{\max}[\epsilon]$ by setting $\varphi(\epsilon):=\epsilon\tfrac{pu^{p-1}E}{\varphi(E)}$\footnote{This is precisely to ensure that the map $\theta$ in Proposition \ref{prop: existence map to Smax} below is $\varphi$-equivariant, or equivalently, that the resulting monodromy constructed below satisfies the ``correct'' $\varphi$-equivariance property.} (this is well-defined as $\varphi(E)/p$ is a unit in $S_{\max}$). 
\end{construction}
\begin{remark}
    We warn the reader that the above Frobenius on $S_{\max}[\epsilon]$ does \textit{not} come from a $\delta$-structure, i.e., we need not have $\varphi(x)\equiv x^p\bmod{pS_{\max}[\epsilon]}$. This is already the case for the direct summand $S_{\max}$. (For instance, take $x:=\tfrac{E}{p}\in S_{\max}$, then $\varphi(x)$ is a unit in $S_{\max}$ although $x$ is not.) Formally enlarging $S_{\max}$ by forcing this congruence leads to the $\delta$-envelope $\fkS\{\tfrac{E}{p}\}_{\delta}$.   
\end{remark}
The basic observation is then that giving a derivation $N_{\nabla}$ on $\fM\otimes S_{\max}$ as above amounts precisely to giving a $\varphi$-equivariant isomorphism $\fM\otimes_{\fkS,d}S_{\max}[\epsilon]\xrightarrow{\simeq}\fM\otimes_{\fkS,can}S_{\max}[\epsilon]$ which becomes the identity after composing with the map $S_{\max}[\epsilon]\to S_{\max}, \epsilon\mapsto 0$. In turn we will construct the latter isomorphism by using the prismatic $F$-crystal associated to $T$. 

\begin{construction}
    Let $\fkS^{(1)}$ be the self-coproduct of $(\fkS,I)$ as an object in the absolute prismatic site $(\O_K)_{\Prism}$. This can be described explicitly as a prismatic envelope:
\begin{align*}
    \fkS^{(1)}\simeq W(k)[[u,v]]\{\tfrac{u-v}{E(v)}\}_{\delta}^{\wedge_{(p,E(v))}}
\end{align*}
(the natural maps $\fkS\underset{i_2}{\overset{i_1}{\rightrightarrows}}\fkS^{(1)}$ are then given respectively by $u\mapsto u$ and $u\mapsto v$). Note in particular that $E(u)/E(v)$ is a unit in $\fkS^{(1)}$.
\end{construction} 
\begin{prop}\label{prop: existence map to Smax}
The ring map $\theta: W(k)[[u,v]]\to S_{\max}[\epsilon]$ sending $u\mapsto u+\epsilon E(u)$ and $v\mapsto u$ extends (necessarily uniquely) to a $\varphi$-equivariant map $\fkS^{(1)}\to S_{\max}[\epsilon]$.
\end{prop}
\begin{proof}
 By design of $\varphi$ on $S_{\max}[\epsilon]$ (and recalling that $\epsilon^2=0$), it is easy to check that the given map $\theta: W(k)[[u,v]]\to S_{\max}[\epsilon]$ is $\varphi$-equivariant. For instance, we have
 \begin{align*}
     \varphi(\theta(u))=\varphi(u+\epsilon E)\myeq u^p+\epsilon \tfrac{pu^{p-1}E}{\varphi(E)}\varphi(E)=u^p+\epsilon pu^{p-1}E=(u+\epsilon E)^p=\theta(u^p). 
 \end{align*}
Since $p|E$ in $S_{\max}$ and $S_{\max}$ is $p$-adically complete, to extend $\theta$ to $\fkS^{(1)}$, it suffices to extend $\theta$ to the (non-completed) envelope $\fkS^{(1),nc}:=W(k)[[u,v]]\{\tfrac{u-v}{E(v)}\}_{\delta}$. Let $x:=\tfrac{u-v}{E(v)}$. As $\tfrac{\varphi(E)}{p}$ is a unit in $S_{\max}$, clearly $\theta(\varphi^n(x))$, hence also\footnote{Recall that $p$ is invertible in $S_{\max}[\tfrac{1}{E}]$.} $\theta(\delta^n(x))$ ``makes sense'' in $S_{\max}[\epsilon][\tfrac{1}{E}]$ for all $n\geq 0$. As $\fkS^{(1),nc}$ is generated over $W(k)[[u,v]]$ by the $\delta^n(x)$ subject to the ``obvious'' relations, this means that $\theta$ extends to a $\varphi$-equivariant map $\fkS^{(1),nc}\to S_{\max}[\epsilon][\tfrac{1}{E}]$. We need to show that this map lands in the subring $S_{\max}[\epsilon]$, i.e. $\theta(\delta^n(x))\in S_{\max}[\epsilon]$ inside $S_{\max}[\epsilon][\tfrac{1}{E}]$ for all $n\geq 0$. 

We will show by induction the stronger claim that $\theta(\delta^n(x))=\epsilon\tfrac{u^{p^n-1}E}{\varphi^n(E)}$ for all $n\geq 0$. For $n=0$, indeed $\theta(\tfrac{u-v}{E(v)})\myeq \tfrac{(u+\epsilon E)-u}{E}=\epsilon$. Assume the claim holds for $n$. We have $p\theta(\delta^{n+1}(x))=\varphi(\theta(\delta^n(x)))-\theta(\delta^n(x))^p$. By induction, $\varphi(\theta(\delta^n(x)))=\varphi(\epsilon\tfrac{u^{p^n-1}E}{\varphi^n(E)})=\epsilon\tfrac{pu^{p-1}E}{\varphi(E)}\tfrac{u^{p(p^n-1)}\varphi(E)}{\varphi^{n+1}(E)}=\epsilon\tfrac{pu^{p^{n+1}-1}E}{\varphi^{n+1}(E)}$. Also, $\theta(\delta^n(x))^p=(\epsilon\tfrac{u^{p^{n}-1}E}{\varphi^n(E)})^p=0$. It follows that $\theta(\delta^{n+1}(x))=\epsilon\tfrac{u^{p^{n+1}-1}E}{\varphi^{n+1}(E)}$, as wanted.  
\end{proof}
We are now ready to construct the desired monodromy operator on $\fM\otimes_{\fkS}S_{\max}$. By the main result of \cite{prismatic-crystal}, the fact that the Breuil--Kisin module $\fM$ lifts to a crystalline $\mathbf{Z}_p$-representation amounts precisely to the condition that it admits a descent datum over $\fkS^{(1)}$, i.e., a $\varphi$-equivariant linear isomorphism 
\begin{align*}
   \alpha: \fM\otimes_{\fkS,i_1}\fkS^{(1)}\xrightarrow{\simeq} \fM\otimes_{\fkS,i_2}\fkS^{(1)}
\end{align*}
satisfying the usual cocycle condition. The cocycle condition implies in particular that the base change of $\alpha$ along the multiplication map $\fkS^{(1)}\to \fkS$ identifies with the identity map in $\fM$. 

Consider now the base change of $\alpha$ along the map $\theta: \fkS^{(1)}\to S_{\max}[\epsilon]$ from Proposition \ref{prop: existence map to Smax}. This is a linear $\varphi$-equivariant isomorphism $\theta^*\alpha: (\fM\otimes S_{\max})\otimes_{S_{\max},d}S_{\max}[\epsilon]\xrightarrow{\simeq} \fM\otimes_{\fkS}S_{\max}[\epsilon]$ whose base change along the map $S_{\max}[\epsilon]\to S_{\max}, \epsilon\mapsto 0$ is the identity on $\fM\otimes S_{\max}$ (note that $\theta\circ i_1=d$). Its restriction to $\fM\otimes S_{\max}$ can hence be written as $\mathrm{id}\oplus \epsilon N_{\nabla}$ for some endomorphism $N_{\nabla}: \fM\otimes S_{\max}\to \fM\otimes S_{\max}$. The linearity of $\theta^*\alpha$ over $S_{\max}[\epsilon]$ then amounts to the condition that $N_{\nabla}$ is linear over $N_{\nabla}=E\tfrac{d}{du}$ on $S_{\max}$. Finally, $N_{\nabla}$ also inherits the $\varphi$-equivariance of $\theta^*\alpha$, i.e., $N_{\nabla}\varphi=\tfrac{pu^{p-1}E}{\varphi(E)}\varphi N_{\nabla}$. By uniqueness, we also have that the $N_{\nabla}[\tfrac{1}{p}]$ agrees with Kisin's (rational) monodromy operator, as wanted. 

The following summarizes the above discussion.
\begin{prop}\label{prop: appendix summarize nabla}
Let $\fM$ be the Breuil--Kisin module associated to a crystalline $\mathbf{Z}_p$-representation of $G_K$ (for any choice of uniformizer of $K$). Then there is a (unique) operator $N_{\nabla}$ on $\fM\otimes_{\fkS}S_{\max}$, which is linear over $E\tfrac{d}{du}$ on $S_{\max}$, and which satisfies $N_{\nabla}\varphi=\tfrac{pu^{p-1}E}{\varphi(E)}\varphi N_{\nabla}$. Moreover, $N_{\nabla}[\tfrac{1}{p}]$ recovers Kisin's monodromy operator.  
\end{prop}
\begin{remark}
(1) The above construction of $N_{\nabla}$ via the prismatic descent datum makes the comparison with the Sen operator from \cite{DatFgauge}, \cite{GaoLiuSen} completely transparent.\\

  \noindent (2) Similar to \cite[Prop. 3.2.8]{BhattLurieabsolute}, one can show that the natural diagram of stacks
    \begin{displaymath}
        \begin{tikzcd}
            \Spf(\fkS^{(1)})\ar[d,"i_1"]\ar[r,"i_2"] & \Spf(\fkS)\ar[d,"\rho_{(\fkS,I)}"]\\
            \Spf(\fkS)\ar[r,"\rho_{(\fkS,I)}"] & \O_K^{\Prism}
        \end{tikzcd}
    \end{displaymath}
    is Cartesian (where $\rho_{(\fkS,I)}$ is the map defined as in \cite[Construction 3.2.4]{BhattLurieabsolute}). In particular, composing with the map $\theta: \fkS^{(1)}\to S_{\max}[\epsilon]$ from Proposition \ref{prop: existence map to Smax} gives commutativity of the diagram 
    \begin{displaymath}
        \begin{tikzcd}
            \Spf(S_{\max}[\epsilon])\ar[d,"d",swap]\ar[r,"can"] & \Spf(\fkS)\ar[d,"\rho_{(\fkS,I)}"]\\
            \Spf(\fkS)\ar[r,"\rho_{(\fkS,I)}"] & \O_K^{\Prism}.
        \end{tikzcd}
    \end{displaymath}
    This recovers (and slightly refines) \cite[Prop. 4.10]{ZeyuLiubeyondHT} by Zeyu Liu in a more conceptual way. (This proposition is the key step in the construction of the Sen operator in \textit{loc. cit.}).
\end{remark}
\begin{remark}
    Since $\tfrac{E(u)}{p}\in S_{\max}$ by design, the map $\theta$ from Proposition \ref{prop: existence map to Smax} clearly extends further to a map $\fkS^{(1)}\langle E(v)/p\rangle\to S_{\max}[\epsilon]$. By the same argument as above, this gives a functor from the category of crystals in vector bundles over $\O_{\Prism}\langle \I_{\Prism}/p\rangle$ on $(\O_K)_{\Prism}$ to the category of finite free $S_{\max}$-modules with a monodromy linear over $N_{\nabla}=E\tfrac{d}{du}$, extending the functor in \cite[Cor. 7.17]{prismatic-crystal}. We note that while our approach is inspired by \textit{loc. cit.} (i.e. constructing monodromy operators from the prismatic descent datum), our argument here seems softer as we do not need the log infinitesimal site, and at the same time yields a stronger result. 
\end{remark}

\end{remark}

\medskip
\printbibliography[title ={References}]

\textsc{\small Department of Mathematics, Johns Hopkins University, 3400 N. Charles St., Baltimore, MD 21218, USA}\\
\indent\textit{Email address}: \href{mailto:npham23@jh.edu}{\texttt{npham23@jh.edu}}

\textsc{\small Department of Mathematics, Northwestern University, 2033 Sheridan Road, Evanston, IL 60208, USA}\\
\indent\textit{Email address}: \href{mailto:shunyin2029@u.northwestern.edu}{\texttt{shunyin2029@u.northwestern.edu}}

\end{document}